\documentclass[a4paper, 11pt, reqno]{amsart}
\usepackage[latin1]{inputenc}
\usepackage[T1]{fontenc}
\usepackage[english]{babel}
\usepackage{csquotes}
\usepackage{latexsym,amsmath,amssymb,amsfonts}
\usepackage{dsfont}
\usepackage{color}
\usepackage{graphicx}
\usepackage{float}
\usepackage{esint}
\usepackage{bm}
\usepackage{mathtools}
\usepackage[top=1in, bottom=1.25in, left=1in, right=1in]{geometry}
\usepackage{enumitem}
\usepackage{hyperref}
\usepackage{cleveref}
\usepackage{bbm}
\usepackage{tikz}                        
\usetikzlibrary{calc}
\usepackage{pgfplots}    
\usepackage{soul}         
\usepackage{marginnote}
\usepackage{subcaption}
\usepackage{tikz-cd}

\hypersetup{
  colorlinks = true,
  linkcolor = blue,
  citecolor = red
}

\newcommand{\N}{\mathbb N}

\newcommand{\R}{\mathbb R}

\renewcommand{\S}{\mathbb S}

\newcommand{\ca}{\mathbb{1}}

\newcommand{\dd}{\,\mathrm{d}}

\newcommand{\wto}{\rightharpoonup}

\newcommand{\e}{\varepsilon}

\def\ca{\mathbbmss{1}}

\newcommand{\restr}{%
  \,\raisebox{-.127ex}{\reflectbox{\rotatebox[origin=br]{-90}{$\lnot$}}}\,%
}

\newcommand{\average}{{\mathchoice {\kern1ex\vcenter{\hrule height.4pt
width 6pt
depth0pt} \kern-9.7pt} {\kern1ex\vcenter{\hrule height.4pt width 4.3pt
depth0pt}
\kern-7pt} {} {} }}

\def\Xint#1{\mathchoice
{\XXint\displaystyle\textstyle{#1}}%
{\XXint\textstyle\scriptstyle{#1}}%
{\XXint\scriptstyle\scriptscriptstyle{#1}}%
{\XXint\scriptscriptstyle\scriptscriptstyle{#1}}%
\!\int}
\def\XXint#1#2#3{{\setbox0=\hbox{$#1{#2#3}{\int}$ }
\vcenter{\hbox{$#2#3$ }}\kern-.6\wd0}}

\def\dashint{\Xint-}

\newcommand{\Om}{\Omega}
\def\ca{\mathbbmss{1}}

\newcommand{\Per}{\mathrm{Per}}

\allowdisplaybreaks

\hypersetup{
  colorlinks = true,
  linkcolor  = blue,
  citecolor  = blue,
  urlcolor   = blue
}

\numberwithin{equation}{section}

\theoremstyle{plain}
\newtheorem{theorem}{Theorem}[section]
\newtheorem{lemma}[theorem]{Lemma}
\newtheorem{proposition}[theorem]{Proposition}

\theoremstyle{definition}
\newtheorem{definition}[theorem]{Definition}
\newtheorem{remark}[theorem]{Remark}

\title[Sharp Interface Limit of Allen-Cahn with periodicities]{Sharp Interface limit of the Allen-Cahn equation with small periodic heterogeneities}
\author{Riccardo Cristoferi, Likhit Ganedi, Luca Pignatelli}

\subjclass[2010]{35A15, 35B27,  35D30, 35K57, 53E10, 74N20}
\keywords{Homogenization, Heterogeneous phase transitions, Gibbs-Thomson relation, sharp interface limit, Allen-Cahn equation, mean curvature flow}

\begin{document}

\maketitle

\begin{abstract}
We investigate the sharp interface limit of the Allen-Cahn equation in heterogeneous media with a periodic microstructure. In particular, we consider the case where the double-well potential is modulated by a highly oscillating function, in the supercritical regime where the scale $\delta$ of these oscillations is asymptotically negligible with respect to the scale $\epsilon$ of the transition layer. We prove compactness of the solutions, and, in the sub-regime $\delta \ll \varepsilon^{3/2}$, we identify the limit as the mean curvature flow of the homogenized energy. In particular, this shows that, in such a regime, the limiting evolution is the same as the one obtained by first sending $\delta \to 0$ (homogenization) and then $\varepsilon \to 0$ (sharp interface limit). The main novelties of the proof are an asymptotic equipartition principle for the homogenized potential, and a periodic corrector argument showing that the oscillating contribution to the first variation vanishes when $\delta \ll \varepsilon^{3/2}$. As a consequence, we also derive the Gibbs-Thomson relation for mass-constrained minimizers of the heterogeneous energy.
\end{abstract}

\tableofcontents

\section{Introduction}

\subsection{Framework of the present investigation and motivation}

Composite materials, obtained by mixing different constituents at a fine scale, are ubiquitous in modern technology, since the interaction of different material properties at small scales can give rise to new emergent macroscopic behavior \cite{ClyneHull2019}. When such a material undergoes a phase transition, the resulting distribution of phases, as well as its evolution in time, is influenced by the underlying microstructure. Understanding how the microscopic heterogeneities affect phase separation is therefore an important step towards the design and control of these materials.

In a homogeneous material, the stable phases are described by the minimizers of the Cahn--Hilliard (or Modica--Mortola) free energy, whose $L^2$-gradient flow is the Allen--Cahn equation \cite{AllenCahn1979}. In this paper we consider a heterogeneous material, where the heterogeneities are modeled by a highly oscillating periodic modulation of the double-well potential. Namely, for $\varepsilon,\delta>0$ and a bounded open set $\Omega\subset\mathbb R^d$, we consider the energy
\begin{equation}\label{eq:intro_energy}
\mathcal E_{\varepsilon,\delta}(u) \coloneqq \int_\Omega\left[\frac1\varepsilon\,\Theta\Big(\frac x\delta\Big)W(u)+\frac\varepsilon2|\nabla u|^2\right]\mathrm{d}x ,
\qquad u\in H^1(\Omega),
\end{equation}
where $W\colon\mathbb R\to[0,\infty)$ is a double-well potential vanishing exactly at $a<b$, and $\Theta$ is a $Y$-periodic function, bounded and bounded away from zero, but merely measurable. The two small parameters have a clear physical meaning: $\varepsilon$ is the width of the transition layers between the two phases, while $\delta$ is the length scale of the microstructure of the material. We are interested in the (rescaled) $L^2$-gradient flow of $\mathcal E_{\varepsilon,\delta}$, that is, the heterogeneous Allen--Cahn equation
\begin{equation}\label{eq:intro_AC}
\partial_t u=\Delta u-\frac{1}{\varepsilon^2}\,\Theta\Big(\frac x\delta\Big)W'(u)\quad\text{in }\Omega\times(0,T),
\qquad \partial_\nu u=0\quad\text{on }\partial\Omega\times(0,T),
\end{equation}
in the simultaneous limit $\varepsilon,\delta\to0$.

For the homogeneous equation (namely, for $\Theta$ constant), the behavior as $\varepsilon\to0$ is by now classical: solutions converge to a function taking values in $\{a,b\}$, whose interface evolves by mean curvature flow (see Section~\ref{sec:literature} for a review). In the heterogeneous case, the answer is expected to depend on the relative size of the two scales. Three regimes can be identified, according to the value of $\lim\delta/\varepsilon$: the \emph{subcritical} regime $\varepsilon\ll\delta$, the \emph{critical} regime $\varepsilon\sim\delta$, and the \emph{supercritical} regime $\delta\ll\varepsilon$. In the critical regime, the interaction between the transition layer and the microstructure can produce genuinely new effects in the limit, such as anisotropic surface tensions that may be discontinuous, degenerate mobilities, and pinning of interfaces \cite{Morfe2022,FeldmanMorfe2023}.

In this paper we focus on the supercritical regime $\delta\ll\varepsilon$, where each transition layer contains many periods of the microstructure. The heuristics suggest that, in this regime, the material is first homogenized and only then are the phases separated. In other words, one expects that the limit of~\eqref{eq:intro_AC} coincides with the one obtained by first sending $\delta\to0$ with $\varepsilon$ fixed, which leads to the Allen--Cahn equation with the averaged potential $\Theta^{\mathrm h}W$, where $\Theta^{\mathrm h} \coloneqq \frac{1}{|Y|}\int_Y\Theta(y)\,\mathrm{d}y$, and then sending $\varepsilon\to0$. The aim of this paper is to make this heuristics rigorous at the level of the evolution.

\subsection{The static problem: \texorpdfstring{$\Gamma$}{Gamma}-convergence in the supercritical regime}

A first indication of the separation of scales comes from the asymptotic behavior of the energies~\eqref{eq:intro_energy} themselves. For homogeneous potentials, the $\Gamma$-convergence of the Modica--Mortola functional to (a multiple of) the perimeter goes back to \cite{ModicaMortola1977,Modica1987,Sternberg1988,FonsecaTartar1989}. In the presence of periodic heterogeneities in the potential, the $\Gamma$-limit depends on the regime. The critical regime was characterized in \cite{CristoferiFonsecaHagertyPopovici2019} (see also \cite{Marziani2022} for the stochastic case), while the subcritical regime was studied in \cite{CristoferiFonsecaGanediSub} at an intermediate scaling. In the supercritical regime, the first result was obtained in \cite{Hagerty2018} under the restriction $\delta\ll\varepsilon^{3/2}$, by replacing the potential directly with its average, a technique first used in \cite{BraidesZeppieri2009}. The full supercritical regime $\delta\ll\varepsilon$ was recently addressed in \cite{CristoferiFonsecaGanediSup}, where the authors proved the separation of scales conjectured in \cite{BraidesZeppieri2009,Hagerty2018}. For the functional~\eqref{eq:intro_energy}, the result of \cite{CristoferiFonsecaGanediSup} reads as follows.

Let
\begin{equation}\label{eq:intro_sigma}
\sigma^{\mathrm h} \coloneqq \sqrt{\Theta^{\mathrm h}}\int_a^b\sqrt{2W(s)}\,\mathrm{d}s ,
\end{equation}
and define $\mathcal E^{\mathrm h}_0\colon L^1(\Omega)\to[0,\infty]$ as
\begin{equation}\label{eq:intro_limit_energy}
\mathcal E^{\mathrm h}_0(u) \coloneqq
\begin{cases}
\sigma^{\mathrm h}\,\mathrm{Per}(\{u=b\};\Omega) & \text{if }u\in BV(\Omega;\{a,b\}),\\[2pt]
+\infty & \text{otherwise}.
\end{cases}
\end{equation}

\begin{theorem}[\cite{CristoferiFonsecaGanediSup}]\label{thm:Gamma_convergence}
Assume \textup{(H1)} and \textup{(H3)}. Let $\{\varepsilon_n\}_n$ and $\{\delta_n\}_n$ be infinitesimal sequences of positive numbers such that $\delta_n/\varepsilon_n\to0$. Then:
\begin{enumerate}
\item[(i)] \emph{(Compactness)} if $\{u_n\}_n\subset L^1(\Omega)$ satisfies $\sup_n\mathcal E_{\varepsilon_n,\delta_n}(u_n)<\infty$, then there exist a subsequence $\{u_{n_k}\}_k$ and $u\in BV(\Omega;\{a,b\})$ such that $u_{n_k}\to u$ in $L^1(\Omega)$;
\item[(ii)] \emph{($\Gamma$-convergence)} $\mathcal E_{\varepsilon_n,\delta_n}\xrightarrow{\Gamma}\mathcal E^{\mathrm h}_0$ with respect to the strong $L^1(\Omega)$ topology.
\end{enumerate}
\end{theorem}

Note that $\mathcal E^{\mathrm h}_0$ is exactly the $\Gamma$-limit, as $\varepsilon\to0$, of the homogenized functional
\[
\mathcal E^{\mathrm h}_\varepsilon(u) \coloneqq \int_\Omega\left[\frac1\varepsilon\,\Theta^{\mathrm h}W(u)+\frac\varepsilon2|\nabla u|^2\right]\mathrm{d}x .
\]
Therefore, Theorem~\ref{thm:Gamma_convergence} states that, at the level of the energy, the limits $\delta\to0$ and $\varepsilon\to0$ commute in the whole supercritical regime. The result of \cite{CristoferiFonsecaGanediSup} actually holds in much greater generality: for vector-valued functions, and for Carath\'eodory potentials $W(y,z)$ that are periodic in $y$, satisfy a growth condition from below at infinity, and are locally bounded, with no assumption on their behavior near the wells. In that case, $\Theta^{\mathrm h}W$ is replaced by $W_{\mathrm{hom}}(z) \coloneqq \frac{1}{|Y|}\int_YW(y,z)\,\mathrm{d}y$, and $\sigma^{\mathrm h}$ by the corresponding geodesic distance between the wells. Theorem~\ref{thm:Gamma_convergence} is stated in \cite{CristoferiFonsecaGanediSup} for $Y$ equal to the unit cube. The argument relies on the periodic unfolding of the potential, and applies to any periodicity cell $Y$ with the tiling property.

It is well known, however, that $\Gamma$-convergence of the energies does not imply, in general, convergence of the associated gradient flows \cite{SandierSerfaty2004,Serfaty2011}. The main question we address in this paper is whether the separation of scales of Theorem~\ref{thm:Gamma_convergence} persists at the level of the evolution~\eqref{eq:intro_AC}.

\subsection{Informal description of the results}

Our main result states that, in a slightly more restrictive supercritical regime, the limiting evolution is the mean curvature flow of the homogenized energy $\mathcal E^{\mathrm h}_0$. Since solutions of mean curvature flow can develop singularities in finite time, we work with the notion of BV (or distributional) solution introduced by Luckhaus and Sturzenhecker \cite{LuckhausSturzenhecker1995}, and later used by Laux, Otto and Simon \cite{LauxOtto2016,LauxSimon2018} (see Definition~\ref{def:BV_solution}). In such a notion, a family of sets of finite perimeter $\{B(t)\}_{t\in[0,T]}$ is a solution if there exists a normal velocity $V\in L^2(|D\ca_{B(t)}|\otimes\mathcal L^1)$, in the sense that $\partial_t\ca_{B}=-V\,|D\ca_{B(t)}|\otimes\mathcal L^1$ in the sense of distributions, and if the first variation of $\mathcal E^{\mathrm h}_0$ is represented by $V$. The homogeneous Neumann boundary condition in~\eqref{eq:intro_AC} is reflected in the limit by a $90^\circ$ contact angle condition, which is encoded by testing the curvature equation with vector fields tangential to $\partial\Omega$.

Informally, our main result can be stated as follows (see Theorems~\ref{thm:main_cmpt} and~\ref{thm:main_BV} for the precise statements).

\begin{theorem}[Informal]
Let $\delta_n\ll\varepsilon_n$, and let $u_n$ be the solution of~\eqref{eq:intro_AC} with $(\varepsilon,\delta)=(\varepsilon_n,\delta_n)$ and initial datum $u^0_n$ with uniformly bounded energy. Then, up to a subsequence, $u_n\to a\ca_{\Omega\setminus B(t)}+b\ca_{B(t)}$ in $L^1(\Omega\times(0,T))$, for some family of sets of finite perimeter $\{B(t)\}_{t\in[0,T]}$.
If, moreover, $\delta_n\ll\varepsilon_n^{3/2}$, the initial data are well-prepared, namely $u^0_n\to a\ca_{\Omega\setminus B_0}+b\ca_{B_0}$ in $L^1(\Omega)$ with $\mathcal E_{\varepsilon_n,\delta_n}(u^0_n)\to\mathcal E^{\mathrm h}_0(a\ca_{\Omega\setminus B_0}+b\ca_{B_0})$, and the time-integrated energies converge, then $\{B(t)\}_{t\in[0,T]}$ is a BV solution of the mean curvature flow of $\mathcal E^{\mathrm h}_0$ with initial datum $B_0$.
\end{theorem}

The convergence of the time-integrated energies (see~\eqref{eq:intro_energy_convergence} below) is the analogue of the energy convergence assumption of \cite{LuckhausSturzenhecker1995,LauxSimon2018}. It excludes the loss of surface area in the limit, for instance when two transition layers collapse onto each other. Moreover, if a strong solution of the limiting mean curvature flow exists, the weak--strong uniqueness principle of \cite{FischerHenselLauxSimon,HenselLaux} implies that the whole sequence $\{u_n\}_n$ converges to it, as long as the strong solution exists (see Remark~\ref{rem:full_sequence}).

The main result can be summarized in the following diagram:
\begin{equation*}
\begin{tikzcd}[column sep=4em, row sep=3em]
\text{Allen--Cahn with }\Theta\big(\tfrac x\delta\big)W
  \arrow[r, "\delta\to0"]
  \arrow[dr, "\delta\ll\varepsilon^{3/2}"']
& \text{Allen--Cahn with }\Theta^{\mathrm h}W
  \arrow[d, "\varepsilon\to0"] \\
& \text{mean curvature flow of }\sigma^{\mathrm h}\,\mathrm{Per}(\,\cdot\,;\Omega)
\end{tikzcd}
\end{equation*}
The horizontal arrow is the content of Proposition~\ref{prop:first_delta}. The vertical one follows, under the corresponding energy convergence assumption, from \cite{LauxSimon2018}; see \cite{HenselLaux} for the case of a domain with boundary. The diagonal arrow, namely the joint limit in the regime $\delta\ll\varepsilon^{3/2}$, is our main result. In particular, in this regime the limits $\delta\to0$ and $\varepsilon\to0$ commute also at the level of the evolution.

As a by-product of our analysis, we also obtain the Gibbs--Thomson relation for the heterogeneous model (see Proposition~\ref{prop:GT}). The Lagrange multipliers associated with the mass-constrained minimizers of $\mathcal E_{\varepsilon_n,\delta_n}$ converge to $\frac{\sigma^{\mathrm h}}{b-a}$ times the mean curvature of the limiting interface. This extends the result of Luckhaus and Modica \cite{LuckhausModica1989} to oscillating potentials. Finally, we complement the analysis with numerical simulations in two dimensions (see Section~\ref{sec:numerics}), which compare the heterogeneous and the homogenized evolutions for different values of the ratio $\log\delta/\log\varepsilon$.

\subsection{Novelties and difficulties}

To the best of our knowledge, this is the first rigorous derivation of the sharp interface limit of the Allen--Cahn equation with a periodically oscillating potential in the supercritical regime. We now describe the main difficulties and the ideas we use to overcome them.

\smallskip
\noindent\emph{From $\Gamma$-convergence to convergence of gradient flows.}
Compactness of the solutions follows from the energy dissipation balance satisfied by solutions of~\eqref{eq:intro_AC}, together with uniform $L^\infty$ bounds. These yield a uniform bound in $BV(\Omega\times(0,T))$ for $\phi(u_n)$, where $\phi(z)\coloneqq\int_a^z\sqrt{2W(s)}\,\mathrm{d}s$, by a space--time version of the Modica--Mortola argument. This part holds in the full supercritical regime $\delta\ll\varepsilon$. The identification of the limit is more delicate. Our strategy follows the approach of \cite{LuckhausSturzenhecker1995,LauxSimon2018}, which requires passing to the limit in two terms: the time derivative $\partial_tu_n$, which yields the normal velocity, and the first variation of the energy along inner variations $\nabla u_n\cdot\psi$, which yields the mean curvature. Both steps rely on the energy convergence assumption
\begin{equation}\label{eq:intro_energy_convergence}
\lim_{n\to\infty}\int_0^T\mathcal E_{\varepsilon_n,\delta_n}\big(u_n(\cdot,t)\big)\,\mathrm{d}t
=\int_0^T\mathcal E^{\mathrm h}_0\big(u(\cdot,t)\big)\,\mathrm{d}t ,
\end{equation}
which upgrades the weak convergence of the diffuse surface measures to strict convergence. In turn, this allows us to apply Reshetnyak's continuity theorem.

\smallskip
\noindent\emph{Asymptotic equipartition with an oscillating potential.}
In the homogeneous case, the energy convergence assumption implies the equipartition of the energy between the potential and the gradient terms \cite{LuckhausModica1989}. This is the key tool to identify the limit of the stress tensor $\frac\varepsilon2|\nabla u_n|^2\mathrm{Id}-\varepsilon\nabla u_n\otimes\nabla u_n+\frac1\varepsilon\Theta^{\mathrm h}W(u_n)\mathrm{Id}$. In our setting, however,~\eqref{eq:intro_energy_convergence} concerns the heterogeneous energy, while equipartition is needed for the homogenized one. The first main novelty of the paper is an \emph{asymptotic equipartition principle for the homogenized potential} (Proposition~\ref{prop:equipartition}). Recovery sequences for $\mathcal E_{\varepsilon_n,\delta_n}$ are also recovery sequences for $\mathcal E^{\mathrm h}_{\varepsilon_n}$, provided $\delta_n\ll\varepsilon_n$. The proof uses a periodic corrector $f$ solving $\operatorname{div}_yf=\Theta-\Theta^{\mathrm h}$, which allows us to rewrite the difference $\mathcal E_{\varepsilon_n,\delta_n}(u_n)-\mathcal E^{\mathrm h}_{\varepsilon_n}(u_n)$, after an integration by parts, as a term of order $\delta_n/\varepsilon_n$.

\smallskip
\noindent\emph{The oscillating part of the first variation.}
Since $\Theta$ is merely measurable, the inner variations of $\mathcal E_{\varepsilon,\delta}$ cannot be computed directly. Indeed, they would involve $\nabla\Theta(x/\delta)$, which is not defined and, even for smooth $\Theta$, would be of order $\delta^{-1}$. We therefore split the $L^2$-gradient of the energy into the gradient of the homogenized energy, which is treated with the equipartition principle described above, and the remainder
\[
\int_0^T\!\!\int_\Omega\frac{1}{\varepsilon_n}\Big(\Theta\Big(\frac{x}{\delta_n}\Big)-\Theta^{\mathrm h}\Big)W'(u_n)\,\nabla u_n\cdot\psi\,\mathrm{d}x\,\mathrm{d}t .
\]
This remainder is not small a priori. The factor $\Theta(x/\delta_n)-\Theta^{\mathrm h}$ converges to zero only weakly-$*$, while the other factor concentrates on transition layers of width $\varepsilon_n$ and has total mass of order one. A direct estimate shows that this term vanishes when $\delta_n\ll\varepsilon_n^2$. To reach the regime $\delta_n\ll\varepsilon_n^{3/2}$, we write $\Theta-\Theta^{\mathrm h}$ as the Laplacian of a periodic function, and integrate by parts. We then exploit the parabolic $H^2$ estimates for solutions of~\eqref{eq:intro_AC}, which we derive with an explicit dependence on $\varepsilon$ and uniformly in $\delta$ (see Theorem~\ref{thm:existence_phase_field}). This is the only point of the proof where the assumption $\delta\ll\varepsilon^{3/2}$ is used (see Proposition~\ref{prop:dissipation}). All the other steps hold in the full supercritical regime $\delta\ll\varepsilon$. Whether the main result holds in the whole regime $\delta\ll\varepsilon$ remains an open question. The numerical experiments of Section~\ref{sec:numerics} suggest that the difference between the heterogeneous and the homogenized evolutions changes behavior around $\delta\sim\varepsilon^{3/2}$.

\smallskip
\noindent\emph{Low regularity of the heterogeneity.}
Since we only assume $\Theta$ to be measurable, bounded and bounded away from zero, which is the natural assumption for materials with inclusions, we cannot rely on the comparison principle-based arguments used for viscosity solutions in periodic media, which typically require some regularity of the coefficients. Our approach is variational, and all the estimates are derived from the gradient flow structure of~\eqref{eq:intro_AC}. In particular, we prove existence of solutions and uniform $L^\infty$ bounds by means of a minimizing movement scheme, for a class of Carath\'eodory potentials $W(y,z)$ which is more general than the multiplicative one in~\eqref{eq:intro_energy}.

\section{Literature review}\label{sec:literature}

\noindent\textbf{Phase transitions and homogenization.}
The $\Gamma$-convergence of the Modica--Mortola functional to the perimeter goes back to \cite{ModicaMortola1977,Modica1987}, and was extended to vector-valued functions and multiple phases in \cite{Sternberg1988,FonsecaTartar1989,Baldo1990}. The Gibbs--Thomson relation was derived in \cite{LuckhausModica1989}, and potentials with wells depending on the position were studied in \cite{CristoferiGravina2021,CristoferiFonsecaGanediSub}. The interaction between homogenization and phase separation was first studied in \cite{AnsiniBraidesChiadoPiat2002,AnsiniBraidesChiadoPiat2003}, with the heterogeneity in the singular perturbation, and in \cite{BraidesZeppieri2009} for a one-dimensional model. For oscillating potentials, the critical regime $\varepsilon\sim\delta$ was characterized in \cite{CristoferiFonsecaHagertyPopovici2019} (see \cite{Marziani2022} for the stochastic case), the subcritical regime in \cite{CristoferiFonsecaGanediSub}, and the supercritical regime in \cite{Hagerty2018} for $\delta\ll\varepsilon^{3/2}$ and in \cite{CristoferiFonsecaGanediSup} for $\delta\ll\varepsilon$.

\medskip
\noindent\textbf{Sharp interface limits of the Allen--Cahn equation.}
The convergence of the Allen--Cahn equation \cite{AllenCahn1979} to mean curvature flow was derived formally in \cite{RubinsteinSternbergKeller1989}, and proved rigorously for smooth evolutions in \cite{BronsardKohn1991,deMottoniSchatzman1995,Chen1992}. Beyond singularities, convergence was established towards viscosity solutions \cite{EvansSonerSouganidis1992,BarlesSonerSouganidis1993}, which are unique but may fatten, and towards Brakke flows \cite{Ilmanen1993,Tonegawa2003}, which exist unconditionally but are highly non-unique. Genuine non-uniqueness of weak solutions after singularities was observed in \cite{AngenentChoppIlmanen1995}.

\medskip
\noindent\textbf{Gradient flows and BV solutions.}
Mean curvature flow as the gradient flow of the perimeter was constructed by minimizing movements in \cite{AlmgrenTaylorWang1993,LuckhausSturzenhecker1995}, where the notion of BV solution was introduced, conditionally on the convergence of the time-integrated perimeters. The relation between $\Gamma$-convergence of energies and convergence of gradient flows was investigated in \cite{SandierSerfaty2004,Serfaty2011,Le2008}. BV solutions were obtained as limits of the thresholding scheme \cite{LauxOtto2016} and of the Allen--Cahn equation \cite{LauxSimon2018}, under an energy convergence assumption of the type~\eqref{eq:intro_energy_convergence}. Relative entropy methods yield convergence rates towards strong solutions \cite{FischerLauxSimon2020}, and weak--strong uniqueness of BV solutions \cite{FischerHenselLauxSimon}, also for constant contact angles \cite{HenselLaux}.

\medskip
\noindent\textbf{Interfaces in heterogeneous media.}
The homogenization of fronts in periodic media has mostly been studied for sharp interface models with periodic forcing, in the framework of viscosity solutions \cite{LionsSouganidis2005,DirrKaraliYip2008,BarlesCesaroniNovaga2011,CaffarelliMonneau2014}. For the Allen--Cahn equation in the critical regime, periodic mobilities were treated in \cite{Morfe2022}, and the emergence of discontinuous surface tensions, degenerate mobilities and pinning was shown in \cite{FeldmanMorfe2023}. In contrast, we consider the diffuse interface model in the supercritical regime, with heterogeneities that are only measurable.


\section{Assumptions and main results}

\subsection{Assumptions}

In this section, we introduce the framework of our investigation.
We start by stating the main assumptions that we will use throughout the paper.
 Let $\Omega\subset\R^d$, $d\geq 2$, be an open and bounded set with boundary of class $C^2$.
 \begin{enumerate}[label=(H\arabic*), ref=(H\arabic*)]
  \item \label{H1} Let $W:\R\to[0,\infty)$ be a continuous function such that there exist $a< b\in\R$ such that $W(z)=0$ if and only if $z\in\{a,b\}$. Moreover, there exists $R>0$ such that
                \[
                    W(z) \geq \frac{1}{R}|z|,
                \]
                for all $z\in\R$ with $|z|\geq R$;
  \item \label{H2} The function $z\mapsto W(z)$ is of class $C^{2,1}_\mathrm{loc}$, and $W''(a)>0$, $W''(b)>0$;
  \item \label{H3} The function $\Theta \colon Y \to \R$ is measurable and $Y$-periodic, where $Y\subset\R^d$ is a set with the tiling property in $\R^d$.
  Moreover, there exists $C_\Theta>0$ such that
  \[
  \frac{1}{C_\Theta} \leq \Theta(x) \leq C_\Theta,
  \]
  for a.e. $x\in\R^d$.
\end{enumerate}
\vspace{0.3cm}

We now comment on our assumptions.

\begin{remark}
The regularity of the boundary of $\Omega$ is needed only for the parabolic regularity of our equation.
As an alternative, we can assume $\Omega$ to be convex, without any requirement on the regularity of its boundary.
\end{remark}

\begin{remark}
The growth from below of $W$ required in \ref{H1} is needed in order to ensure that the compactness and the $\Gamma$-convergence result holds (see Theorem \ref{thm:Gamma_convergence}).
Note that for the $\Gamma$-convergence result to hold, we only need a linear control from below at infinity.
\end{remark}

\begin{remark}
The regularity requirement in \ref{H2} is needed for technical reasons.
Note that, in order to have a solution to the phase-field problem, we only need $W$ to be $C^1$ just for integrability reasons of the weak formulation.
\end{remark}

\begin{remark}
The bounds in \ref{H3} is needed in order to avoid degeneracies of the potential, as well as of the equations under investigation.
\end{remark}


\subsection{Set-up of the problem}

Here, we introduce all the definitions for the solutions of the several equations that we will investigate.
First, we clarify a notation that will be extensively used in the paper. Given a function $f:\Omega\times[0,T]\to\R$, we denote its gradient by $(\nabla f, \partial_t f)\in \R^{d}\times\R$.
Namely, $\nabla f$ denotes the \emph{spatial} partial derivatives, while $\partial_t f$ the \emph{temporal} partial derivative.\\

\textbf{The phase--field gradient flow.}

For $\e>0$ and $\delta>0$, we consider the energy $\mathcal{E}_{\e,\delta}:L^1(\Omega)\to[0,\infty]$ defined as
\begin{equation}\label{eq:hetero-energy-full}
  \mathcal{E}_{\e,\delta}(u)
  = \int_\Omega \left[
      \frac{1}{\e}\Theta\!\left(\frac{x}{\delta}\right) W(u)
      + \frac{\e}{2}\,|\nabla u|^2
    \right]\,\dd x,
\end{equation}
for $u\in H^1(\Omega)$, and $+\infty$ else in $L^1(\Omega)$.
We now introduce the notion of weak solution of the heterogeneous Allen--Cahn equation
\begin{equation}\label{eq:GF_phase_field_strong}
  \partial_t u
  = \Delta u
    - \frac{1}{\e^2}\,\Theta\!\left(\frac{x}{\delta}\right) W'(u)
  \qquad\text{in }\Omega\times(0,T),
\end{equation}
that we will use in this paper.

\begin{definition}\label{def:GF_phase_field}
  Fix $\varepsilon, \delta>0$.
  A function
      \[
    u \in H^1\big((0,T);L^2(\Omega)\big)
           \cap L^2\big((0,T);H^1(\Omega)\big)
  \]
  is said to be a \emph{weak solution} of \eqref{eq:GF_phase_field_strong} with initial data $u^0 \in H^1 (\Om) \cap L^\infty (\Om)$ if
  \begin{enumerate}
    \item $u(\cdot,0)=u^0$ in $L^2(\Omega)$;
    \item  For every $\varphi\in C^1_c(\overline{\Omega}\times[0,T))$, it holds that
    \begin{equation}\label{eq:GF_phase_field_weak}
    \int_0^T\int_\Omega \partial_t u\,\varphi\,\dd x \, \dd t
        = -\int_0^T\int_\Omega
            \left( \nabla u\cdot\nabla\varphi
                   + \frac{1}{\e^2}\,\Theta\!\left(\frac{x}{\delta}\right)
                     W'(u)\,\varphi
            \right)\,\dd x \, \dd t.
\end{equation}
  \end{enumerate}
\end{definition}

\begin{remark}
Note that we require the test function to vanish near $t=T$, but not near $t=0$, since we need to be able to match the initial condition.
\end{remark}

\begin{remark}
Note that our regularity requirement on the initial data, namely being $H^1(\Omega)$, is compatible with the regularity we ask (and will prove in Theorem \ref{thm:existence_phase_field}) on the solution.
Indeed, asking $u^0$ to be merely in $L^2(\Omega)$ will, in general, not ensure the regularity of the solution.

All of the above remarks hold true also for the definition of weak solution for the homogenized equation (see Definition \ref{def:GF_homog}).
\end{remark}

We will see in Theorem \ref{thm:existence_phase_field} that \eqref{eq:GF_phase_field_strong} admits a weak solution in the above sense.\\


\vspace{0.5em}
\textbf{The homogenized phase--field gradient flow.}

For $\e>0$, define the \emph{homogenized energy} $\mathcal{E}^\mathrm{h}_{\e}:L^1(\Omega)\to[0,\infty]$ as
\begin{equation}\label{eq:hom-energy-full}
  \mathcal{E}^\mathrm{h}_{\e}(u)
  = \int_\Omega \left[
      \frac{1}{\e}\Theta^\mathrm{h} W(u)
      + \frac{\e}{2}\,|\nabla u|^2
    \right]\,\dd x,
\end{equation}
for $u\in H^1(\Omega)$, and $+\infty$ else in $L^1(\Omega)$, where
\begin{equation}\label{eq:hom_pot}
\Theta^\mathrm{h}\coloneqq \frac{1}{|Y|}\int_Y \Theta(y) \dd y.
\end{equation}
As we did in Definition \ref{def:GF_phase_field}, we specify what types of solutions of the $L^2$ gradient flow of $\mathcal{E}^\mathrm{h}_{\e}$
\begin{equation}\label{eq:GF_homog_strong}
  \partial_t u
  = \Delta u
    - \frac{1}{\e^2}\,\Theta^\mathrm{h} W'(u)
  \qquad\text{in }\Omega\times(0,T),
\end{equation}
we consider.

\begin{definition}\label{def:GF_homog}
  Fix $\varepsilon>0$. A function
    \[
    u \in H^1\big((0,T);L^2(\Omega)\big)
           \cap L^2\big((0,T);H^1(\Omega)\big)
  \]
  is said to be a \emph{weak solution} of \eqref{eq:GF_homog_strong} with initial data $u^0 \in H^1 (\Om) \cap L^\infty (\Om)$ if
  \begin{enumerate}
    \item $u(\cdot,0)=u^0$ in $L^2(\Omega)$;
    For every $\varphi\in C^1_c(\overline{\Omega}\times[0,T))$, it holds that
    \begin{equation}\label{eq:GF_homog_weak}
    \int_0^T\int_\Omega \partial_t u\,\varphi\,\dd x \, \dd t
        = -\int_0^T\int_\Omega
            \left( \nabla u\cdot\nabla\varphi
                   + \frac{1}{\e^2}\,\Theta^\mathrm{h}
                     W'(u)\,\varphi
            \right)\,\dd x \, \dd t.
\end{equation}
  \end{enumerate}
\end{definition}

The existence of a solution to the above equation will follow by Proposition \ref{prop:first_delta}, as well as uniqueness of such a solution.\\


\vspace{0.5em}
\textbf{The limiting mean--curvature flow.}

We first introduce the limiting energy.
We define the \emph{homogenized surface tension} constant as
\begin{equation}\label{eq:sigma}
\sigma^\mathrm{h}
    = \sqrt{\Theta^\mathrm{h}} \int_{a}^{b} \sqrt{2W(s)}\,\dd s,
\end{equation}
where $\Theta^\mathrm{h}$ is defined in \eqref{eq:hom_pot}.
Note that the difference with respect to the `usual' surface tension is due to the fact that in the energy $\mathcal{E}_{\e,\delta}$ we have a factor $1/2$ in front of the singular perturbation.
For sets of finite perimeter $B\subset\Omega$, we define the \emph{sharp--interface energy} as
\begin{equation}
  \mathcal{E}^\mathrm{h}_0(u_B) \coloneqq \sigma^\mathrm{h}\Per(B;\Omega),
\end{equation}
where
\[
u_{B}\coloneqq a \ca_{\Omega\setminus B} + b\ca_B,
\]
and $\ca_B$ denotes the characteristic function of $B$, and $\Per(B;\Omega)$ the perimeter of $B$ in $\Omega$ (see \cite{MaggiBook} for an introduction to sets of finite perimeter).
We would like to consider the gradient flow of the energy $\mathcal{E}^\mathrm{h}_0$.
Formally, this writes as
\begin{equation}\label{eq:strong_MCF}
\partial_t u_{B(t)} = - (b-a) \mathrm{H}_{\partial^* B(t)},
\end{equation}
where $t\mapsto u(t)\in BV(\Omega;\{a,b\})$, $B(t)\coloneqq \{u(t) = b\}$, and $\mathrm{H}_{\partial B(t)}$ denotes the weak mean--curvature vector of $\partial^* B(t)$.
\[
\int_{\partial^*B(t)} \mathrm{H}_{\partial B(t)}(x) \cdot X(x) \dd\mathcal{H}^{d-1}(x)
    = \int_{\partial^*B(t)}  [\mathrm{Id} - \nu_{\partial^* B(t)}(x) \otimes \nu_{\partial^* B(t)}(x)] : \nabla X(x) \, \dd\mathcal{H}^{d-1}(x).
\]
Note that the limiting velocity equals the mean curvature, with unit mobility. This is the classical
fact that the Allen--Cahn velocity law does not depend on the potential.
We now introduce the weak notion of solution of the equation \eqref{eq:strong_MCF} that we consider in this paper.

\begin{definition}\label{def:BV_solution}
  Fix $T>0$, and a set $B_0\subset\Omega$ of finite perimeter in $\Omega$.
  A family of sets of finite perimeter $\{B(t)\}_{t\in[0,T]}$ is said to be a \emph{BV solution to the mean--curvature flow of $\mathcal{E}^\mathrm{h}_0$} in $(0,T)$ with initial data $B_0$ if
  \begin{itemize}
    \item[(1)] $\ca_{B(\cdot)}\in C^{\frac12}([0,T];L^1(\Omega))\cap BV(\Omega\times(0,T))$,
    \item[(2)] $B(0)=B_0$ in $L^1(\Omega)$;
    \item[(3)] There exists
    \[
    V\in L^2\big(|D \ca_{B(\cdot)}|\otimes\mathcal L^1_{(0,T)}\big)
    \]
    such that,for a.e. $S\in(0,T)$ and for all $\varphi\in C^\infty_c(\overline{\Omega}\times[0,S])$, we get
    \begin{align*}
    \int_{B(S)} \varphi(x,S)\dd x &- \int_{B(0)} \varphi(x,0)\dd x \\
    &= \int_0^S \int_{B(t)} \partial_t\varphi(x,t) \dd x\, \dd t
        -\int_0^S \int_\Omega V(x,t) \varphi(x,t) \dd |D\ca_{B(t)}|\, \dd t;
    \end{align*}
    \item[(4)] For all $\varphi\in C^1(\overline{\Omega};\R^d)$ with $\varphi\cdot\nu_{\partial\Omega}=0$ on $\partial\Omega$, we get
    \begin{align}\label{eq:weak_MCF}
    \int_{\partial^*B(t)} & V(x,t) (\varphi(x)\cdot \nu_{\partial^* B(t)}) \dd\mathcal{H}^{d-1}(x) \nonumber\\
    &\hspace{1cm}=
    - \int_{\partial^*B(t)} \,[\mathrm{Id} - \nu_{\partial^* B(t)}(x) \otimes \nu_{\partial^* B(t)}(x) ] : \nabla \varphi(x)  \dd\mathcal{H}^{d-1}(x),
    \end{align}
    for a.e. $t\in(0,T)$.
  \end{itemize}
\end{definition}

\begin{remark}\label{rem:curvature}
As a corollary of our main result (see Theorem \ref{thm:main_BV}) we will obtain that for a.e. $t\in(0,T)$, the set $B(t)$ admits a weak mean curvature . In particular, for a.e. $t\in(0,T)$, it is possible to write
\[
\int_{\partial^*B(t)}  V(x,t) (\varphi(x)\cdot \nu_{\partial^* B(t)}) \dd\mathcal{H}^{d-1}(x)
    =
    - \int_{\partial^*B(t)}  \mathrm{H}_{\partial B(t)}(x)\cdot \varphi(x) \, \dd\mathcal{H}^{d-1}(x),
\]
for all $\varphi\in C^1(\overline{\Omega};\R^d)$ with $\varphi\cdot\nu_{\partial\Omega}=0$ on $\partial\Omega$.
\end{remark}

\begin{remark}
Condition (3) expresses the fact that $V$ is a \emph{normal velocity} to $\partial\ca_{B(\cdot)}$.
Indeed, consider the function
\[
f(t)\coloneqq \int_\Omega \ca_{B(t)}(x)\,\varphi(x,t)\dd x.
\]
Formally (this can be made rigorous if the family of sets if regular enough), we get that
\begin{align*}
f(T) - f(0) &= \int_0^T f'(t)\dd t \\
&= \int_0^T \int_\Omega \partial_t u_{B(t)}(x)\,\varphi(x,t)\dd x\, \dd t
    + \int_0^T \int_\Omega u_{B(t)}(x)\,\partial_t\varphi(x,t)\dd x\, \dd t.
\end{align*}
Thus, condition (3) is a way of stating that
\[
V(x,t)|D \ca_{B(t)}|\restr \Omega =  -\partial_t u_{B(t)}(x)
\]
in the weak sense of measures.
For this reason, it is fundamental that the space of test functions that we use is $C^\infty_c(\overline{\Omega}\times[0,S])$ and not merely $C^\infty_c(\overline{\Omega}\times[0,S))$, since we need to integrate by parts.
\end{remark}

\begin{remark}
Note that in (4) there is no integration by parts in time, and therefore no boundary term at $t=0$ or $t=T$. Consequently, all of the following classes of test functions give equivalent formulations, provided $\varphi\cdot \nu_{\partial\Omega}=0$ on $\partial\Omega$:
\[
C^1(\overline\Omega\times[0,T];\mathbb R^d),\quad\quad
C^1_c(\overline\Omega\times[0,T);\mathbb R^d),\quad\quad
C^1_c(\overline\Omega\times(0,T);\mathbb R^d).
\]
Moreover, as for the phase-field equation, we can equivalently state the notion of weak solution in (4) by using test functions $\varphi\in C^1_c(\overline{\Omega}\times[0,T);\R^d)$ with $\varphi\cdot\nu_{\partial\Omega}=0$ on $\partial\Omega$.    
\end{remark}

\begin{remark}
Note that in the above formulation we use the \emph{outer} unit normal to the set $B(t)$.
In other sources in the literature, the authors use the inner outer normal.
This reflect in having either a different sign in the equation or in considering the set $\Omega\setminus B(t)$, instead.
\end{remark}

\begin{remark}
As a by-product of our main result (see Theorem \ref{thm:main_BV}), we will obtain that there exists a BV solution to the mean-curvature flow of $\mathcal{E}^\mathrm{h}_0$.
\end{remark}


\subsection{Main results}

We are now in position to present the main results of the manuscript.
We start with the existence of a solution to the phase--field gradient flow.

\begin{theorem}\label{thm:existence_phase_field}
Assume that \textup{\ref{H1}}, \textup{\ref{H2}}, and \textup{\ref{H3}} hold.
Let $\varepsilon, \delta>0$, and $T>0$.
Let $u^0\in H^1(\Omega)\cap L^\infty(\Omega)$ be such that
\[
\mathcal{E}_{\e,\delta}(u^0) < \infty.
\]
Then, there exists a weak solution of the heterogeneous Allen--Cahn equation \eqref{eq:GF_phase_field_strong} with initial data $u^0$. 
The solution \(u\) is in 
\[
    H^1((0,T);L^2(\Omega)) \cap L^2((0,T);H^2(\Omega)) \cap L^\infty (\Omega \times (0,T)),
\]
and there exists a \(K>0\) depending only on \(W\) and $\|u^0\|_\infty$, independent of \(\e,\delta\) such that 
\begin{equation}
    \label{eq:Linfinity_bound}
    \|u\|_{L^\infty((0,T)\times \Omega)}\leq K.
\end{equation}

Furthermore, we also have the estimate
\begin{equation}
\label{eq:quant_H^2_evol}
\int_0^T\|u(t)\|_{H^2(\Omega)}^2\,\dd t \leq C(\Omega,T,K)\left(1 + \frac{\mathcal{E}_{\e,\delta} (u^0)}{\e} +\frac{\mathcal{E}_{\e,\delta} (u^0)}{\e^3}\right) .
\end{equation}

Finally, the solution satisfies the so-called \emph{energy--dissipation balance}
      \begin{equation}\label{eq:EDI_phase_field}
        \mathcal{E}_{\e,\delta}\big(u(\cdot,S)\big)
        + \int_0^S\!\!\int_\Omega
            \e\,|\partial_t u|^2\,\dd x \, \dd t
        = \mathcal{E}_{\e,\delta}(u^0),
      \end{equation}
      for every $S\in(0,T)$.
\end{theorem}

The proof of this result will be given in Section \ref{sec:proof_existence}.

\begin{remark}
Note that the proof we provide holds for a more general class of potentials.
In particular, we do not require it to depend on the spatial variable in a multiplicative way.
\end{remark}

\begin{remark}
In particular, by density of smooth functions, the above result yields that we can use the solution itself as a test function.
This will be repetitively used throughout the manuscript.
\end{remark}

\begin{remark}
Note that it is the gradient flow structure of the equation that ensures the validity of \eqref{eq:EDI_phase_field} which, in turn, will ensure the existence of a limiting family of sets (see Theorem \ref{thm:main_cmpt}).
In particular, since our gradient flow takes place in a Hilbert space, \eqref{eq:EDI_phase_field} is equivalent to being a weak solution to the equation \eqref{eq:GF_phase_field_strong}.
\end{remark}

We now turn our attention to the convergence of solutions of the phase--field gradient flow to solutions of the mean--curvature flow.
First, we state pre-compactness of the sequence of weak solutions to \eqref{eq:GF_phase_field_strong} under well preparedness of the initial data.

\begin{theorem}\label{thm:main_cmpt}
Assume that \textup{\ref{H1}}, \textup{\ref{H2}}, and \textup{\ref{H3}} hold.
Let $\{\varepsilon_n\}_n, \{\delta_n\}_n\subset(0,\infty)$ be two sequences such that $\varepsilon_n\to0$ as $n\to\infty$.
Let $\{u^0_n\}_n\subset H^1(\Omega)\cap L^\infty(\Omega)$. Fix $T>0$, and, for each $n\in\N$, denote by $u_n$ the weak solution to \eqref{eq:GF_phase_field_strong} with initial data $u^0_n$.
Assume that
\begin{equation}\label{eq:ass_bound_energies}
\sup_{n\in\N} \mathcal{E}_{\e_n,\delta_n}(u^0_n) < \infty,
\end{equation}
\begin{equation}\label{eq:ass_bound_data}
\sup_{n\in\N}\|u^0_n\|_{L^\infty(\Omega)} < \infty.
\end{equation}
Then, there exist a subsequence $\{n_k\}_k$ and $u\in BV(\Omega\times(0,T))$ such that
    \[
      u_{n_k} \to u
    \]
    strongly in $L^1(\Omega\times[0,T])$ as $k\to\infty$.
\end{theorem}

\begin{remark}
The proof of Theorem \ref{thm:main_cmpt} only uses the energy dissipation balance \eqref{eq:EDI_phase_field} and the bounds \textup{\ref{H3}}. In particular, it holds for any choice of $\{\delta_n\}_n\subset(0,\infty)$.
\end{remark}

The proof of Theorem \ref{thm:main_cmpt} will be given in Section \ref{sec:proof_main_cmpt}.

Under additional assumptions, we are able to prove that the limiting family of sets is a BV-solution to the homogenized mean curvature flow.

\begin{theorem}\label{thm:main_BV}
Assume that \textup{\ref{H1}}, \textup{\ref{H2}}, and \textup{\ref{H3}} hold.
Let $\{\varepsilon_n\}_n, \{\delta_n\}_n\subset(0,\infty)$ be two infinitesimal sequences such that
\[
\delta_n\ll\varepsilon_n^{3/2}.
\]
Fix $T>0$, and let $\{u^0_n\}_n\subset H^1(\Omega)\cap L^\infty(\Omega)$.
For each $n\in\N$, denote by $u_n$ a weak solution to \eqref{eq:GF_phase_field_strong} with initial data $u^0_n$.
Assume that:
\begin{itemize}
  \item[(i)] There exists a set $B_0\subset\Omega$ of finite perimeter in $\Omega$ such that $u^0_n\to u_{B_0}$ strongly in $L^1(\Omega)$;
  \item[(ii)] It holds that
    \begin{equation}\label{eq:assumption_conv_initial_energy}
  \lim_{n\to\infty} \mathcal{E}_{\e_n,\delta_n}(u^0_n)= \mathcal{E}^\mathrm{h}_0(u_{B_0}).
  \end{equation}
  \item[(iii)] We have the bound
    \begin{equation}\label{eq:ass_bound_data_1}
        \sup_{n\in\N}\|u^0_n\|_{L^\infty(\Omega)} < \infty;
    \end{equation}
  \item[(iv)] The following holds:
  \begin{equation}\label{eq:assumption_conv_average_energy}
      \lim_{n\to\infty}\int_0^T \mathcal{E}_{\e_n,\delta_n}\big(u_n(\cdot,t)\big)\,\dd t
      = \int_0^T \mathcal{E}^\mathrm{h}_0\big(u_{B(t)}\big)\,\dd t.
    \end{equation}
\end{itemize} 
Then, the family of sets $\{B(t)\}_{t\in[0,T]}$ given by Theorem \ref{thm:main_cmpt} is a BV--solution to the mean--curvature flow of $\mathcal{E}^\mathrm{h}_0$ with initial data $B_0$.
\end{theorem}

\begin{remark}
Conditions (i) and (ii) are usually referred to as \emph{well-preparedness of the initial data}.
Note that, thanks to the limsup of the $\Gamma$-limit result Theorem \ref{thm:Gamma_convergence}, given any set $B_0\subset\Omega$ of finite perimeter in $\Omega$ , there exists a sequence $\{u_n\}_n\subset L^1(\Omega)$ satisfying them.
\end{remark}

\begin{remark}
Condition \eqref{eq:assumption_conv_initial_energy} and \eqref{eq:assumption_conv_average_energy} is required in order to prevent loss of surface area in the limit. Indeed, it might happens that multiple approximate surfaces collapse, a phenomenon that cannot be detected with the notion of mean curvature of sets.
\end{remark}

\begin{remark}\label{rem:full_sequence}
Note that we are not able to prove convergence of the full sequence $\{u_n\}_n$,
since uniqueness of BV solutions to mean curvature flow starting from
$\mathcal{E}^{\mathrm h}_0$ is not known in general. In fact, weak solutions to mean
curvature flow may genuinely be non-unique after the onset of singularities
(see, e.g., \cite{AngenentChoppIlmanen1995}).
Nevertheless, BV solutions satisfying the sharp energy dissipation inequality
enjoy a weak--strong uniqueness principle \cite{FischerHenselLauxSimon,HenselLaux}:
if a strong solution $(\Sigma(t))_{t\in[0,T^*)}$ of mean curvature flow with the same
initial datum exists, then any such BV solution coincides with it on $[0,T^*)$.
Since every subsequence of $\{u_n\}_n$ admits a further subsequence converging to a
BV solution in this class, the full sequence $\{u_n\}_n$ converges to the strong
solution on $[0,T^*)$.
We refer to \cite{Chen1992,deMottoniSchatzman1995} for classical results on the
convergence of the Allen--Cahn equation to smooth mean curvature flow before the
onset of singularities, to \cite{EvansSonerSouganidis1992,Ilmanen1993} for
convergence to viscosity and Brakke solutions, respectively, and to
\cite{FischerLauxSimon2020} for a relative entropy proof of convergence, with rates,
towards strong solutions for well-prepared initial data, which does not require the
energy convergence assumption of \cite{LauxSimon2018}.
\end{remark}

The proof of Theorem \ref{thm:main_BV} will be given in Section \ref{sec:proof_main_BV} and hinges on two results of interest in their own.
The first key result is the \emph{asymptotic equipartition principle} for the homogenized energy, and will be proved in Section \ref{sec:equipartition}.

\begin{proposition}\label{prop:equipartition}
Let $\{\e_n\}_n, \{\delta_n\}_n\subset(0,\infty)$ be two infinitesimal sequences such that
\[
\delta_n\ll\e_n.
\]
Let $\{u_n\}_n\subset H^1(\Omega)$ with $u_n\to u$ in $L^1(\Omega)$ for some $u\in BV(\Omega;\{a,b\})$ be such that
\[
\lim_{n\to\infty} \mathcal{E}_{\e_n,\delta_n}(u_n) = \mathcal{E}^\mathrm{h}_0(u),\quad\quad\quad
\sup_{n\in\N}\|u_n\|_{L^\infty(\Omega)}<\infty.
\]
Assuming \textup{\ref{H1}}, \textup{\ref{H2}}, \textup{\ref{H3}}, we have
\begin{equation}\label{eq:conv_meas_1}
\left[ \frac{\e_n}{2} | \nabla u_n |^2 - \frac{1}{\e_n} \Theta^\mathrm{h} W(u_n) \right] \mathcal{L}^d \restr \Omega \overset{*}{\rightharpoonup} 0,
\end{equation}
\begin{equation}\label{eq:conv_meas_2}
\left[ \sqrt{\frac{\e_n}{2}} | \nabla u_n | - \frac{1}{\sqrt{\e_n}} \sqrt{\Theta^\mathrm{h} W(u_n)} \right] \mathcal{L}^d \restr \Omega \overset{*}{\rightharpoonup} 0,
\end{equation}
\begin{equation}\label{eq:conv_meas_3}
   \frac{\e_n}{2} | \nabla u_n |^2 \mathcal{L}^d \restr \Om \overset{*}{\rightharpoonup} \frac{1}{2} \sigma^\mathrm{h} | D \ca_B| \restr \Omega
\end{equation}
\begin{equation}\label{eq:conv_meas_4}
    \frac{1}{\e_n} \Theta^\mathrm{h} W(u_n) \mathcal{L}^d \restr \Om \overset{*}{\rightharpoonup} \frac{1}{2} \sigma^\mathrm{h} | D \ca_B|  \restr \Omega,
\end{equation}
in $\mathcal{M}(\Omega)$, as $n\to\infty$.
\end{proposition}

\begin{remark}
Note that in the above result, if we assume that
\[
\lim_{n\to\infty} \mathcal{E}^{\mathrm{h}}_{\e_n}(u_n) = \mathcal{E}^\mathrm{h}_0(u),
\]
then the result is a classical one and was proved by Luckhaus and Modica in \cite{LuckhausModica1989}. The novelty of the result is in proving that the same holds under the assumption of convergence of the energy with oscillating potential.
\end{remark}

The second is the following the asymptotic behavior of the dissipation term, where we prove that the contribution of the oscillations of $\Theta$ is asymptotically negligible.

\begin{proposition}\label{prop:dissipation}
Under the assumptions of Theorem \ref{thm:main_BV}, it holds that
    \[
    \lim_{n \to \infty} \int_0^T \int_\Omega \nabla \mathcal{E}_{\varepsilon_n,\delta_n} (u_n)\, ( \nabla u_n \cdot \psi) \, \dd x \, \dd t
    - \int_\Om \sigma^\mathrm{h} [(\mathrm{Id} - \nu_{B(t)} \otimes \nu_{B(t)}) : \nabla \psi(\cdot,t) ] \, \dd | D \ca_{B(t)} |
    \]
for all $\psi\in C^1_c(\overline\Omega\times[0,T);\R^d)$ with $\psi\cdot\nu_{\partial\Omega}=0$ on $\partial\Omega$, where
\[
\nabla \mathcal{E}_{\varepsilon_n,\delta_n} (u_n) \coloneqq - \varepsilon_n \Delta u_n + \frac{1}{\e_n} \Theta \left( \frac{x}{\delta_n} \right) W'(u_n),
\]
is the $L^2$ gradient of the energy $\mathcal{E}_{\varepsilon_n,\delta_n}$, and $\mathrm{H}_{B(t)}$ denotes the mean--curvature of the set $B(t)$.
\end{proposition}

The proof of Proposition \ref{prop:dissipation} will be given in Section \ref{sec:diss}.

\begin{remark}
This result is the technical point where the assumption $\delta\ll\varepsilon^{3/2}$ plays a role. Indeed, all of the other results needed for the proof of Theorem \ref{thm:main_BV} only require $\delta\ll\varepsilon$.
\end{remark}

A corollary of our main result is the so-called \emph{Gibbs-Thomson relation}, that will be proved in Section \ref{sec:GT}.

\begin{proposition}\label{prop:GT}
    Assume \textup{\ref{H1}}, \textup{\ref{H2}}, \textup{\ref{H3}}, and that $\Omega$ is connected.
    
    Let $\{\e_n\}_n, \{\delta_n\}_n\subset(0,\infty)$ be two infinitesimal sequences such that $\delta_n \ll \varepsilon_n^{3/2}$. For each $n \in \N$, let $u_n \in H^1(\Omega)$ be a minimizer for $\mathcal{E}_{\varepsilon_n, \delta_n}$ subject to the constraint
    $$ \dashint_\Omega u_n \dd x = m \in (a,b), $$
    so that
    \begin{equation}\label{eq:EL_GT}
        \lambda_n = \e_n \Delta u_n - \frac{1}{\e_n} \Theta \left( \frac{x}{\delta_n} \right) W'(u_n),
    \end{equation}
    where $\lambda_n$ is the Lagrange multiplier associated to the mass constraint.
    
    Assume that $u_n \to u^0 = a \ca_{\Omega \setminus B} + b \ca_B \in BV(\Omega)$ in $L^1 (\Omega)$, that
    \begin{equation}\label{eq:energy_conv_GT}
        \lim_{n\to\infty}\mathcal{E}_{\e_n,\delta_n}(u_n) = \mathcal{E}^\mathrm{h}_0(u^0),
    \end{equation}
    and that $\partial B \cap \Omega$ is of class $C^2$. Then, we have
    \begin{equation*}
        \lim_{n \to \infty} \lambda_n = \lambda_0 = \frac{\sigma^\mathrm{h}}{b-a} \mathrm{div} \nu_B = - \frac{\sigma^\mathrm{h}}{b-a} \mathrm{H}_B,
    \end{equation*}
    where $\nu_B \coloneqq D \ca_B / | D \ca_B|$ and $\mathrm{H}_B = - \mathrm{div} \nu_B$ is the mean curvature of $\partial B$.
\end{proposition}

Finally, we note that our result of Theorem \ref{thm:main_BV} can be stated as follows: in the regime $\delta\ll\e^{3/2}$, the limiting equation is the same as the one obtained when first sending the parameter $\delta$ to zero while keeping $\varepsilon$ fixed, and then sending $\varepsilon$ to zero.
This statement is mathematically justified by the following result.

\begin{proposition}\label{prop:first_delta}
Assume \textup{\ref{H1}}, \textup{\ref{H2}}, and \textup{\ref{H3}}.
Fix $T>0$, $\varepsilon>0$, and let $\{\delta_n\}_n\subset(0,\infty)$ be an infinitesimal sequence. Then, the unique weak solution to \eqref{eq:GF_phase_field_strong} convergences to the unique weak solution to \eqref{eq:GF_homog_strong} weakly in $L^2(0,T;H^2(\Omega))$ and strongly in $L^2(0,T;H^1(\Omega))\cap C([0,T];L^2(\Omega))$.
\end{proposition}

The proof of this result will be given in Section \ref{sec:proof_first_delta}.\\


\subsection{Ideas of strategy of the proofs and plan of the paper}\label{sec:strategy}

The proof of Theorem~\ref{thm:main_BV} follows the strategy of Luckhaus and Sturzenhecker \cite{LuckhausSturzenhecker1995} and Laux and Simon \cite{LauxSimon2018}: one passes to the limit separately in the time derivative, which gives the normal velocity, and in the first variation of the energy along inner variations, which gives the mean curvature, using the energy convergence assumption~\eqref{eq:assumption_conv_average_energy} and the resulting equipartition of the energy. In our setting, two obstructions arise:
\begin{itemize}
\item[(i)] the energy convergence assumption concerns the heterogeneous energy $\mathcal E_{\varepsilon,\delta}$, while the natural object in the limit is the homogenized one;
\item[(ii)] since $\Theta$ is merely measurable, the inner variations of $\mathcal E_{\varepsilon,\delta}$ cannot be computed directly. Even for smooth $\Theta$, they would contain the term $\delta^{-1}\nabla\Theta(x/\delta)$, which blows up.
\end{itemize}
We overcome both by comparing the heterogeneous problem with the homogenized one at every step. The comparison uses periodic correctors, which convert the oscillations of $\Theta(x/\delta)$ into powers of $\delta$ after integration by parts. Balancing these against the negative powers of $\varepsilon$ coming from the derivatives of $u$ is what produces the conditions $\delta\ll\varepsilon$ and $\delta\ll\varepsilon^{3/2}$. We now describe the main steps.\\

\smallskip
\noindent\textbf{1. A priori estimates with explicit dependence on $\varepsilon$, uniform in $\delta$.}
We construct solutions of~\eqref{eq:GF_phase_field_strong} by a minimizing movement scheme, for a class of Carath\'eodory potentials $W(y,z)$ that are periodic in $y$ and locally $C^2$ in $z$, uniformly in $y$. This class is more general than the multiplicative one. Two estimates obtained in this step are used repeatedly in the rest of the paper.
\begin{itemize}
\item[(i)] \emph{A uniform $L^\infty$ bound.} It is obtained by a discrete maximum principle for the scheme with a truncated potential, and it depends only on $\|u_0\|_{L^\infty}$ and on $W$, not on $\varepsilon$ and $\delta$.
\item[(ii)] \emph{A parabolic $H^2$ estimate with explicit dependence on $\varepsilon$.} By  Lemma~\ref{lem:Wsqrt}, $|\partial_zW|\le C\sqrt W$ on bounded sets. Hence $\|\partial_zW(\cdot/\delta,u)\|_{L^2}\le C\varepsilon^{1/2}\mathcal E_{\varepsilon,\delta}(u_0)^{1/2}$. Elliptic regularity for the Neumann problem, together with the energy dissipation balance~\eqref{eq:EDI_phase_field}, then yields~\eqref{eq:quant_H^2_evol}, that is,
\[
\int_0^T\|u(t)\|^2_{H^2(\Omega)}\,\mathrm dt\le C\Big(1+\frac{\mathcal E_{\varepsilon,\delta}(u_0)}{\varepsilon^3}\Big)
\quad\text{for }\varepsilon\le1,
\]
with $C$ independent of $\delta$.
\end{itemize}
The factor $\varepsilon^{-3}$ in this estimate eventually determines the threshold $\delta\ll\varepsilon^{3/2}$.\\

\noindent\textbf{2. Recovery sequences and asymptotic equipartition for the homogenized potential.}
The first main idea is that, when $\delta\ll\varepsilon$, sequences with bounded energy do not see the difference between $\Theta(x/\delta)$ and its average $\Theta^{\mathrm h}$ (Lemma~\ref{lem:recovery_sequence}). Let $f\colon Y\to\mathbb R^d$ be a periodic bounded solution of $\operatorname{div}_yf=\Theta-\Theta^{\mathrm h}$. Then $\Theta(x/\delta)-\Theta^{\mathrm h}=\delta\operatorname{div}_x[f(x/\delta)]$, and an integration by parts gives
\[
\mathcal E_{\varepsilon,\delta}(u)-\mathcal E^{\mathrm h}_\varepsilon(u)
=-\frac\delta\varepsilon\int_\Omega f\Big(\frac x\delta\Big)\cdot W'(u)\nabla u\,\mathrm dx
+\frac\delta\varepsilon\int_{\partial\Omega}W(u)\,f\Big(\frac x\delta\Big)\cdot\nu_{\partial\Omega}\,\mathrm d\mathcal H^{d-1}.
\]
Using again $|W'|\le C\sqrt W$, together with the trace inequality and Young's inequality, both terms are of order $\delta/\varepsilon$ along sequences with bounded energy and bounded $L^\infty$ norm. Therefore, a recovery sequence for $\mathcal E_{\varepsilon_n,\delta_n}$ is also a recovery sequence for $\mathcal E^{\mathrm h}_{\varepsilon_n}$. From this, the classical Modica--Mortola argument yields the asymptotic equipartition principle for the \emph{homogenized} energy densities (Proposition~\ref{prop:equipartition}):
\[
\frac{\varepsilon_n}{2}|\nabla u_n|^2\mathcal L^d\llcorner\Omega
\overset{*}{\rightharpoonup}\frac{\sigma^{\mathrm h}}{2}|D\ca_B|\llcorner\Omega,
\qquad
\frac{1}{\varepsilon_n}\Theta^{\mathrm h}W(u_n)\mathcal L^d\llcorner\Omega
\overset{*}{\rightharpoonup}\frac{\sigma^{\mathrm h}}{2}|D\ca_B|\llcorner\Omega .
\]
The same argument cannot be carried out with $\Theta(x/\delta_n)$ in place of $\Theta^{\mathrm h}$, since it would require $|\Theta(x/\delta_n)-\Theta^{\mathrm h}|\to0$, which fails. For this reason, the homogenized potential and the associated geodesic distance $\mathrm d^{\mathrm h}(z)=\int_a^z\sqrt{2\Theta^{\mathrm h}W(s)}\,\mathrm ds$ are used throughout the identification of the limit.\\

\noindent\textbf{3. Splitting of the first variation.}
To pass to the limit in the first variation, we test the $L^2$-gradient of $\mathcal E_{\varepsilon_n,\delta_n}$ against the inner variations $\nabla u_n\cdot\psi$, where $\psi$ is a smooth vector field tangential to $\partial\Omega$. Instead of differentiating the heterogeneous energy, we split
\[
\int_0^T\!\!\int_\Omega\nabla\mathcal E_{\varepsilon_n,\delta_n}(u_n)\,(\nabla u_n\cdot\psi)\,\mathrm dx\,\mathrm dt
=I^{\mathrm h}_n+I^{\mathrm o}_n ,
\]
where
\[
I^{\mathrm h}_n\coloneqq\int_0^T\!\!\int_\Omega\Big[\varepsilon_n\nabla u_n\otimes\nabla u_n:\nabla\psi-\Big(\frac{\varepsilon_n}{2}|\nabla u_n|^2+\frac1{\varepsilon_n}\Theta^{\mathrm h}W(u_n)\Big)\operatorname{div}\psi\Big]\mathrm dx\,\mathrm dt
\]
is the stress tensor of the homogenized energy, and
\[
I^{\mathrm o}_n\coloneqq\int_0^T\!\!\int_\Omega\frac{1}{\varepsilon_n}\Big(\Theta\Big(\frac{x}{\delta_n}\Big)-\Theta^{\mathrm h}\Big)W'(u_n)\,\nabla u_n\cdot\psi\,\mathrm dx\,\mathrm dt
\]
collects the oscillations. All the boundary terms vanish, thanks to the homogeneous Neumann condition and to $\psi\cdot\nu_{\partial\Omega}=0$. The homogeneous part $I^{\mathrm h}_n$ is treated as in \cite{LuckhausModica1989,LauxSimon2018}: the equipartition of Step~2 allows us to write it in terms of the measures $\sqrt{2\Theta^{\mathrm h}W(u_n)}\,\nabla u_n\,\mathcal L^d$, whose total variations converge to $\sigma^{\mathrm h}|D\ca_{B(t)}|(\Omega)$. Reshetnyak's continuity theorem then identifies the limit as the first variation of $\mathcal E^{\mathrm h}_0$.\\

\noindent\textbf{4. The oscillating part of the first variation: the threshold $\delta\ll\varepsilon^{3/2}$.}
The main technical difficulty of the paper is to show that $I^{\mathrm o}_n\to0$ (Proposition~\ref{prop:dissipation}). This term is not small a priori. The factor $\Theta(x/\delta_n)-\Theta^{\mathrm h}$ converges to zero only weakly-$*$, while $\varepsilon_n^{-1}W'(u_n)\nabla u_n$ concentrates on the transition layers and has total mass of order one. A single integration by parts against the first-order corrector of Step~2 moves one derivative onto $W'(u_n)\nabla u_n\cdot\psi$. It produces terms of order $\delta_n/\varepsilon_n^2$, which only vanish when $\delta_n\ll\varepsilon_n^2$.

To improve on this, we use a second-order corrector. Let $f$ be the periodic solution of $\Delta_yf=\Theta-\Theta^{\mathrm h}$, and set $f_n(x)\coloneqq f(x/\delta_n)$. Then $\Theta(x/\delta_n)-\Theta^{\mathrm h}=\delta_n^2\Delta f_n$, with $\|f_n\|_{L^\infty}\le C$ and $\|\nabla f_n\|_{L^\infty}\le C/\delta_n$. We can thus write
\[
I^{\mathrm o}_n=\frac{\delta_n^2}{\varepsilon_n}\int_0^T\!\!\int_\Omega\Delta f_n\,\nabla\big(W(u_n)\big)\cdot\psi\,\mathrm dx\,\mathrm dt ,
\]
and integrate by parts repeatedly. The resulting terms are of three types.
\begin{itemize}
\item \emph{Bulk terms with second derivatives of $u_n$.} They are bounded by means of the energy bound $\sup_t\|\nabla u_n(t)\|_{L^2(\Omega)}\lesssim\varepsilon_n^{-1/2}$ and of the parabolic $H^2$ estimate of Step~1, which gives
\[
\|\nabla^2u_n\|_{L^2(\Omega\times(0,T))}\lesssim\varepsilon_n^{-3/2}.
\]
This leads to bounds of the type
\[
\frac{\delta_n^2}{\varepsilon_n}\int_0^T\|\nabla u_n\|_{L^2(\Omega)}\,\|\nabla^2u_n\|_{L^2(\Omega)}\,\mathrm dt
\lesssim\frac{\delta_n^2}{\varepsilon_n}\,\varepsilon_n^{-1/2}\,\varepsilon_n^{-3/2}=\frac{\delta_n^2}{\varepsilon_n^3},
\]
which vanish precisely when $\delta_n\ll\varepsilon_n^{3/2}$. Cubic terms in $\nabla u_n$ also appear. They are controlled by an $L^3$ estimate for $\nabla u_n$, obtained by truncation and an integration by parts that exploits the Neumann condition.
\item \emph{Terms containing $\Delta(W(u_n))$.} They are rewritten by means of the equation:
\[
\Delta\big(W(u_n)\big)=W''(u_n)|\nabla u_n|^2+\frac{1}{\varepsilon_n^2}\,\Theta\Big(\frac{x}{\delta_n}\Big)|W'(u_n)|^2+\partial_tW(u_n).
\]
In this way the oscillating coefficient $\Theta(x/\delta_n)$ reappears, with the more singular factor $\varepsilon_n^{-2}$. It is expanded once more as $\Theta^{\mathrm h}+\delta_n^2\Delta f_n$, and the resulting products of derivatives of $f_n$ are handled by further integrations by parts. The time derivative is integrated by parts in time, and gives a term of order $\delta_n$.
\item \emph{Boundary terms.} They involve the energy density of $u_n$ on $\partial\Omega$, which is not controlled by the energy. We estimate it by a Pohozaev-type identity: we apply the divergence theorem to the vector field $\varepsilon_n(X\cdot\nabla u_n)\nabla u_n-e^{\mathrm h}_nX$, where $e^{\mathrm h}_n$ is the homogenized energy density and $X$ is a $C^1$ extension of the outer normal to $\partial\Omega$, and we use the equation. This gives
\[
\int_0^T\!\!\int_{\partial\Omega}\Big[\frac{\varepsilon_n}{2}|\nabla u_n|^2+\frac{1}{\varepsilon_n}\Theta^{\mathrm h}W(u_n)\Big]\mathrm d\mathcal H^{d-1}\,\mathrm dt\le C\Big(1+\frac{\delta_n}{\varepsilon_n^2}\Big),
\]
and makes the boundary terms vanish in the same regime.
\end{itemize}
This is the only step of the proof where the assumption $\delta\ll\varepsilon^{3/2}$ is used. Compactness, equipartition, the regularity in time of the limit, and the existence of the normal velocity hold in the full supercritical regime $\delta\ll\varepsilon$. Whether $\varepsilon^{3/2}$ is a genuine threshold or a limitation of the method is an open question. The numerical experiments of Section~\ref{sec:numerics} suggest that the behavior of the difference between the heterogeneous and the homogenized evolutions changes around $\delta\sim\varepsilon^{3/2}$.


\subsection{Plan of the paper}\label{sec:plan}

The paper is organized as follows. Section~\ref{sec:proof_existence} is devoted to the well-posedness of the heterogeneous Allen--Cahn equation and to the a priori estimates (Theorem~\ref{thm:existence_phase_field}). Compactness of the solutions (Theorem~\ref{thm:main_cmpt}) is proved in Section~\ref{sec:proof_main_cmpt}. Section~\ref{sec:equipartition} contains the asymptotic equipartition principle for the homogenized potential (Proposition~\ref{prop:equipartition}). In Section~\ref{sec:diss} we show that the contribution of the oscillations to the first variation vanishes when $\delta\ll\varepsilon^{3/2}$ (Proposition~\ref{prop:dissipation}), and in Section~\ref{sec:proof_main_BV} we prove our main result (Theorem~\ref{thm:main_BV}). Section~\ref{sec:other} contains the proofs of the Gibbs--Thomson relation and of the limit $\delta\to0$. Finally, Section~\ref{sec:numerics} presents numerical simulations.


 \section{Study of the phase-field model}\label{sec:proof_existence}

In this section we prove existence of weak solutions to the phase--field gradient flow \eqref{eq:GF_phase_field_strong} with the required properties.
It is a relatively standard proof for Allen-Cahn type equations through minimizing movements, but we provide it for the sake of completeness and to highlight the dependence on the parameters $\delta, \e$.

In particular, we are able to work under more general assumptions on the potential.
Let $W\colon\R^d\times\R\to[0,\infty)$ be Carath\`{e}odory function, $Y$-periodic in the first variable, with $W(x,\cdot)$ vanishing exactly in $\{a,b\}$ for a.e. $y \in Y$, with
\[
W(x,z) \geq \frac{1}{S}|z|,
\]
for all $|z|\geq R$, for some $S>0$.
We assume that $W$ is a locally uniformly $C^2$
with respect to its second variable, in the sense that, for every $K>0$,
\begin{equation}\label{eq:uniform_C2}
    C_K \coloneqq \sup_{y\in Y} \|W(y,\cdot)\|_{C^2([-K,K])} <\infty.
\end{equation}
We also assume that the potential has the following property: for every $R>0$, there exist
\[
    m_-(R)\leq -R
    \qquad\text{and}\qquad
    m_+(R)\geq R
\]
such that
\begin{equation}\label{eq: general_barrier}
    \partial_zW\bigl(y,m_-(R)\bigr)\leq0,
    \qquad
    \partial_zW\bigl(y,m_+(R)\bigr)\geq0
\end{equation}
for a.e.\ $y\in Y$. 

\begin{remark}
In the multiplicative case
\[
    W(y,z)=\Theta(y)W(z),
\]
under our assumption \ref{H1}, \ref{H2}, and \ref{H3}, we have that \eqref{eq:uniform_C2} holds.
Moreover, \eqref{eq: general_barrier} follows from
$\Theta\in L^\infty(Y)$ and $W\in C^2(\mathbb R)$. Indeed, since
$\Theta>0$, condition \eqref{eq: general_barrier} reduces to
\[
    W'(m_-(R))\leq0,
    \qquad
    W'(m_+(R))\geq0.
\]
Such points must always exist since 
\(W\) tends to infinity at $\pm \infty$.
\end{remark}

First, we prove an inequality which controls the derivative of the potential in the second variable with respect to the potential itself.   This result is a modification of Glaeser's inequality (see \cite{glaeser1963racine} for the original statement, and \cite{li2005generalization} for a generalized result), which states that for a non-negative function $f$ on $\R$, with continuous second derivative uniformly bounded from above, it holds $|f'|^2 \leq 2 \| f''\|_\infty f$. We give a short proof to handle the $x$ dependence.

\begin{lemma}\label{lem:Wsqrt}
Let $W$ be as above.
Then, for each $K>0$ there exists $A_K>0$ such that
\begin{equation}\label{eq:sqrt}
|\partial_z W(x,z)|\leq A_K\sqrt{W(x,z)},
\end{equation}
for all $|z|\leq K$ and for a.e. $x\in\Omega$.
\end{lemma}

\begin{proof}
Fix $x \in \Omega$ and $|z|\leq K$. By Taylor expansion, we may write for any $h$
\begin{equation}\label{eq: Taylor_expand}
    W(x,z+h) = W(x,z) + \partial_zW(x,z)h + h^2\int_0^1(1-t)\partial_{zz}W(x,z+th)\dd t.
\end{equation}

For $|h|\leq1$, we may use \eqref{eq:uniform_C2} to estimate
\begin{equation}
    |\partial_zW(x,z)|+ |\partial_{zz}W(x,z+th)|\leq C_{K+1}.
\end{equation}
Using the second derivative bound in \eqref{eq: Taylor_expand} gives
\begin{equation*}
    W(x,z+h)\leq W(x,z) + \partial_zW(x,z)h + \frac{C_{K+1}h^2}{2}.
\end{equation*}
Choose $h \coloneqq -\frac{\partial_z W(x,z)}{C_{K+1}}$, which by the first derivative bound satisfies $|h|\leq 1$. Plugging it into the Taylor expansion gives
\[
0\leq W(x,z+h)\leq W(x,z) - \frac{|\partial_zW(x,z)|^2}{C_{K+1}} + \frac{|\partial_zW(x,z)|^2}{2C_{K+1}} = W(x,z) - \frac{|\partial_zW(x,z)|^2}{2C_{K+1}}.
\]
Rearranging this inequality gives the desired result with $A_K \coloneqq \sqrt{2 C_{K+1}}$.
\end{proof}

Now, we review some elliptic regularity results which will be useful in the future for regularity estimates.

\begin{lemma}[{\cite[Theorem 2.2.2.5, Theorem 2.3.3.6]{Grisvard1985}}] \label{lem:neumann_regularity}
Let \(\Omega\subset\mathbb{R}^n\) be a bounded domain with
\(C^{1,1}\) boundary. Suppose that \(f\in L^2(\Omega)\) and
\(u\in H^1(\Omega)\) is a weak solution of
\begin{equation}
    \begin{cases}
        -\Delta u=f & \text{in }\Omega,\\
        \partial_\nu u=0 & \text{on }\partial\Omega.
    \end{cases}
\end{equation}
Then \(u\in H^2(\Omega)\), and there exists a constant
\(C_\Omega>0\), depending only on \(\Omega\), such that
\begin{equation}
    \|u\|_{H^2(\Omega)}
    \leq C_\Omega
    \bigl(\|f\|_{L^2(\Omega)}+\|u\|_{L^2(\Omega)}\bigr).
\end{equation}
\end{lemma}

We are now in position to prove the main result of this section.

\begin{proof}[Proof of Theorem \ref{thm:existence_phase_field}]
We divide the proof in several steps.\\

\textbf{Step 0: Set up.} 
We introduce the notation:
\[
W_\delta (x,z) = W \left( \frac{x}{\delta}, z \right),
\]
and we denote by abuse of notation by $\mathcal{E}_{\e,\delta}$
\begin{equation}\label{eq: energy_general_phasefield}
    \mathcal{E}_{\e,\delta}(u) = \int_\Omega \left(\frac{1}{\e}W_\delta(x,u) + \frac{\e}{2}|\nabla u|^2 \right) \dd x
\end{equation}

Set
\[
    R_0 \coloneqq \|u^0\|_{L^\infty(\Omega)}
\]
and choose
\[
    m_- \coloneqq m_-(R_0),
    \qquad
    m_+ \coloneqq m_+(R_0).
\]
Let $\chi\in C_c^\infty(\mathbb R;[0,1])$ satisfy
\[
    \chi\equiv1
    \quad\text{on a neighborhood containing }[m_-,m_+],
\]
and define the modified potential
\[
    \widetilde W(y,z)
    \coloneqq
    \chi(z)W(y,z)
    +
    \bigl(1-\chi(z)\bigr)z^2.
\]
We set
\[
    \widetilde W_\delta(x,z) \coloneqq \widetilde W\left(\frac{x}{\delta},z\right)
\]
and define the corresponding modified energy by
\begin{equation}\label{eq:modified_energy}
    \widetilde{\mathcal E}_{\e,\delta}(u)
    \coloneqq
    \int_\Omega
    \left[
        \frac1\e\widetilde W_\delta(x,u)
        +\frac{\e}{2}|\nabla u|^2
        \right]\dd x.
\end{equation}
By construction,
\begin{equation}\label{eq:modified_potential_prop}
    \widetilde W(y,z)=W(y,z)
    \qquad
    \text{for }z\in[m_-,m_+],
\end{equation}
and
\begin{equation}\label{eq:modified_gradient_prop}
    \partial_z\widetilde W(y,m_-)\leq0,
    \qquad
    \partial_z\widetilde W(y,m_+)\geq0
\end{equation}
for a.e.\ $y\in Y$. By
\eqref{eq:uniform_C2}, $\partial_z\widetilde W(y,\cdot)$ is globally Lipschitz with Lipschitz constant independent of $y$.\\

  \textbf{Step 1: Discrete approximations.}   
    Fix $T>0$ and let $\tau>0$ be a time step. We define the discrete time steps $t_k = k\tau$, for $k=0,1,\ldots, N_\tau$, where $N_\tau = \lceil T/\tau \rceil$. We construct a sequence of approximations $\{u^k_\tau\}_{k=0}^{N_\tau}$ by solving the following minimization problem:
    \begin{equation}\label{eq:min_mov_scheme}
        u^{k}_\tau \in \underset{u \in H^1(\Omega)}{\arg\min} \left\{ \widetilde{\mathcal{E}}_{\e,\delta}(u) + \frac{\e}{2\tau} \|u - u^{k-1}_\tau\|_{L^2(\Omega)}^2 \right\}, \quad k=1,\ldots, N_\tau,
    \end{equation}
    with the initial condition $u^0$. Note that this is well-defined since $\widetilde{\mathcal{E}}_{\e,\delta}$ is coercive and lower semi-continuous in $H^1(\Omega)$.
    
    We define the piecewise constant interpolation
    \begin{equation}\label{eq:piecewise_constant_interpolation}
        \overline u_\tau(t) \coloneqq u^k_\tau
        \qquad
        \text{for }t\in((k-1)\tau,k\tau],
    \end{equation}

    and the piecewise affine interpolation
    \begin{equation}\label{eq:piecewise_affine_interpolation}
        u_\tau(t)
        \coloneqq
        \frac{k\tau-t}{\tau}u^{k-1}_\tau
        +
        \frac{t-(k-1)\tau}{\tau}u^k_\tau
        \qquad
        \text{for }t\in[(k-1)\tau,k\tau].
    \end{equation}
    Note that the piecewise affine interpolation $u_\tau$ is Sobolev in time, and its time derivative is given by
    \begin{equation}\label{eq:time_derivative_piecewise_affine}
        \partial_t u_\tau(t)=\frac{u^k_\tau-u^{k-1}_\tau}{\tau}
        \qquad
        \text{for }t\in((k-1)\tau,k\tau].
    \end{equation}

    \textbf{Step 2: Discrete energy inequality.} In this step, we derive a discrete energy inequality for the piecewise affine interpolation $u_\tau$. Since $u^{k-1}_\tau$ is an admissible competitor in \eqref{eq:min_mov_scheme}, we have
    \[
        \frac{\e}{2\tau}\|u^k_\tau-u^{k-1}_\tau\|_{L^2(\Omega)}^2\leq\widetilde{\mathcal{E}}_{\e,\delta}(u^{k-1}_\tau)-\widetilde{\mathcal{E}}_{\e,\delta}(u^k_\tau).
    \]
    For any $m\in\{1,\dots,N_\tau\}$, summing over $k=1,\dots,m$ and using the telescoping property on the right-hand side gives
    \[
        \widetilde{\mathcal E}_{\e,\delta}(u^m_\tau)
        +
        \frac{\e}{2}
        \sum_{k=1}^m
        \tau
        \left\|
        \frac{u^k_\tau-u^{k-1}_\tau}{\tau}
        \right\|_{L^2(\Omega)}^2
        \leq
        \widetilde{\mathcal E}_{\e,\delta}(u^0).
    \]
    Equivalently, we can write it in terms of the interpolations as
    \begin{equation}\label{eq:discrete_energy_ineq}
        \widetilde{\mathcal E}_{\e,\delta}(\overline u_\tau(t))
        +
        \frac{\e}{2}
        \int_0^t
        \|\partial_t u_\tau(s)\|_{L^2(\Omega)}^2\,\dd s
        \leq
        \widetilde{\mathcal E}_{\e,\delta}(u^0)
    \end{equation}
    for every $t\in[0,T]$.\\
    
    \textbf{Step 3: $L^\infty$ bound.} 
    Now we prove the $L^\infty$ bound on the solution. We claim that for every $\tau$ small enough, the following holds:
    \begin{equation}\label{eq:Linfty_bound}
        \|u^k_\tau\|_{L^\infty(\Omega)}\leq \max\{m_+,-m_-\}
        \qquad
        \text{for all }k=0,\dots,N_\tau.
    \end{equation}
    Note that in particular, this result implies that solutions to the minimizing movement scheme with modified energy coincide with the solutions to the scheme with the original energy.
    Recall that the spatial Euler--Lagrange equation associated with the minimizing movement scheme
    \eqref{eq:min_mov_scheme} reads
    \begin{equation}\label{eq:Euler_Lagrange}
        \int_\Omega
        \frac{u_\tau^k-u_\tau^{k-1}}{\tau}\varphi\dd x
        +
        \int_\Omega
        \nabla u_\tau^k\cdot\nabla\varphi\dd x
        +
        \frac{1}{\e^2}
        \int_\Omega
        \partial_z\widetilde W_\delta(x,u_\tau^k)\varphi\dd x
        =0
    \end{equation}
    for every $\varphi\in H^1(\Omega)$.

    The proof of the claim \eqref{eq:Linfty_bound} is by induction. The claim holds for $k=0$ by
    the choice of $m_-$ and $m_+$. Suppose inductively that
    \begin{equation}\label{eq:inductive_hypothesis}
        m_-\leq u_\tau^{k-1}\leq m_+
        \qquad\text{a.e. in }\Omega.
    \end{equation}

    We prove the upper bound for $u_\tau^k$ by using the same approach as one does for proving maximum principles. The lower bound is analogous and left for the reader. Set
    \[
        \varphi \coloneqq (u_\tau^k-m_+)_+.
    \]
    where we denoted by $(\cdot)_+$ the positive part of a function. Note that $\varphi\in H^1(\Omega)$, and we can use it as a test function in \eqref{eq:Euler_Lagrange}.
    Since $u_\tau^{k-1}\leq m_+$ a.e. in $\Omega$, we have
    \begin{equation}\label{eq:est_1}
        (u_\tau^k-u_\tau^{k-1})(u_\tau^k-m_+)_+
        \geq
        \left|(u_\tau^k-m_+)_+\right|^2
        \qquad\text{a.e. in }\Omega.
    \end{equation}
    Moreover, by the Sobolev chain rule,
    \begin{equation}\label{eq:est_chain}
        \nabla u_\tau^k\cdot\nabla(u_\tau^k-m_+)_+
        =
        \left|\nabla(u_\tau^k-m_+)_+\right|^2
        \qquad\text{a.e. in }\Omega.
    \end{equation}

    The upper barrier condition gives
    \begin{equation}\label{eq:upper_barrier}
        \partial_z\widetilde W_\delta(x,m_+)\geq0
        \qquad\text{for a.e. }x\in\Omega.
    \end{equation}
    Furthermore, \eqref{eq:uniform_C2} implies that there is some uniform constant $L>0$ such that
    \[
        \left[
            \partial_z\widetilde W_\delta(x,u_\tau^k)
            -
            \partial_z\widetilde W_\delta(x,m_+)
            \right]
        (u_\tau^k-m_+)_+\geq
        -L\left|(u_\tau^k-m_+)_+\right|^2
        \qquad\text{a.e. in }\Omega.
    \]

    This implies that
    \begin{equation}\label{eq:est_2}
        \partial_z\widetilde W_\delta(x,u_\tau^k)
        (u_\tau^k-m_+)_+
        \geq
        -L\left|(u_\tau^k-m_+)_+\right|^2
        \qquad\text{a.e. in }\Omega.
    \end{equation}

    Plugging everything into \eqref{eq:Euler_Lagrange}, and applying the estimates above we achieve:
    \begin{equation}\label{eq:max_intermediate}
        0\geq
        \left(
        \frac{1}{\tau}-\frac{L}{\e^2}
        \right)
        \left\|(u_\tau^k-m_+)_+\right\|_{L^2(\Omega)}^2+
        \left\|\nabla(u_\tau^k-m_+)_+\right\|_{L^2(\Omega)}^2.
    \end{equation}
    Thus, for $\tau$ small enough, both terms on the right-hand
    side of \eqref{eq:max_intermediate} are nonnegative.
    Therefore, we conclude that \[
        (u_\tau^k-m_+)_+=0 \implies u_\tau^k\leq m_+
        \qquad\text{a.e. in }\Omega.
    \]
    It is also easy to see that these bounds propagate to the interpolations $\overline u_\tau$ and $u_\tau$.\\

    \textbf{Step 4: Limiting function.} We now have enough for compactness to recover a limit for the interpolations. By \eqref{eq:discrete_energy_ineq} and \eqref{eq:Linfty_bound}, we have uniform bounds on $u_\tau$ in $L^\infty(0,T;H^1(\Omega))$ and on $\partial_t u_\tau$ in $L^2(0,T;L^2(\Omega))$. Therefore, by the Aubin-Lions-Simon lemma, there exists a subsequence (not relabeled) such that
    \[
        u_\tau \to u \quad \text{strongly in } C^0(0,T;L^2(\Omega)) \text{ and a.e. in } \Omega\times(0,T),
    \]
    and
    \[
        \partial_t u_\tau \rightharpoonup \partial_t u \quad \text{weakly in } L^2(0,T;L^2(\Omega)).
    \]
    Furthermore, a direct computation shows that $\overline u_\tau \to u$ strongly in $L^\infty(0,T;L^2(\Omega))$ and the uniform $L^\infty$ bound also passes to the limit.\\

    \textbf{Step 5: Euler-Lagrange equation.}
    Let $\eta\in C_c^\infty(0,T)$.
    Multiplying the spatial Euler-Lagrange equation by $\eta(t)$ and
    integrating in time, we obtain
    \begin{equation}\label{eq:Euler_Lagrange_time}
        \int_0^T\int_\Omega
        \partial_tu_\tau\varphi\eta\dd x\dd t
        +
        \int_0^T\int_\Omega
        \nabla\overline u_\tau\cdot\nabla\varphi\eta \dd x\dd t
        +
        \frac{1}{\e^2}
        \int_0^T\int_\Omega
        \partial_zW_\delta
        \bigl(x,\overline u_\tau\bigr)
        \varphi\eta\dd x\dd t
        =0.
    \end{equation}

    Finally, because of our convergences, we have enough regularity to pass to the limit and get exactly the weak formulation of the PDE \eqref{eq:GF_phase_field_weak}. \\
    
    \textbf{Step 6: Higher regularity.}
 In this step we prove the higher regularity estimate.
 Rewriting the PDE, we have that for almost every \(t \in (0,T)\), \(u(t)\) solves the equation:
    \begin{equation}
        -\Delta u(t) = -\partial_t u(t) - \frac{1}{\e^2}\partial_zW_\delta
        \bigl(x,u(t))
    \end{equation}
    Set \(K \coloneqq \max \left\{m_+,-m_-\right\}\).
    Note that by our convergence and \eqref{eq:uniform_C2}, we have that for almost every \(t \in (0,T)\), we have
    \[
    \|u(t)\|_{L^\infty(\Omega)}\leq K, \qquad \partial_t u(t) \in L^2(\Omega),
    \] 
    \[
    \|\partial_z W_\delta \left(\cdot,u(t)\right)\|_{L^2(\Omega)}\leq A_K \left\| \sqrt{W_\delta \left(\cdot,u(t)\right)} \right\|_{L^2(\Omega)}\leq A_K\e^\frac{1}{2} \mathcal{E}_{\varepsilon, \delta}^{1/2} (u(t)) \leq A_K\e^\frac{1}{2} \mathcal{E}_{\varepsilon, \delta}^{1/2} (u^0),
    \]
    where \(A_K\) is as defined in \Cref{lem:Wsqrt}.
    Thus, we can apply \Cref{lem:neumann_regularity} to infer that for almost every \(t \in (0,T)\)
    \begin{align*}
         \|u(t)\|_{H^2(\Omega)}&\leq C_\Omega\left(\|\partial_tu(t)\|_{L^2(\Omega)}+\frac{1}{\e^2}\|\partial_zW_\delta(\cdot,u(t))\|_{L^2(\Omega)}+\|u(t)\|_{L^2(\Omega)}\right) \\
         &\leq C_\Omega\left(\|\partial_tu(t)\|_{L^2(\Omega)} + \frac{A_K \mathcal{E}_{\varepsilon, \delta}^{1/2} (u^0)}{\e^{\frac{3}{2}}} + K |\Omega|^\frac{1}{2}\right) 
    \end{align*}

    Squaring and integrating in time, and using \eqref{eq:EDI_phase_field} we obtain
    \begin{align}
    \int_0^T\|u(t)\|_{H^2(\Omega)}^2\,\dd t
    &\leq 3C_\Omega^2\int_0^T
    \left(
        \|\partial_tu(t)\|_{L^2(\Omega)}^2
        + \frac{A_K^2 \mathcal{E}_{\varepsilon, \delta} (u^0)}{\e^3} + K^2|\Omega|
    \right)\dd t\nonumber \\
    &\leq 3C_\Omega^2\left(\frac{\mathcal E_{\e,\delta}(u^0)
    -\mathcal E_{\e,\delta}(u(T))}{\e}+\frac{A_K^2T \mathcal{E}_{\varepsilon, \delta} (u^0)}{\e^3} + K^2|\Omega|T\right) \\
    &\leq C (\Omega,T,K) \left( 1 + \frac{\mathcal{E}_{\varepsilon, \delta} (u^0)}{\e} + \frac{\mathcal{E}_{\varepsilon, \delta} (u^0)}{\e^3} \right),
    \end{align}

    where we have absorbed all individual constants into $C(\Omega,T,K)$. This gives the conclusion.\\
    
    \textbf{Step 7: Energy-dissipation inequality.}
    Now we derive the sharp energy-dissipation inequality \eqref{eq:EDI_phase_field}. We can calculate from the energy that the first variation of the energy can be identified with \(-\e \partial_t u\). So because we have shown already that \(u \in H^1(0,T;L^2(\Omega))\), and the energy is semiconvex due to $\partial_z \widetilde W$ being Lipschitz (e.g. see a similar argument in \cite[Example 2.9]{Mielke2023}), we can apply the chain rule (e.g see \cite[Theorem 3.12]{Mielke2023}) to get that
  \[
    \frac{\dd}{\dd t} \widetilde{\mathcal E}_{\e,\delta}(u(t)) =-\e\|\partial_tu(t)\|_{L^2(\Omega)}^2
    \qquad\text{for a.e. }t\in(0,T).
\]
Integrating this over \((0,T)\) gives \eqref{eq:EDI_phase_field}.\\

\textbf{Step 8: Uniqueness.} Let $u_1,u_2$ be two weak solutions in the sense of Definition~\ref{def:GF_phase_field}
with the same initial datum, both bounded by some $K'>0$, and set $w\coloneqq u_1-u_2$.
Since no time derivative falls on the test function in \eqref{eq:GF_phase_field_weak}, and all terms are continuous
with respect to $\varphi$ in $L^2(0,T;H^1(\Omega))$, by density the weak formulation holds for all
$\varphi\in L^2(0,T;H^1(\Omega))$. For $s\in(0,T)$, we test the difference of the two formulations with
$\varphi\coloneqq w\,\ca_{(0,s)}$, and get
\[
\int_0^s\!\!\int_\Omega\partial_tw\,w\,\dd x\,\dd t
=-\int_0^s\!\!\int_\Omega|\nabla w|^2\,\dd x\,\dd t
-\frac{1}{\e^2}\int_0^s\!\!\int_\Omega\Big[\partial_zW\Big(\frac x\delta,u_1\Big)-\partial_zW\Big(\frac x\delta,u_2\Big)\Big]w\,\dd x\,\dd t .
\]
Since $w\in H^1(0,T;L^2(\Omega))$, the map $t\mapsto\|w(t)\|^2_{L^2(\Omega)}$ is absolutely continuous, and the left-hand side equals
$\frac12\|w(s)\|^2_{L^2(\Omega)}-\frac12\|w(0)\|^2_{L^2(\Omega)}=\frac12\|w(s)\|^2_{L^2(\Omega)}$.
Since $\partial_zW(y,\cdot)$ is Lipschitz on $[-K',K']$ with constant $C_{K'}$, uniformly in $y$, dropping the
gradient term, we obtain
\[
\|w(s)\|^2_{L^2(\Omega)}\leq\frac{2C_{K'}}{\e^2}\int_0^s\|w(t)\|^2_{L^2(\Omega)}\,\dd t
\qquad\text{for all } s\in(0,T),
\]
and Gronwall's inequality gives $w\equiv0$.
\end{proof}


\section{Compactness of the sequence of solutions}\label{sec:proof_main_cmpt}

This section is fully devoted to proving pre-compactness of the sequence of solutions.

\begin{proof}[Proof of Theorem \ref{thm:main_cmpt}]
We split the proof in several steps.\\

\textbf{Step 1: Bounds.} Define the function
\[
\phi(z) \coloneqq \int_a^z \sqrt{2W(s)}\dd s,
\]
and, for each $n\in\N$, the function $f_n(x,t)\coloneqq \phi(u_n(x,t))$.
We claim that
\begin{equation}\label{eq:W11_f_n}
\sup_{n\in\N} \|f_n\|_{W^{1,1}(\Omega\times[0,T])}<+\infty.
\end{equation}
Indeed, using assumption \eqref{eq:ass_bound_data} together with the parabolic regularity provided by Theorem \ref{thm:existence_phase_field}, we get that
\begin{equation}\label{eq:bound_Linfty_solutions}
\sup_{n\in\N} \sup_{t\in[0,T]} \|u_n(\cdot, t)\|_{L^\infty(\Omega)} < \infty.
\end{equation}
Therefore,
\begin{equation}\label{eq:Linfty_f_n}
\sup_{n\in\N} \|f_n\|_{L^\infty(\Omega\times[0,T])}<+\infty.
\end{equation}
We now prove a uniform bound on the $L^1$ norm of the derivatives of the functions $f_n$'s.
Note that
\[
\partial_t f_n(x,t) = \sqrt{2W(u_n(x,t))}\partial_t u_n(x,t),
\]
\vspace{0.05cm}
\[
\nabla_x f_n(x,t) = \sqrt{2W(u_n(x,t))}\,\,\nabla_x u_n(x,t),
\]
for a.e. $x\in\Omega$, and for a.e. $t\in[0,T]$.
Thus, using \ref{H3}, we have that
\begin{align*}
&\int_0^T \int_\Omega \left( |\partial_t f_n| + |\nabla_x f_n| \right) \dd x \, \dd t \\
&\hspace{1cm}\leq C \int_0^T \int_\Omega \Bigl( 
\sqrt{2\Theta\left(\frac{x}{\delta_n}\right)W(u_n(x,t))}\,\, |\partial_t u_n(x,t)| \\
&\hspace{5cm}+\sqrt{2\Theta\left(\frac{x}{\delta_n}\right)W(u_n(x,t))}\,\,|\nabla_x u_n(x,t)| \Bigr) \dd x \, \dd t \\
&\hspace{1cm}\leq C\int_0^T \int_\Omega \left(
    \frac{2}{\e_n}\Theta\left(\frac{x}{\delta_n}\right)W(u_n(x,t))
    +\frac{\e_n}{2}|\nabla_x u_n(x,t)|^2 
    +\frac{\e_n}{2}|\partial_t u_n(x,t)|^2  
    \right) \dd x \, \dd t\\
&\hspace{1cm}\leq C\int_0^T 
    \mathcal{E}_{\e_n,\delta_n}\big(u_n(\cdot,t)\big) \dd t
    +C\int_0^T \int_\Omega \frac{\e_n}{2}|\partial_t u_n(x,t)|^2  
    \dd x \, \dd t \\
&\hspace{1cm}\leq C\mathcal{E}_{\e_n,\delta_n}\big(u_n^0\big),
\end{align*}
where, in the last step, we used \eqref{eq:EDI_phase_field}.
Using assumption \eqref{eq:ass_bound_energies}, the right-hand side is uniformly bounded in $n$.
This bound, together with \eqref{eq:Linfty_f_n} proves \eqref{eq:W11_f_n}.\\

\textbf{Step 2: Limiting function.} 
We claim that there exist $(n_k)_k$ and $u\in BV(\Omega\times[0,T];\{a,b\})$ such that $u_{n_k}\to u$ strongly in $L^1(\Omega\times[0,T])$.

Using \eqref{eq:W11_f_n}, up to a subsequence (not relabeled), there exists $f\in BV(\Omega\times[0,T])$ such that $f_n\to f$ in the strong topology of $L^1(\Omega\times[0,T])$.
Now, since the function $\phi$ is strictly increasing, and therefore invertible, we also have that (up to a further subsequence)
\[
u_n = \phi^{-1}\circ f_n \to u,
\]
pointwise a.e., for some $u\in L^1(\Omega\times[0,T])$.
Using again \eqref{eq:bound_Linfty_solutions}, we have that this convergence is also in the strong topology of $L^1(\Omega\times[0,T])$.

We now show that $u\in BV(\Omega\times [0,T];\{a,b\})$.
This is now a standard argument, that we report in here for the reader's convenience.
Using \eqref{eq:EDI_phase_field} and assumption \eqref{eq:ass_bound_energies}, we have that
\[
\sup_{n\in\N} \sup_{t\in[0,T]} \mathcal{E}_{\e_n,\delta_n}\big(u_n(\cdot, t)\big) < \infty.
\]
Therefore, we get that $u(x,t)\in\{a,b\}$ for a.e. $x\in\Omega$ and $t\in[0,T]$. Since $f=\phi\circ u$, using the Fleming-Rishel co-area formula (see \cite[Theorem 3.40]{ambrosio2000functions}) at the beginning and at the end of the following computations, we get
\begin{align*}
\| (\partial_t,\nabla) f \|_{TV(\Omega\times[0,T])} &= \int_{-\infty}^{+\infty}
    \mathcal{H}^d\left(\partial^*\left\{ (x,t)\in \Omega\times[0,T] : f(x,t)\leq s \right\} \right) \dd s \\
&=\int_{-\infty}^{+\infty}
    \mathcal{H}^d\left( \partial^*\left\{(x,t)\in \Omega\times[0,T] : \phi(u(x,t))\leq s \right\} \right) \dd s \\
&= \int_0^\lambda
    \mathcal{H}^d\left(\partial^*\left\{ (x,t)\in \Omega\times[0,T] : \phi(u(x,t))\leq s \right\} \right) \dd s \\
&=\frac{\lambda}{b-a} \| (\partial_t,\nabla) u \|_{TV(\Omega\times[0,T])},
\end{align*}
where we set
\[
\lambda \coloneqq \int_a^b \sqrt{2W(s)} \dd s,
\]
and, in the last step, we used the fact that $u(x,t)\in\{a,b\}$ for $\mathcal{L}^{d+1}$-a.e. $(x,t)\in\Omega\times[0,T]$, and thus $\phi(u(x,t))\in\{0,\lambda\}$ for $\mathcal{L}^{d+1}$-a.e. $(x,t)\in\Omega\times[0,T]$.
Therefore, for $s\in[0,\lambda)$, we get
\[
\left\{ (x,t)\in \Omega\times[0,T] : \phi(u(x,t))\leq s \right\}
    = \left\{ (x,t)\in \Omega\times[0,T] : u(x,t) = a \right\},
\]
while
\[
\left\{ (x,t)\in \Omega\times[0,T] : \phi(u(x,t))\leq \lambda \right\}
    = \Omega\times[0,T].
\]
This gives the desired conclusion.
\end{proof}

\begin{remark}
Note that we could not have argued directly using the compactness at each time $t\in[0,T]$ and the bound
\[
\sup_{n\in\N} \sup_{t\in[0,T]} \mathcal{E}_{\e_n,\delta_n}\big(u_n(\cdot, t)\big) < \infty,
\]
since the subsequence of indexes for which the sequence $(u_n(\cdot,t))_n$ admits a limit might depend on the uncountable parameter $t\in[0,T]$.
\end{remark}


\section{Asymptotic equipartition for the homogenized potential}\label{sec:equipartition}

This section is fully devoted to the proof of Proposition \ref{prop:equipartition}.
We first prove the crucial ingredient that allows us to work with the homogenized potential $W^{\mathrm{h}}$ in all of the other proofs in the manuscript.

\begin{lemma}\label{lem:recovery_sequence}
Let $\{\e_n\}_n, \{\delta_n\}_n\subset(0,\infty)$ be two infinitesimal sequences such that
\[
\delta_n\ll\e_n.
\]
Let $\{u_n\}_n\subset H^1(\Omega)$ with $u_n\to u$ in $L^1(\Omega)$ for some $u\in BV(\Omega;\{a,b\})$ be such that
\[
\lim_{n\to\infty} \mathcal{E}_{\e_n,\delta_n}(u_n) = \mathcal{E}^\mathrm{h}_0(u),\quad\quad\quad
\sup_{n\in\N}\|u_n\|_{L^\infty(\Omega)}<\infty.
\]
Assume \textup{\ref{H1}} and \textup{\ref{H3}} holds.
Then,
\[
\lim_{n\to\infty} \mathcal{E}^\mathrm{h}_{\e_n}(u_n) = \mathcal{E}^\mathrm{h}_0(u).
\]
\end{lemma}

\begin{proof}
Define
\[
    \Delta_n (u_n) \coloneqq \mathcal{E}_{\varepsilon_n,\delta_n} (u_n) - \mathcal{E}_{\varepsilon_n}^\mathrm{h}(u_n) = \int_\Om \frac{1}{\e_n} \left[ \Theta \left( \frac{x}{\delta_n} \right) - \Theta^\mathrm{h} \right] W(u_n) \, \dd x.
\]
We claim that 
\begin{equation}\label{eq:equipartition_claim}
    |\Delta_n(u_n)| \to 0 \qquad \text{ as } n \to \infty.
\end{equation}
If this is the case, then
\begin{align*}
    \sigma^\mathrm{h} \mathrm{Per}(\{u=b\}; \Om) &= \lim_{n \to \infty} \mathcal{E}_{\varepsilon_n, \delta_n} (u_n)
    = \lim_{n \to \infty} \mathcal{E}_{\varepsilon_n}^\mathrm{h} (u_n) + \lim_{n \to \infty} \Delta_n (u_n)
    = \lim_{n \to \infty} \mathcal{E}_{\varepsilon_n}^\mathrm{h} (u_n),
\end{align*}
and therefore $\{u_n\}_n$ is also a recovery sequence for $\mathcal{E}_{\varepsilon_n}^\mathrm{h}$. 

We are now left with proving \eqref{eq:equipartition_claim}.
Using integration by parts, it is possible to write
\begin{align}
    \Delta_n &= - \frac{\delta_n}{\e_n} \int_\Om f \left( \frac{x}{\delta_n} \right) \cdot W'(u_n) \nabla u_n \, \dd x \nonumber\\
    &\qquad+ \frac{\delta_n}{\varepsilon_n} \int_{\partial \Omega} W(u_n) f \left( \frac{x}{\delta_n} \right) \cdot \nu_{\partial \Omega} \, \dd \mathcal{H}^{d-1}(x), \label{eq:align_boundary_missed}
\end{align}
where $f \colon Y \to \R^d$ is a periodic vector field satisfying the equation
\[
\mathrm{div}_y f(y) = \Theta(y) - \Theta^\mathrm{h}
\]
in $Y$. This is well-defined since $\Theta \in L^\infty (Y)$ and $Y$ has finite measure, which imply that $\Theta \in L^p (Y) $ for all $1 \leq p \leq +\infty$. Standard $L^p$ elliptic regularity (see \cite[Sections 9.4--9.5]{gilbarg1977elliptic}), together with $\Theta - \Theta^\mathrm{h}$ having zero mean on $Y$, guarantees that $f \in W^{1,p}_{\#}(Y; \R^d)$. Moreover, by choosing $p > d$, the Sobolev embedding theorem $W^{1,p}(Y; \R^d) \hookrightarrow L^\infty(Y;\R^d)$ immediately tells us that $f$ is bounded.

By the trace inequality $W^{1,1}(\Omega) \hookrightarrow L^1 (\partial \Omega)$, the boundary term is bounded by
\begin{align*}
    &\left| \frac{\delta_n}{\varepsilon_n} \int_{\partial \Omega} W(u_n) f \left( \frac{x}{\delta_n} \right) \cdot \nu_{\partial \Omega} \, \dd \mathcal{H}^{d-1}(x) \right| \\
    &\qquad\qquad\leq C \frac{\delta_n}{\varepsilon_n} \| f \|_{L^\infty} \left( \int_\Omega W(u_n) \dd x + \int_\Omega |W'(u_n)| \, | \nabla u_n| \dd x \right) \\
    &\qquad\qquad\leq C \delta_n + C \frac{\delta_n}{\varepsilon_n} \| f \|_{L^\infty} \int_\Omega |W'(u_n)| \, | \nabla u_n| \dd x,
\end{align*}
where in the last inequality we used the boundedness of the energy. Incorporating this estimate into \eqref{eq:align_boundary_missed}, and discarding negligible terms, we are left with estimating
$$ C \frac{\delta_n}{\e_n} \| f \|_{L^\infty} \int_\Om | W'(u_n)| \, | \nabla u_n | \, \dd x. $$

Using Lemma \ref{lem:Wsqrt}, we can estimate this as
\begin{align*}
\limsup_{n\to \infty} |\Delta_n| &\leq \limsup_{n\to \infty} C \frac{\delta_n}{\e_n} \| f \|_\infty \int_\Omega | W'(u_n)| | \nabla u_n | \, \dd x \\
&\leq \limsup_{n\to \infty} C \frac{\delta_n}{\e_n} \| f \|_\infty \int_\Omega \sqrt{W(u_n)}| \nabla u_n | \, \dd x \\
&\leq \sup_{n\in\N}\mathcal{E}_{\varepsilon_n \delta_n}(u_n) \lim_{n\to \infty} C \frac{\delta_n}{\e_n} \| f \|_\infty = 0,
\end{align*}
and we conclude.
\end{proof}

We are now in position to prove the main result of this section.

\begin{proof}[Proof of Proposition \ref{prop:equipartition}]
We divide the proof in three steps.\\

\textbf{Step 1: Validity of \eqref{eq:conv_meas_2}.}
We claim that
\begin{equation}\label{eq:equipartition_L^2}
    \lim_{n \to \infty} \left\| \sqrt{\frac{\e_n}{2}} | \nabla u_n | - \frac{1}{\sqrt{\e_n}} \sqrt{\Theta^\mathrm{h} W(u_n)} \right\|_{L^2(\Omega)} = 0.
\end{equation}
In order to prove this, we write the following chain of equalities
\begin{align*}
    0 &\leq \int_\Om \left[ \sqrt{\frac{\e_n}{2}} |\nabla u_n| - \frac{1}{\sqrt{\e_n}} \sqrt{\Theta^\mathrm{h} W(u_n)} \right]^2 \, \dd x \nonumber\\
    &= \int_\Om \left[ \frac{\e_n}{2} | \nabla u_n|^2 + \frac{1}{\e_n} \Theta^\mathrm{h} W(u_n) \right] \,\dd x - \int_\Om  \sqrt{2\Theta^\mathrm{h} W(u_n)} | \nabla u_n| \, \dd x \nonumber\\
    &= \mathcal{E}_{\varepsilon_n}^\mathrm{h}(u_n) - \int_\Om \sqrt{2\Theta^\mathrm{h} W(u_n)} | \nabla u_n| \, \dd x.
\end{align*}

Observe that, by the chain rule
\[
\int_\Om \sqrt{2 \Theta^\mathrm{h} W(u_n)} |\nabla u_n| \dd x = \left| D ( \dd^\mathrm{h} \circ u_n) \right| (\Omega),
\]
where 
\begin{equation}\label{eq:homogenized_geodesic_distance}
    \dd^\mathrm{h}(z) \coloneqq \int_a^z \sqrt{2 \Theta^\mathrm{h} W(s)} \dd s.
\end{equation}
Since $u_n \to u$ in $L^1(\Omega)$ and the sequence is uniformly bounded in $L^\infty$, we get 
$$\dd^\mathrm{h} \circ u_n \to \dd^\mathrm{h} \circ u = \sigma^\mathrm{h} \ca_B \quad \text{in } L^1(\Omega),$$
and the lower semicontinuity of the total variation yields
\[
\mathcal{E}^\mathrm{h}_0 (u) = \sigma^\mathrm{h} \mathrm{Per}(\{u=b\}; \Omega) \leq \liminf_{n \to \infty} \int_\Om \sqrt{2 \Theta^\mathrm{h} W(u_n)} | \nabla u_n | \dd x.
\]

Using this together with Lemma \ref{lem:recovery_sequence}, we get that
\[
\lim_{n\to\infty} \mathcal{E}^\mathrm{h}_{\e_n}(u_n)
= \lim_{n\to\infty}\int_\Om \sqrt{2\Theta^\mathrm{h} W(u_n)} | \nabla u_n| \, \dd x = \mathcal{E}^\mathrm{h}_0(u),
\]
which proves the claim.

Taking now a test function $\phi \in C_c (\Omega)$, using the boundedness of $\Omega$ we have
\begin{align*}
    \left| \int_\Omega \left[ \sqrt{\frac{\e_n}{2}} | \nabla u_n | - \frac{1}{\sqrt{\e_n}} \sqrt{\Theta^\mathrm{h} W(u_n)} \right] \phi \, \dd x \right| &\leq \int_\Omega \left| \sqrt{\frac{\e_n}{2}} | \nabla u_n | - \frac{1}{\sqrt{\e_n}} \sqrt{\Theta^\mathrm{h} W(u_n)} \right| | \phi| \, \dd x \\
    &\leq \| \phi\|_\infty \left\| \sqrt{\frac{\e_n}{2}} | \nabla u_n | - \frac{1}{\sqrt{\e_n}} \sqrt{\Theta^\mathrm{h} W(u_n)} \right\|_{L^1} \\
    &\leq | \Omega |^{\frac12} \| \phi\|_\infty \left\| \sqrt{\frac{\e_n}{2}} | \nabla u_n | - \frac{1}{\sqrt{\e_n}} \sqrt{\Theta^\mathrm{h} W(u_n)} \right\|_{L^2} \to 0,
\end{align*}
where the last limit follows from \eqref{eq:equipartition_L^2}. Hence we obtain \eqref{eq:conv_meas_2}.\\

\textbf{Step 2: Validity of \eqref{eq:conv_meas_1}.}
Define, for each $n\in\N$, the Radon measures on $\Omega$
\[
\mu_n^\nabla \coloneqq \frac{\e_n}{2} | \nabla u_n |^2 \mathcal{L}^d \restr \Omega, \qquad \mu_n^W \coloneqq \frac{1}{\e_n} \Theta^\mathrm{h} W(u_n) \mathcal{L}^d \restr \Omega.
\]
Then, \eqref{eq:conv_meas_2} is equivalent to
\begin{equation}\label{eq:equipartition_measure_diff}
    \mu_n^\nabla - \mu_n^W \overset{*}{\rightharpoonup} 0 \qquad \text{ in } \mathcal{M}(\Omega) \text{ as } n \to \infty.
\end{equation}
Take $\phi \in C_c (\Omega)$, and define
\[
\Lambda_n \coloneqq \left| \int \phi\, \dd \mu_n^\nabla - \int \phi \, \dd \mu_n^W \right|.
\]
Substituting for $\mu_n^\nabla$ and $\mu_n^W$ we get
\begin{align*}
    \Lambda_n &= \left| \int_\Om \frac{\e_n}{2} | \nabla u_n|^2 \phi\, \dd x - \int_\Om \frac{1}{\e_n} \Theta^\mathrm{h} W(u_n) \phi \, \dd x \right| \\
    &\leq \int_\Om \left| \frac{\e_n}{2} | \nabla u_n|^2 - \frac{1}{\e_n} \Theta^\mathrm{h} W(u_n) \right| |\phi| \, \dd x \\
    &= \int_\Om \left| \sqrt{\frac{\e_n}{2}} |\nabla u_n| - \frac{1}{\sqrt{\e_n}} \sqrt{\Theta^\mathrm{h} W(u_n)} \right| \cdot \left| \sqrt{\frac{\e_n}{2}} |\nabla u_n| + \frac{1}{\sqrt{\e_n}} \sqrt{\Theta^\mathrm{h} W(u_n)} \right| |\phi| \, \dd x \\
    &\leq \| \phi \|_{L^\infty(\Omega)} \left\| \sqrt{\frac{\e_n}{2}} | \nabla u_n | - \frac{1}{\sqrt{\e_n}} \sqrt{\Theta^\mathrm{h} W(u_n)} \right\|_{L^2(\Omega)} \left\| \sqrt{\frac{\e_n}{2}} | \nabla u_n | + \frac{1}{\sqrt{\e_n}} \sqrt{\Theta^\mathrm{h} W(u_n)} \right\|_{L^2(\Omega)},
\end{align*}
where we used the equality $(a^2 - b^2) = (a-b)(a+b)$, together with H\"{o}lder's inequality. Using Lemma \ref{lem:recovery_sequence} we find that
\begin{align}
    \left\| \sqrt{\frac{\e_n}{2}} | \nabla u_n | + \frac{1}{\sqrt{\e_n}} \sqrt{\Theta^\mathrm{h} W(u_n)} \right\|_{L^2(\Omega)}^2 &\leq 2\left\| \sqrt{\frac{\e_n}{2}} | \nabla u_n | \right\|_{L^2(\Omega)}^2 + 2 \left\| \frac{1}{\sqrt{\e_n}} \sqrt{\Theta^\mathrm{h} W(u_n)} \right\|_{L^2(\Omega)}^2 \nonumber \\
    &= 2 \mathcal{E}_n^\mathrm{h} (u_n) \leq C. \label{eq:equipartition_sum_term}
\end{align}
Therefore, using \eqref{eq:equipartition_L^2} and \eqref{eq:equipartition_sum_term}, we obtain that 
\begin{align*}
    \lim_{n \to \infty} \Lambda_n &\leq \lim_{n \to \infty} \| \phi \|_{L^\infty(\Omega)} \left\| \sqrt{\frac{\e_n}{2}} | \nabla u_n | - \frac{1}{\sqrt{\e_n}} \sqrt{\Theta^\mathrm{h} W(u_n)} \right\|_{L^2(\Omega)} \left\| \sqrt{\frac{\e_n}{2}} | \nabla u_n | + \frac{1}{\sqrt{\e_n}} \sqrt{\Theta^\mathrm{h} W(u_n)} \right\|_{L^2(\Omega)} \\
    &\leq \lim_{n \to \infty} C \left\| \sqrt{\frac{\e_n}{2}} | \nabla u_n | - \frac{1}{\sqrt{\e_n}} \sqrt{\Theta^\mathrm{h} W(u_n)} \right\|_{L^2(\Omega)} \\
    &= 0.
\end{align*}
Thanks to the arbitrariness of $\phi$, we therefore obtain \eqref{eq:equipartition_measure_diff}.\\

\textbf{Step 3: Validity of \eqref{eq:conv_meas_3} and of \eqref{eq:conv_meas_4}.}
We observe now that the measure
\begin{equation*}
    \mu_n \coloneqq \mu_n^\nabla + \mu_n^W
\end{equation*}
is equivalent to the localized version of our functional $\mathcal{E}_{\varepsilon_n}^\mathrm{h}(u_n; S)$, for $S \subset \Omega$ measurable. We claim that $\mu_n$ converges weakly-$*$ in $\mathcal{M}(\Omega)$ to $\mu \coloneqq \sigma^\mathrm{h} | \nabla \mathbbm{1}_B| \restr \Omega$.

Indeed, let $U \subset \Omega$ an arbitrary open set. By the localized $\Gamma$-$\liminf$ inequality for the Modica-Mortola functional, the energy bounded inside any open set must be at least the energy of the limit interface inside that set, hence
\begin{equation}\label{eq:equipartition_lower}
    \liminf_{n \to \infty} \mu_n (U) \geq \mu(U).
\end{equation}

Let $K \subset \Omega$ be an arbitrary compact set. Its complement in the domain, $F \coloneqq \Omega \setminus K$, is open. Because $\mu_n$ is a non-negative Radon measure, we can decompose it as
$$ \mu_n (K) = \mu_n (\Omega) - \mu_n (F). $$
Taking the $\limsup$ as $n \to \infty$ on both sides yields
$$ \limsup_{n \to \infty} \mu_n (K) = \limsup_{n \to \infty} (\mu_n (\Omega) - \mu_n (F)). $$
Since $\{ u_n\}_n$ is a recovery sequence for $\mathcal{E}_\varepsilon^\mathrm{h}$ we have
\begin{equation}\label{eq:equipartition_recovery}
    \lim_n \mu_n (\Omega) = \mu(\Omega).
\end{equation}
Thus, we can combine \eqref{eq:equipartition_lower}, \eqref{eq:equipartition_recovery} and apply the Portmanteau Theorem (see \cite[Proposition 1.80]{ambrosio2000functions}) to prove that
\begin{equation}\label{eq:equipartition_sum}
    \mu_n^\nabla + \mu_n^W \overset{*}{\rightharpoonup} \sigma^\mathrm{h} | \nabla \mathbbm{1}_B | \restr \Omega \qquad \text{in } \mathcal{M}(\Omega) \quad \text{ as } n \to \infty.
\end{equation}

To conclude, it is enough to note that \eqref{eq:equipartition_measure_diff} together with \eqref{eq:equipartition_sum}, yields the validity of \eqref{eq:conv_meas_3} and of \eqref{eq:conv_meas_4} by linearity of weak-$*$ convergence.
\end{proof}


\section{Asymptotic behavior of the dissipation}\label{sec:diss}

In this section, we investigate the asymptotic behavior of the dissipation term.
In particular, we prove that in the regime $\delta\ll\varepsilon^{3/2}$, the contribution of the oscillations is negligible in the limit.

\begin{proof}[Proof of Proposition \ref{prop:dissipation}]
We divide the proof in steps.\\

\textbf{Step 0: Reduction to smooth test fields.}
First of all, we note that both sides of the identity
    \[
    \lim_{n \to \infty} \int_0^T \int_\Omega \nabla \mathcal{E}_{\varepsilon_n,\delta_n} (u_n)\, ( \nabla u_n \cdot \psi) \, \dd x \, \dd t
    = - \int_0^T \int_\Om (\psi \cdot \nu)\,\sigma^\mathrm{h} \mathrm{H}_{B(t)} \, \dd | D \ca_{B(t)}(x)| \, \dd t,
    \]
are linear in $\psi$ and bounded by $C\| \psi \|_{C^1}$, uniformly in $n$. For the left-hand side we use the equation $\e_n \partial_t u_n = -\nabla \mathcal{E}_{\e_n, \delta_n} (u_n)$, together with \eqref{eq:EDI_phase_field} and \eqref{eq:ass_bound_energies}, to get
\begin{align*}
    &\left| \int_0^T \int_\Omega \nabla \mathcal{E}_{\e_n,\delta_n} (u_n) (\nabla u_n \cdot \psi) \dd x \, \dd t \right| \\
    &\qquad\qquad\leq \| \psi \|_{L^\infty} \left( \int_0^T \int_\Omega \e_n | \partial_t u_n|^2 \dd x \, \dd t \right)^{1/2} \left( \int_0^T \int_\Omega \e_n |\nabla u_n|^2 \dd x \, \dd t \right)^{1/2} \\
    &\qquad\qquad\leq C \|\psi\|_{L^\infty},
\end{align*}
while for the right-hand side we have
$$ \left| - \int_0^T \int_\Om (\psi \cdot \nu)\,\sigma^\mathrm{h} \mathrm{H}_{B(t)} \, \dd | D \ca_{B(t)}(x)| \, \dd t \right| \leq \sigma^\mathrm{h} \| \nabla \psi\|_{L^\infty} \int_0^T \Per (B(t); \Omega) \dd t. $$
Since the space of functions $\psi\in C^\infty_c (\overline\Omega \times [0,T); \R^d)$ with \(\psi \cdot \nu_{\partial \Omega} =0\) is dense in the space of functions $\psi\in C^1_c (\overline\Omega \times [0,T); \R^d)$ with \(\psi \cdot \nu_{\partial \Omega} =0\) for the $C^1$ norm, it suffices to prove the statement for $\psi \in C^\infty_c (\overline\Omega \times [0,T); \R^d)$ with \(\psi \cdot \nu_{\partial \Omega} =0\), which we assume from now on.\\

\textbf{Step 1: Rewriting of the first variation.}
Let us take $\psi \in C_c^\infty (\overline \Omega \times [0,T); \mathbb{R}^d)$ with \(\psi \cdot \nu_{\partial \Omega} =0\). We define
\[
I_n (u_n) \coloneqq  G_n (u_n) + P_n (u_n), 
\]
where
\[
G_n (u_n) \coloneqq - \int_0^T \int_\Omega \varepsilon_n \Delta u_n( \nabla u_n \cdot \psi) \, \dd x \, \dd t, 
\]
and
\[
P_n (u_n) \coloneqq \int_0^T \int_\Omega \frac{1}{\e_n} \Theta \left( \frac{x}{\delta_n} \right) W'(u_n)  ( \nabla u_n \cdot \psi) \, \dd  x \, \dd t,
\]
such that it holds
$$ \int_0^T \int_\Omega \nabla \mathcal{E}_{\varepsilon_n,\delta_n} (u_n) ( \nabla u_n \cdot \psi) \, \dd x \, \dd t = I_n(u_n) = G_n(u_n) + P_n(u_n).$$
Let us rewrite $G_n(u_n)$. Integrating by parts using the homogeneous Neumann boundary conditions we get
\begin{align*}
    G_n (u_n) &= - \int_0^T \int_\Om \e_n \Delta u_n \left( \nabla u_n \cdot \psi \right) \, \dd x \, \dd t \\
    &= \int_0^T \int_\Om \e_n \nabla u_n \cdot \nabla \left( \nabla u_n \cdot \psi \right) \, \dd x \, \dd t \\
    &= \int_0^T \int_\Om \e_n \left( \nabla u_n \otimes \nabla u_n \right) : \nabla \psi \, \dd x \, \dd t + \int_0^T \int_\Om \frac{\e_n}{2} \nabla \left( | \nabla u_n |^2 \right) \cdot \psi \, \dd x \, \dd t \\
    &= \int_0^T \int_\Om \e_n \left( \nabla u_n \otimes \nabla u_n \right) : \nabla \psi \, \dd x \, \dd t - \int_0^T \int_\Om \frac{\e_n}{2} | \nabla u_n |^2 \mathrm{div}\psi \, \dd x \, \dd t.
\end{align*}
Let us now rewrite $P_n(u_n)$. Separating the contributions of $\Theta^\mathrm{h}$ from $\Theta$, and using the chain rule on $\nabla ( W(u_n))$, we get
\begin{align*}
    P_n (u_n) &= \int_0^T \int_\Om \frac{1}{\e_n} \Theta \left( \frac{x}{\delta_n} \right) W'(u_n) \nabla u_n \cdot \psi \, \dd x \, \dd t \\
    &= \int_0^T \int_\Om \frac{1}{\e_n} \Theta^\mathrm{h} W'(u_n) \nabla u_n \cdot \psi \, \dd x \, \dd t + \int_0^T \int_\Om \frac{1}{\e_n} \left[ \Theta \left( \frac{x}{\delta_n} \right) - \Theta^\mathrm{h} \right] W'(u_n) \nabla u_n \cdot \psi \, \dd x \, \dd t \\
    &= - \int_0^T \int_\Om \frac{1}{\e_n} \Theta^\mathrm{h} W(u_n) \mathrm{div} \psi \, \dd x \, \dd t + \int_0^T \int_\Om \frac{1}{\e_n} \left[ \Theta \left( \frac{x}{\delta_n} \right) - \Theta^\mathrm{h} \right] W'(u_n) \nabla u_n \cdot \psi \, \dd x \, \dd t,
\end{align*}
where in the last step the boundary term vanishes thanks to \(\psi \cdot \nu_{\partial \Omega} =0\). Thus, we can write $I_n (u_n)$ as follows:
\begin{align*}
    I_n (u_n) &= \int_0^T \int_\Omega \left[ \varepsilon_n ( \nabla u_n \otimes \nabla u_n ) : \nabla \psi - \left( \frac{\varepsilon_n}{2} | \nabla u_n|^2 + \frac{1}{\varepsilon_n} \Theta^\mathrm{h} W(u_n) \right) \mathrm{div}\psi \right] \, \dd x \, \dd t \\
    &\hspace{2cm}+ \int_0^T \int_\Omega \frac{1}{\varepsilon_n} \left[ \Theta \left( \frac{x}{\delta_n} \right) - \Theta^\mathrm{h} \right] W'(u_n) \nabla u_n \cdot \psi \, \dd x \, \dd t. \\
    &= I_n^\mathrm{h} (u_n) + I_n^\mathrm{o} (u_n).
\end{align*}
We now study the two terms separately.\\

\textbf{Step 2: Negligible energy of oscillations.}
We claim that
\begin{equation}\label{eq:dissipation_oscillations}
    \lim_{n\to\infty} I_n^\mathrm{o} (u_n) = \lim_{n\to\infty} \int_0^T\int_\Omega \frac{1}{\varepsilon_n} \left[ \Theta \left( \frac{x}{\delta_n} \right) - \Theta^\mathrm{h} \right] W'(u_n) \nabla u_n \cdot \psi \, \dd x \, \dd t = 0,
\end{equation}
in the regime $\delta_n \ll \varepsilon_n^{3/2}$.

We show that dissipation term related to the oscillations of $\Theta$ is asymptotically negligible in our regime. This is the key point where the assumption $\delta_n\ll\varepsilon_n^{3/2}$ enters into play. A direct approach to estimating the integral will only work in the regime where $\delta_n\ll\varepsilon_n^2$. Thus we need to do a more sophisticated analysis. The main idea is to write the integrand in terms of a Poisson equation and then to leverage the integration by parts and estimates on \(u_n\). To pursue this strategy, we first define the periodic function \(f\colon Y\to\R\) as the solution to the Poisson equation with periodic boundary conditions
\[
    \Delta f(y) = \Theta(y) - \Theta^\mathrm{h}.
\]
This is well-defined as $\Theta - \Theta^\mathrm{h}$ has zero mean over $Y$.
By classical elliptic regularity theory (see \cite[Sections 9.4--9.5]{gilbarg1977elliptic}), we have that \(f\in W^{2,p}_\#(Y)\) for all \(p<\infty\) with the estimate
\[
    \|f\|_{W^{2,p}(Y)} \leq C(p) \|\Theta - \Theta^\mathrm{h}\|_{L^p(Y)}\leq C.
\]
We use the usual periodic extension of $f$ to $\R^d$ and define the rescaled function
$f_n(x) \coloneqq f \left( \frac{x}{\delta_n} \right)$. Note that, thanks to the chain rule, we have
$$ ( \Delta_y f) \left( \frac{x}{\delta_n} \right) = \delta_n^2 \Delta_x f_n(x). $$
In the sequel, we will repeatedly use the estimate
\begin{equation}\label{eq:estimates_f_delta}
    \|f_n\|_{L^\infty(\Omega)} \leq C, \qquad \|\nabla f_n\|_{L^\infty(\Omega; \R^d)} \leq \frac{C}{\delta_n}
\end{equation}

We can then write the integrand in \eqref{eq:dissipation_oscillations} in terms of \(f_n\) as
\[
    I_n^\mathrm{o} (u_n) = \int_0^T\int_\Omega \frac{1}{\varepsilon_n} \Delta f\left(\frac{x}{\delta_n}\right) W'(u_n) \nabla u_n \cdot \psi \, \dd x \, \dd t = \frac{\delta_n^2}{\varepsilon_n} \int_0^T\int_\Omega \Delta f_n \left[ \nabla (W(u_n)) \cdot \psi \right]\, \dd x \, \dd t.
\]
We perform integration by parts three times to get a more usable expression.

Some of the boundary terms vanish since \(\psi\cdot \nu_{\partial \Omega} = 0\) and \(\nabla u_n \cdot \nu_{\partial \Omega}= 0\). To better see the integration by parts, we use Einstein summation convention and write
\begin{align}
    I_n^\mathrm{o} (u_n) & = \frac{\delta_n^2}{\varepsilon_n} \int_0^T \int_\Omega \partial_i \partial_i f_n \, \partial_j (W(u_n)) \, \psi_j \, \dd x \, \dd t \nonumber \\
    & = - \frac{\delta_n^2}{\varepsilon_n} \int_0^T \int_\Omega \partial_i f_n \, \partial_i \partial_j (W(u_n)) \, \psi_j \, \dd x \, \dd t - \frac{\delta_n^2}{\varepsilon_n} \int_0^T \int_\Omega \partial_i f_n \, \partial_j (W(u_n)) \, \partial_i\psi_j \, \dd x \, \dd t \nonumber\\
    &\qquad+\frac{\delta_n^2}{\varepsilon_n} \int_0^T \int_{\partial\Omega} \nu^i_{\partial\Omega} \partial_i f_n \, \partial_j (W(u_n)) \, \psi_j \, \mathcal{H}^{d-1} \, \dd t\nonumber \\
    & = \frac{\delta_n^2}{\varepsilon_n} \int_0^T \int_\Omega \partial_j\partial_i f_n \, \partial_i (W(u_n)) \, \psi_j \, \dd x \, \dd t + \frac{\delta_n^2}{\varepsilon_n} \int_0^T \int_\Omega \partial_i f_n \, \partial_i (W(u_n)) \,\partial_j \psi_j \, \dd x \, \dd t \nonumber \\
    &\qquad - \frac{\delta_n^2}{\varepsilon_n} \int_0^T \int_\Omega \partial_i f_n \, \partial_j (W(u_n)) \, \partial_i\psi_j \, \dd x \, \dd t
    +\frac{\delta_n^2}{\varepsilon_n} \int_0^T \int_{\partial\Omega} \nu^i_{\partial\Omega} \partial_i f_n \, \partial_j (W(u_n)) \, \psi_j \, \mathcal{H}^{d-1} \, \dd t\nonumber\\
    & = -\frac{\delta_n^2}{\varepsilon_n} \int_0^T \int_\Omega \partial_jf_n \, \partial_i \partial_i (W(u_n)) \, \psi_j \, \dd x \, \dd t -\frac{\delta_n^2}{\varepsilon_n} \int_0^T \int_\Omega \partial_jf_n \, \partial_i (W(u_n)) \, \partial_i \psi_j \, \dd x \, \dd t \nonumber\\
    &\qquad + \frac{\delta_n^2}{\varepsilon_n} \int_0^T \int_\Omega \partial_i f_n \, \partial_i (W(u_n)) \,\partial_j \psi_j \, \dd x \, \dd t - \frac{\delta_n^2}{\varepsilon_n} \int_0^T \int_\Omega \partial_i f_n \, \partial_j (W(u_n)) \, \partial_i\psi_j \, \dd x \, \dd t \nonumber\\
    &\qquad +\frac{\delta_n^2}{\varepsilon_n} \int_0^T \int_{\partial\Omega} \nu^i_{\partial\Omega} \partial_i f_n \, \partial_j (W(u_n)) \, \psi_j \, \mathcal{H}^{d-1} \, \dd t\nonumber\\
    & = -\frac{\delta_n^2}{\varepsilon_n} \int_0^T \int_\Omega \partial_jf_n \, \partial_i \partial_i (W(u_n)) \, \psi_j \, \dd x \, \dd t \nonumber\\
    &\qquad + \frac{\delta_n^2}{\varepsilon_n} \int_0^T \int_\Omega f_n \, \left[\partial_i \partial_j(W(u_n)) \, \partial_i \psi_j + \partial_i W(u_n)\partial_j\partial_i \psi_j\right]\, \dd x \, \dd t \nonumber\\
    &\qquad - \frac{\delta_n^2}{\varepsilon_n} \int_0^T \int_\Omega f_n \left[\, \partial_i \partial_i (W(u_n)) \,\partial_j \psi_j + \partial_i W(u_n)\partial_j\partial_i \psi_j\right]\, \dd x \, \dd t\nonumber\\
    & \qquad + \frac{\delta_n^2}{\varepsilon_n} \int_0^T \int_\Omega f_n \, \left[\partial_i \partial_j (W(u_n)) \, \partial_i\psi_j + \partial_j (W(u_n)) \, \partial_i \partial_i\psi_j \right]\, \dd x \, \dd t \nonumber \\
    &\qquad +\frac{\delta_n^2}{\varepsilon_n} \int_0^T \int_{\partial\Omega} \nu^i_{\partial\Omega} \partial_i f_n \, \partial_j (W(u_n)) \, \psi_j \,\mathcal{H}^{d-1} \dd t\nonumber\\
    &\qquad -\frac{\delta_n^2}{\varepsilon_n} \int_0^T \int_{\partial\Omega}f_n\left[\nu^j_{\partial\Omega}\partial_i(W(u_n))\partial_i\psi_j+ \nu^i_{\partial\Omega}\partial_j(W(u_n))\partial_i\psi_j\right]\, \mathcal{H}^{d-1} \, \dd t\nonumber
\end{align}
Rewriting the terms in vector form, we have
\begin{align}
    I_n^\mathrm{o} (u_n) & = \frac{\delta_n^2}{\varepsilon_n} \int_0^T\int_\Omega f_n \left[2\nabla^2 (W(u_n)) : \nabla\psi + \nabla (W(u_n)) \cdot \Delta\psi - \Delta (W(u_n))\mathrm{div} \psi\right]\, \dd x \, \dd t\nonumber \\
    & \qquad -\frac{\delta_n^2}{\varepsilon_n} \int_0^T\int_\Omega \Delta (W(u_n))\left[\nabla f_n\cdot \psi\right]\, \dd x \, \dd t \nonumber \\
    &\quad  +\frac{\delta_n^2}{\varepsilon_n} \int_0^T \int_{\partial\Omega} (\nabla f_n \cdot \nu_{\partial \Omega})\, \nabla (W(u_n)) \cdot \psi - f_n ([\nu \otimes \nabla (W(u_n))]: [\nabla \psi + \nabla \psi^T] ) \,\mathcal{H}^{d-1} \dd t\nonumber\\
    & \qquad \eqqcolon A_n + B_n + D_n,
\end{align}
where we have defined \(A_n\) and \(B_n\) as the two bulk integrals and \(D_n\) as the boundary integral above. We now estimate these terms separately. \\

\textbf{Step 2.1.}
We claim that $A_n \to 0$ in the regime $\delta_n \ll \varepsilon_n$.
Simplifying the derivatives of \(W(u_n)\) using the chain rule, we have
\begin{align*}
    \nabla (W(u_n)) & = W'(u_n) \nabla u_n, \\
    \nabla^2 (W(u_n)) & = W''(u_n) \nabla u_n \otimes \nabla u_n + W'(u_n) \nabla^2 u_n.
\end{align*}
Since \(u_n\) is uniformly bounded in \(L^\infty\) and \(W\in C^2_{loc}\), we have that \(W'(u_n)\) and \(W''(u_n)\) are uniformly bounded in \(L^\infty\). Using these estimates together with the energy bounds, we have
\begin{equation}\label{eq:estimates_Wun}
    \left| \nabla (W(u_n)) \right| \leq C \sqrt{W(u_n)}|\nabla u_n|, \qquad |\nabla^2 (W(u_n))| \leq C \left( |\nabla u_n|^2 + \sqrt{W(u_n)}|\nabla^2 u_n| \right),
\end{equation}
where we have used \eqref{eq:sqrt} in the inequalities to estimate \(W'(u_n)\). Now we can estimate \(A_n\) using \eqref{eq:estimates_f_delta} and \eqref{eq:estimates_Wun} to get
\begin{align*}
    |A_n| &\leq C\frac{\delta_n^2}{\varepsilon_n} \int_0^T\int_\Omega \left[ \sqrt{W(u_n)} | \nabla u_n| + |\nabla u_n|^2 + \sqrt{W(u_n)}|\nabla^2 u_n| \right]\, \dd x \, \dd t\\
    &\leq C\frac{\delta_n^2}{\varepsilon_n} \int_0^T \left[ \mathcal{E}_{\varepsilon_n,\delta_n} (u_n^0) + \|\nabla u_n\|_{L^2}^2 + \left\|\sqrt{W(u_n)}\right\|_{L^2} \|\nabla^2 u_n\|_{L^2} \right] \, \dd t \\
    &\leq C \frac{\delta_n^2}{\varepsilon_n} \left( \mathcal{E}_{\varepsilon_n,\delta_n} (u_n^0) + \frac{1}{\varepsilon_n} + T^{1/2} \sup_{t \in (0,T)} \| \sqrt{W(u_n)} \|_{L^2(\Omega)} \left( \int_0^T \| \nabla^2 u_n \|^2_{L^2(\Omega)} \dd t \right)^{1/2} \right),
\end{align*}
where in the last inequality we used Cauchy-Schwarz in time on the last term.

Using the energy bounds and the estimate from \ref{thm:existence_phase_field}, we have
\begin{equation}
    |A_n| \leq C\frac{\delta_n^2}{\varepsilon_n} \left(1 + \frac{1}{\varepsilon_n} + \frac{\varepsilon_n^{1/2}}{\varepsilon_n^{3/2}}\right) \leq C\frac{\delta_n^2}{\varepsilon_n^{2}}.
\end{equation}

Letting \(n \to \infty\), we have that \(A_n \to 0\) if \(\delta_n \ll \varepsilon_n\). \\

\textbf{Step 2.2.}
We claim that, up to boundary terms, $B_n \to 0$ in the regime $\delta_n \ll \varepsilon_n^{3/2}$. We can rewrite the Laplacian of \(W(u_n)\) using chain rule and the PDE satisfied by \(u_n\) to get
\begin{align*}
    \Delta (W(u_n)) & = W''(u_n) |\nabla u_n|^2 + W'(u_n) \Delta u_n \\
    & = W''(u_n) |\nabla u_n|^2 + W'(u_n) \left(\frac{1}{\varepsilon_n^2} \Theta\left(\frac{x}{\delta_n}\right) W'(u_n) + \partial_t u_n\right)\\
    &= W''(u_n) |\nabla u_n|^2 + \frac{1}{\varepsilon_n^2} \Theta\left(\frac{x}{\delta_n}\right) |W'(u_n)|^2 + \partial_t W(u_n).
\end{align*}
Thus, we split \(B_n\) into three terms
\begin{align*}
    B_n & = -\frac{\delta_n^2}{\varepsilon_n} \int_0^T\int_\Omega \left[ W''(u_n) |\nabla u_n|^2 + \frac{1}{\varepsilon_n^2} \Theta\left(\frac{x}{\delta_n}\right) |W'(u_n)|^2 + \partial_t W(u_n)\right]\left[\nabla f_n\cdot \psi\right]\, \dd x \, \dd t\\
    & \eqqcolon B_{n,1} + B_{n,2} + B_{n,3},
\end{align*}
where we have defined \(B_{n,1}\), \(B_{n,2}\), and \(B_{n,3}\) as the three integrands above. We now estimate these three terms separately. For \(B_{n,1}\), we do an extra integration by parts to get
\begin{equation*}
    B_{n,1} = \frac{\delta_n^2}{\varepsilon_n} \int_0^T\int_\Omega f_n \, \mathrm{div} \left( W''(u_n) |\nabla u_n|^2\psi \right)\, \dd x \, \dd t,
\end{equation*}
where the boundary terms vanish thanks to $\psi \cdot \nu_{\partial \Omega}=0$.
Using that \(f_n\) is bounded in \(L^\infty\),\(\psi\) is smooth, and that \(W \in C^{2,1}_\mathrm{loc}\) we have
\begin{equation} \label{eq:estimates_div}
    \left| \mathrm{div} \left( W''(u_n) \, |\nabla u_n|^2 \, \psi \right) \right| \leq C \left( |\nabla u_n|^2 + |\nabla u_n|^3 + |\nabla u_n| \, |\nabla^2 u_n| \right).
\end{equation}
To get a bound on the cubic term, we have to prove that $\nabla u_n \in L^3$. We do it by truncation and integration by parts. Let \(v_{M,n} \coloneqq \min\{|\nabla u_n|,M\}\) and note that we have the pointwise estimates
\begin{equation}
\label{eq:truncation_est}
  |v_{M,n}| \leq |\nabla u_n| \quad \text{and} \quad |\nabla v_{M,n}| \leq |\nabla|\nabla u_n||\leq |\nabla^2 u_n|.  
\end{equation}
We can then do another integration by parts to get
\begin{align*}
    \int_\Omega v_{M,n}|\nabla u_n|^2 \, \dd x & = \int_\Omega v_{M,n} \nabla u_n \cdot \nabla u_n \, \dd x = -\int_\Omega u_n \, \mathrm{div} (v_{M,n} \nabla u_n) \, \dd x \\
    & \leq C \int_\Omega |\nabla u_n| \, |\nabla^2 u_n| \, \dd x 
\end{align*}
where the boundary term of the integration by parts vanishes thanks to the homogeneous Neumann boundary condition and we have used \eqref{eq:truncation_est}. Since the right hand side is independent of \(M\), letting \(M \to \infty\) gives the required cubic estimate. 

Combining this cubic estimate with \eqref{eq:estimates_div} and the energy bounds, we have
\begin{align*}
    |B_{n,1}| &\leq C \frac{\delta_n^2}{\varepsilon_n} \int_0^T \int_\Omega \left[ |\nabla u_n|^2 + |\nabla u_n||\nabla^2 u_n| \right] \, \dd x \, \dd t \\
    &\leq C \frac{\delta_n^2}{\varepsilon_n} \int_0^T \left[ \|\nabla u_n\|_{L^2}^2 + \|\nabla u_n\|_{L^2} \|\nabla^2 u_n\|_{L^2} \right] \,\dd t \\
    &\leq C \frac{\delta_n^2}{\varepsilon_n} \left( \frac{1}{\varepsilon_n} + T^{1/2} \sup_{t \in (0,T)} \| \nabla u_n \|_{L^2(\Omega)} \left( \int_0^T \| \nabla^2 u_n \|^2_{L^2(\Omega)} \dd t \right)^{1/2} \right),
\end{align*}
where in the last inequality we used Cauchy-Schwarz in time on the last term. As for the estimate of $A_n$, using the energy bounds and the estimate from \ref{thm:existence_phase_field}, we get
$$ | B_{n,1} | \leq C \frac{\delta_n^2}{\varepsilon_n} \left( \frac{1}{\varepsilon_n} + \frac{1}{\varepsilon_n^{1/2}}\frac{1}{\varepsilon_n^{3/2}} \right) \leq C\frac{\delta_n^2}{\varepsilon_n^3}. $$
Thus, \(B_{n,1}\to 0\) if \(\delta_n \ll \varepsilon_n^{3/2}\). 

Now we turn to \(B_{n,3}\). By integration by parts in time, we have
\begin{align*}
    |B_{n,3}| &= \left| \frac{\delta_n^2}{\varepsilon_n} \int_0^T \int_\Omega \partial_t W(u_n) \left( \nabla f_n \cdot \psi \right)\, \dd x \, \dd t \right| \\
    &\leq \left| \frac{\delta_n^2}{\varepsilon_n} \int_0^T \int_\Omega W(u_n) \left(\nabla f_n \cdot \partial_t \psi \right)\, \dd x \, \dd t \right| + \left| \frac{\delta_n^2}{\varepsilon_n} \int_\Omega W(u_n) \left(\nabla f_n \cdot \psi \right) \, \dd x \Big|_{t=0}^{t=T} \right| \\
    & \leq C \frac{\delta_n^2}{\varepsilon_n} \|\nabla f_n\|_{L^\infty} \int_0^T \int_\Omega W(u_n) \, \dd x \, \dd t + C \frac{\delta_n^2}{\varepsilon_n} \|\nabla f_n\|_{L^\infty} \sup_{t \in [0,T]} \int_\Omega W(u_n) \dd x\\
    & \leq C \delta_n,
\end{align*}
where in the last inequality we used the energy bounds and \eqref{eq:estimates_f_delta}. 
Thus, \(B_{n,3}\to 0\) as \(n\to\infty\). 

Now it only remains to prove that \(B_{n,2}\to 0\) as \(n\to\infty\). In order to obtain a sharper estimate, we use the Poisson equation to rewrite \(\Theta\left(\frac{x}{\delta_n}\right)\) in terms of \(f_n\) to get
\begin{align*}
    B_{n,2} &= - \frac{\delta_n^2}{\varepsilon_n^3} \int_0^T \int_\Omega \left( \Theta^\mathrm{h} + \Delta f \left(\frac{x}{\delta_n}\right)\right) |W'(u_n)|^2 \left(\nabla f_n\cdot \psi\right)\, \dd x \, \dd t\\
    & = - \frac{\delta_n^2}{\varepsilon_n^3} \int_0^T \int_\Omega \Theta^\mathrm{h} \, |W'(u_n)|^2 \left(\nabla f_n\cdot \psi\right)\, \dd x \, \dd t -\frac{\delta_n^4}{\varepsilon_n^3} \int_0^T \int_\Omega \Delta f_n \, |W'(u_n)|^2 \left(\nabla f_n\cdot \psi\right)\, \dd x \, \dd t
\end{align*}
This allows us to integrate by parts twice in the \(\Delta f_n\) term to simplify the expression. Again, we use Einstein summation convention to make the integration by parts more clear.
\begin{align*}
    &\int_0^T \int_\Omega \partial_i \partial_i f_n \, \partial_j f_n \, (|W'(u_n)|^2 \psi_j)\, \dd x \, \dd t \\
    &\qquad = - \int_0^T \int_\Omega \partial_i f_n \, \partial_j f_n \, \partial_i (|W'(u_n)|^2 \psi_j)\, \dd x \, \dd t - \int_0^T \int_\Omega \partial_i f_n \, \partial_i \partial_j f_n \, (|W'(u_n)|^2 \psi_j)\, \dd x \, \dd t \\
    &\qquad\qquad + \int_0^T \int_{\partial \Omega} (\partial_i f_n \, \nu_i) \, (\partial_j f_n \, \psi_j) \, |W'(u_n)|^2 \, \mathcal{H}^{d-1} \, \dd t \\
    &\qquad = - \int_0^T \int_\Omega \partial_i f_n \, \partial_j f_n \, \partial_i (|W'(u_n)|^2 \psi_j)\, \dd x \, \dd t + \frac{1}{2} \int_0^T \int_\Omega |\nabla f_n|^2 \, \partial_j (|W'(u_n)|^2 \psi_j)\, \dd x \, \dd t \\
    &\qquad\qquad + \int_0^T \int_{\partial \Omega} (\partial_i f_n \, \nu_i) \, (\partial_j f_n \, \psi_j) \, |W'(u_n)|^2 \, \mathcal{H}^{d-1} \, \dd t \\
    &\qquad = - \int_0^T \int_\Omega (\nabla f_n \otimes \nabla f_n) : \nabla (|W'(u_n)|^2 \psi)\, \dd x \, \dd t + \frac{1}{2} \int_0^T\int_\Omega |\nabla f_n|^2 \, \mathrm{div} (|W'(u_n)|^2 \psi)\, \dd x \, \dd t \\
    &\qquad\qquad + \int_0^T \int_{\partial \Omega} (\nabla f_n \cdot \nu) (\nabla f_n \cdot \psi) |W'(u_n)|^2 \, \mathcal{H}^{d-1} \, \dd t.
\end{align*}
Thus, after also integrating by parts in the first term, we have
\begin{multline}
    B_{n,2} = \frac{\delta_n^2}{\varepsilon_n^3} \int_0^T \int_\Omega \Theta^\mathrm{h} f_n \, \mathrm{div} (|W'(u_n)|^2 \psi)\, \dd x \, \dd t + \frac{\delta_n^4}{\varepsilon_n^3} \int_0^T \int_\Omega (\nabla f_n \otimes \nabla f_n) : \nabla (|W'(u_n)|^2 \psi)\, \dd x \, \dd t\\
    - \frac{\delta_n^4}{2\varepsilon_n^3} \int_0^T \int_\Omega |\nabla f_n|^2 \, \mathrm{div} (|W'(u_n)|^2 \psi)\, \dd x \, \dd t \\
    - \frac{\delta_n^4}{\varepsilon_n^3} \int_0^T \int_{\partial \Omega} (\nabla f_n \cdot \nu) (\nabla f_n \cdot \psi) | W'(u_n)|^2 \mathcal{H}^{d-1} \dd t.
\end{multline}
We define 
\begin{equation}
    D_n' \coloneqq \frac{\delta_n^4}{\varepsilon_n^3} \int_0^T \int_{\partial \Omega} (\nabla f_n \cdot \nu) (\nabla f_n \cdot \psi) | W'(u_n)|^2 \mathcal{H}^{d-1} \dd t.
\end{equation}
We claim that $D_n, D_n' \to 0$ in the regime $\delta_n \ll \varepsilon_n^{3/2}$, and we will prove this in Step 2.3. 

Observe that we have
\begin{equation}\label{eq:estimates_grad_Wun}
    |\nabla (|W'(u_n)|^2 \psi)| \leq C (|W'(u_n)|^2 + |W'(u_n)| \, |W''(u_n)| \,|\nabla u_n| ) \leq C (W(u_n) + \sqrt{W(u_n)}\, |\nabla u_n| ).
\end{equation}

Thus using \eqref{eq:estimates_f_delta}, energy bounds, and \eqref{eq:estimates_grad_Wun}, we have
\begin{align*}
    |B_{n,2} + D_n'| & \leq C \frac{\delta_n^2}{\varepsilon_n^3} \int_0^T \int_\Omega \left[ W(u_n) + \sqrt{W(u_n)}|\nabla u_n| \right]\,\dd x \, \dd t \\
    & \leq C \left( \frac{\delta_n^2}{\varepsilon_n^2} + \frac{\delta_n^2}{\varepsilon_n^3} \right),
\end{align*}
which vanishes in the regime \(\delta_n \ll \varepsilon_n^{3/2}\).\\

\textbf{Step 2.3.}
We now estimate $D_n$ and $D_n'$. Using \eqref{eq:estimates_f_delta}, together with
$$ | W'(u_n)|^2 \leq C W(u_n), \qquad | \nabla (W(u_n))| \leq C \sqrt{W(u_n)} |\nabla u_n| \leq C \left( \frac{\varepsilon_n}{2} | \nabla u_n|^2 + \frac{1}{\varepsilon_n} \Theta^\mathrm{h} W(u_n) \right), $$
we get that
\begin{align}
    | D_n| &\leq C \frac{\delta_n^2}{\varepsilon_n} ( \| \nabla f_n\|_\infty + \| f_n \|_\infty ) \| \psi\|_{C^1} \int_0^T \int_{\partial \Omega} | \nabla (W(u_n))| \mathcal{H}^{d-1} \dd t \nonumber\\
    &\leq C \frac{\delta_n}{\varepsilon_n} \int_0^T \int_{\partial \Omega} \left[ \frac{\varepsilon_n}{2} | \nabla u_n |^2 + \frac{1}{\varepsilon_n} \Theta^\mathrm{h} W(u_n) \right] \mathcal{H}^{d-1} \dd t, \label{eq:estimate_boundary_Dn} \\
    | D_n'| &\leq C \frac{\delta_n^4}{\varepsilon_n^3} \| \nabla f_n \|_\infty^2 \int_0^T \int_{\partial \Omega} W(u_n) \mathcal{H}^{d-1} \dd t \nonumber\\
    &\leq C \frac{\delta_n^2}{\varepsilon_n^2} \int_0^T \int_{\partial \Omega} \left[ \frac{\varepsilon_n}{2} | \nabla u_n |^2 + \frac{1}{\varepsilon_n} \Theta^\mathrm{h} W(u_n) \right] \mathcal{H}^{d-1} \dd t. \label{eq:estimate_boundary_Dnprime}
\end{align}
Therefore, in order to bound the contribution of the boundary terms $D_n$ and $D_n'$, we need to estimate the term
$$ \int_0^T \int_{\partial \Omega} \left[ \frac{\varepsilon_n}{2} | \nabla u_n |^2 + \frac{1}{\varepsilon_n} \Theta^\mathrm{h} W(u_n) \right] \mathcal{H}^{d-1} \dd t. $$
Set now the integrand of the previous integral as
$$ e_n^\mathrm{h} \coloneqq \frac{\varepsilon_n}{2} | \nabla u_n |^2 + \frac{1}{\varepsilon_n} \Theta^\mathrm{h} W(u_n). $$
Let $X \in C^1 (\overline{\Omega}; \R^d)$ such that $X = \nu_{\partial \Omega}$ on $\partial \Omega$. This is possible since $\Omega$ has a $C^2$ boundary, and we can take a $C^1$ extension of $\nu_{\partial \Omega}$. We now define
$$ Z_n \coloneqq \varepsilon_n (X \cdot \nabla u_n) \nabla u_n - e_n^\mathrm{h} X. $$
Since for a fixed $t \in (0,T)$ we have $u_n(\cdot,t)\in H^2(\Omega) \cap L^\infty(\Omega)$, we have $Z_n \in W^{1,1}(\Omega; \R^d)$, and a direct computation gives
\begin{equation*}
    \mathrm{div}Z_n = (X \cdot \nabla u_n) \left( \varepsilon_n \Delta u_n - \frac{1}{\varepsilon_n} \Theta^\mathrm{h} W'(u_n) \right) + \varepsilon_n ( \nabla u_n \otimes \nabla u_n ) : \nabla X - e_n^\mathrm{h} \mathrm{div}X. 
\end{equation*}
By the homogeneous Neumann boundary condition, we further have
$$ Z_n \cdot \nu_{\partial \Omega} = - e_n^\mathrm{h} X \cdot \nu_{\partial \Omega} = - e_n^\mathrm{h} \qquad \text{on } \partial \Omega. $$
Thus, using the divergence theorem for $W^{1,1}$, together with the identity
$$ \varepsilon_n \Delta u_n - \frac{1}{\varepsilon_n} \Theta^\mathrm{h} W'(u_n) = \varepsilon_n \partial_t u_n + \frac{1}{\varepsilon_n} \left[ \Theta \left( \frac{x}{\delta_n} \right) - \Theta^\mathrm{h} \right] W'(u_n), $$
give us
\begin{align}
    \int_{\partial \Omega} e_n^\mathrm{h} \mathcal{H}^{d-1} &= - \int_{\partial \Omega} Z_n \cdot \nu_{\partial \Omega} \mathcal{H}^{d-1} \nonumber \\
    &= - \int_\Omega \mathrm{div}Z_n \dd x \nonumber \\
    &= - \int_\Omega \varepsilon_n \partial_t u_n (X \cdot \nabla u_n) \dd x - \int_\Omega \frac{1}{\varepsilon_n} \left[ \Theta \left( \frac{x}{\delta_n} \right) - \Theta^\mathrm{h} \right] \nabla ( W(u_n)) \cdot X \dd x \label{eq:dissipation_boundary_lineone} \\
    &\qquad- \int_\Omega \varepsilon_n (\nabla u_n \otimes \nabla u_n ) : \nabla X \dd x + \int_\Omega e_n^\mathrm{h} \mathrm{div}X \dd x. \label{eq:dissipation_boundary_linetwo}
\end{align}
Integrating everything in time, we now estimate these four terms. 

The first term in \eqref{eq:dissipation_boundary_lineone} is bounded by
$$ \left| - \int_0^T \int_\Omega \varepsilon_n \partial_t u_n (X \cdot \nabla u_n) \dd x \right| \leq \| X \|_\infty \left( \int_0^T \int_\Omega \varepsilon_n | \partial_t u_n |^2 \dd x \dd t \right)^{\frac12} \left( \int_0^T \int_\Omega \varepsilon_n | \nabla u_n |^2 \dd x \dd t \right)^{\frac12}, $$
which is uniformly bounded thanks to \eqref{eq:EDI_phase_field} and \eqref{eq:ass_bound_energies}.

Both terms in \eqref{eq:dissipation_boundary_linetwo} are bounded by
\begin{align*}
    \left| - \int_\Omega \varepsilon_n (\nabla u_n \otimes \nabla u_n ) : \nabla X \dd x \right| &\leq \| \nabla X \|_\infty \int_0^T \int_\Omega \varepsilon_n | \nabla u_n |^2 \dd x \dd t, \\
    \left| \int_\Omega e_n^\mathrm{h} \mathrm{div}X \dd x \right| &\leq \| \nabla X \|_\infty \int_0^T \int_\Omega e_n^\mathrm{h} \dd x \dd t,
\end{align*}
which are both uniformly bounded by \eqref{eq:ass_bound_energies}.

For the second term in \eqref{eq:dissipation_boundary_lineone}, we substitute as before 
$$ \Theta \left( \frac{x}{\delta_n} \right) - \Theta^\mathrm{h} = \delta_n^2 \Delta f_n. $$
Integrating by parts we get
$$ -\int_0^T \int_\Omega \frac{\delta_n^2}{\varepsilon_n} \Delta f_n \nabla (W(u_n)) \cdot X \dd x \dd t = \frac{\delta_n^2}{\varepsilon_n} \int_0^T \int_\Omega \nabla f_n \cdot \nabla \big( \nabla (W(u_n)) \cdot X \big) \dd x \dd t, $$
where the boundary term vanishes since 
$$\nabla (W(u_n)) \cdot X = \nabla (W(u_n)) \cdot \nu_{\partial \Omega} = W'(u_n) \nabla u_n \cdot \nu_{\partial \Omega} = 0 \quad \partial \Omega, $$
by the homogeneous Neumann boundary condition. We then conclude by following the same steps as in Step 2.1, which give us that the right-hand side is bounded by
$$ C \frac{\delta_n}{\varepsilon_n} \int_0^T \int_\Omega \left[ | \nabla u_n|^2 + \sqrt{W(u_n)} | \nabla^2 u_n| + \sqrt{W(u_n)} | \nabla u_n| \right] \dd x \dd t \leq C \frac{\delta_n}{\varepsilon_n} \left( \frac{1}{\varepsilon_n} + \varepsilon_n^\frac12 \frac{1}{\varepsilon_n^\frac32} + 1  \right) \leq C \frac{\delta_n}{\varepsilon_n^2}. $$
Summing everything up, we proved that 
\[
    \int_0^T \int_{\partial \Omega} \left[ \frac{\varepsilon_n}{2} | \nabla u_n |^2 + \frac{1}{\varepsilon_n} \Theta^\mathrm{h} W(u_n) \right] \mathcal{H}^{d-1} \dd t \leq C \left( 1 + \frac{\delta_n}{\varepsilon_n^2} \right).
\]
Substituting this into \eqref{eq:estimate_boundary_Dn} and \eqref{eq:estimate_boundary_Dnprime}, we get
\[
    | D_n | \leq C \frac{\delta_n}{\varepsilon_n} \left( 1 + \frac{\delta_n}{\varepsilon_n^2} \right), \qquad | D_n' | \leq C \frac{\delta_n^2}{\varepsilon_n^2} \left( 1 + \frac{\delta_n}{\varepsilon_n^2} \right),
\]
which both vanish for $\delta_n \ll \varepsilon_n^{3/2}$.

Combining all the estimates, we have that \(I_n^\mathrm{o}(u_n)\to 0\) as \(n\to\infty\), which proves \eqref{eq:dissipation_oscillations}. \\

\textbf{Step 3: Convergence of homogeneous term.}
We now want to compute the limit of
\[
I_n^\mathrm{h} (u_n) = \int_0^T \int_\Omega \left[ \varepsilon_n ( \nabla u_n \otimes \nabla u_n ) : \nabla \psi - \left( \frac{\varepsilon_n}{2} | \nabla u_n|^2 + \frac{1}{\varepsilon_n} \Theta^\mathrm{h} W(u_n) \right) \mathrm{div}\, \psi \right] \, \dd x \, \dd t.
\]
We first identify the limit of 
$$ S_n(t) \coloneqq \int_\Omega \left[ \varepsilon_n ( \nabla u_n \otimes \nabla u_n ) : \nabla \psi - \left( \frac{\varepsilon_n}{2} | \nabla u_n|^2 + \frac{1}{\varepsilon_n} \Theta^\mathrm{h} W(u_n) \right) \mathrm{div}\, \psi \right] \, \dd x, $$
for a.e. $t \in (0,T)$, and then pass to the limit in the time integral using that
$$ I_n^\mathrm{h} (u_n) = \int_0^T S_n(t) \dd t. $$

Using \eqref{eq:assumption_conv_average_energy} together with the liminf inequality of Theorem \ref{thm:Gamma_convergence} (see Step 1.1 of the proof of Theorem \ref{thm:main_BV}), up to a further
subsequence (not relabeled) there exists a set $\mathcal{N}\subset(0,T)$ with $\mathcal{L}^1 (\mathcal{N}) = 0$ such that, for every
$t\in(0,T)\setminus\mathcal{N}$, it holds
\begin{equation}\label{eq:step3_ae}
u_n(\cdot,t)\to u(\cdot,t) \ \text{ in } L^1(\Omega), \qquad
\lim_{n\to\infty}\mathcal{E}_{\e_n,\delta_n}(u_n(\cdot,t)) = \mathcal{E}^\mathrm{h}_0(u(\cdot,t)).
\end{equation}
Moreover, $\sup_n\|u_n\|_{L^\infty(\Omega\times(0,T))}<\infty$ by \eqref{eq:bound_Linfty_solutions}. Hence, for every
$t\in(0,T)\setminus\mathcal{N}$, Lemma \ref{lem:recovery_sequence} and Proposition \ref{prop:equipartition} apply to the sequence
$\{u_n(\cdot,t)\}_n$. Fix such a $t$, and write $u_n$, $\psi$, $B$ for $u_n(\cdot,t)$, $\psi(\cdot,t)$, $B(t)$.

We first look at the limit of the second term in $S_n(t)$. By \eqref{eq:conv_meas_3} and \eqref{eq:conv_meas_4} of
Proposition \ref{prop:equipartition}, the measures
\[
\mu^\mathrm{h}_n\coloneqq \left( \frac{\varepsilon_n}{2} | \nabla u_n|^2 + \frac{1}{\varepsilon_n} \Theta^\mathrm{h} W(u_n) \right)\mathcal{L}^d\restr\Omega
\]
converge weakly-$*$ in $\mathcal{M}(\Omega)$ to $\sigma^\mathrm{h}|D\ca_B|\restr\Omega$, and, by Lemma \ref{lem:recovery_sequence}, we also get
$$\mu^\mathrm{h}_n(\Omega) = \mathcal{E}^\mathrm{h}_{\e_n}(u_n)\to\mathcal{E}^\mathrm{h}_0(u) = \sigma^\mathrm{h}|D\ca_B|(\Omega).$$
Weak-$*$ convergence together with the convergence of the total masses implies convergence against every bounded continuous
function on $\Omega$ (see \cite[Proposition 1.80]{ambrosio2000functions}). Since $\psi(t) \in C_c^1(\overline{\Omega}; \R^d)$, by narrow convergence on $C_b$ we get
\begin{align*}
    \lim_{n \to \infty} \int_\Om \left[ \frac{\varepsilon_n}{2} | \nabla u_n|^2 + \frac{1}{\varepsilon_n} \Theta^\mathrm{h} W(u_n) \right] \mathrm{div}\, \psi \, \dd x
    &= \int_\Om \sigma^\mathrm{h} \mathrm{div}\, \psi \, \dd | D \ca_B | \\
    &= \int_\Om \sigma^\mathrm{h} [\mathrm{Id} : \nabla \psi ] \, \dd | D \ca_B |.
\end{align*}

We now consider the first term in $S_n(t)$.
Define now the approximate normal
\begin{gather}\label{eq:nu_n}
    \nu_n(x) \coloneqq \begin{cases}
    \displaystyle
        \frac{\nabla u_n(x)}{| \nabla u_n(x) |} \qquad & \text{ if } | \nabla u_n| > 0, \\
        & \\
        0 \qquad & \text{ if } | \nabla u_n| = 0.
    \end{cases}
\end{gather}
We can write
\[
\int_\Om \varepsilon_n ( \nabla u_n \otimes \nabla u_n) : \nabla \psi \, \dd x = \int_\Om ( \nu_n \otimes \nu_n) : \nabla \psi ( \varepsilon_n | \nabla u_n|^2 \, \dd x ).
\]
We define the measures 
$$ \mu_n \coloneqq \nabla ( \dd^\mathrm{h} \circ u_n ) \mathcal{L}^d \restr \Omega = \sqrt{2 \Theta^\mathrm{h} W(u_n)} \nabla u_n \mathcal{L}^d \restr \Omega, $$
where $\dd^\mathrm{h}$ is defined in \eqref{eq:homogenized_geodesic_distance}.
Note that 
$$ \frac{\dd \mu_n}{\dd | \mu_n |} = \frac{\nabla u_n}{| \nabla u_n |} = \nu_n \quad |\mu_n|\text{-a.e.} $$
while its total variation is $\dd | \mu_n | = \sqrt{2 \Theta^\mathrm{h} W(u_n)} | \nabla u_n| \dd x$. Since $\dd^\mathrm{h} (u_n) \to \dd^\mathrm{h} (u) = \sigma^\mathrm{h} \ca_B$ in $L^1 (\Omega)$, we have 
$$\mu_n \stackrel{*}\rightharpoonup \sigma^\mathrm{h} D \ca_B \quad \text{in } \mathcal{M}(\Omega; \R^d), \qquad| \mu_n |(\Omega) \to \sigma^\mathrm{h} | D \ca_B |(\Omega), $$
by Step 1 of the proof of Proposition \ref{prop:equipartition}. Therefore, Reshetnyak's Continuity Theorem (see \cite[Theorem 2.39]{ambrosio2000functions}) applies to the measures $\mu_n$ and to the function 
\[
F(x,p) = |p|\left( \frac{p}{|p|} \otimes \frac{p}{|p|} \right) : \nabla \psi,
\]
extended by $0$ at $p=0$, which is continuous and positively one-homogeneous in $p$, and bounded on $\Omega \times \S^{d-1}$, giving
\begin{align*}
    \lim_{n\to \infty} \int_\Omega \left[ ( \nu_n \otimes \nu_n ) : \nabla \psi \right] \, \left( \sqrt{2 \Theta^\mathrm{h} W(u_n)} |\nabla u_n| \dd x \right) &= \lim_{n\to \infty} \int_\Omega \left[ ( \nu_n \otimes \nu_n ) : \nabla \psi \right] \, \dd | \mu_n | \\
    &= \int_\Omega \sigma^\mathrm{h} \, \left[ (\nu_B \otimes \nu_B ) : \nabla \psi \right] \, \dd | D \ca_B |.
\end{align*}

Using now \eqref{eq:equipartition_L^2}, we get
\begin{align*}
    &\int_\Omega \left| \varepsilon_n | \nabla u_n|^2 - \sqrt{2\Theta^\mathrm{h}W(u_n)} \, |\nabla u_n| \right|\,\dd x \\
    &\qquad\qquad\qquad\leq \sqrt{2}\,\| \sqrt{\varepsilon_n} \nabla u_n \|_{L^2(\Omega)} \left\| \sqrt{\frac{\varepsilon_n}{2}} \, |\nabla u_n| - \frac{1}{\sqrt{\varepsilon_n}} \sqrt{\Theta^\mathrm{h}W(u_n)} \right\|_{L^2(\Omega)} \to 0,
\end{align*}
and therefore, since $|(\nu_n \otimes \nu_n) : \nabla \psi | \leq \| \nabla \psi \|_\infty$, also that
\[
\lim_{n \to \infty} \int_\Om ( \nu_n \otimes \nu_n) : \nabla \psi \, \left( \varepsilon_n | \nabla u_n|^2 \, \dd x \right) = \int_\Om \sigma^\mathrm{h} \, \left[ ( \nu_B \otimes \nu_B ) : \nabla \psi \right] \, \dd | D \ca_B |.
\]
Combining the two results, we have proved that, for every $t \in (0,T) \setminus \mathcal{N}$, we have
\begin{equation}\label{eq:step3_pointwise}
    \lim_{n \to \infty} S_n(t) = S(t) \coloneqq - \int_\Om \sigma^\mathrm{h} [(\mathrm{Id} - \nu_{B(t)} \otimes \nu_{B(t)}) : \nabla \psi(\cdot,t) ] \, \dd | D \ca_{B(t)} |.
\end{equation}

We now pass to the limit in time. By \ref{H3}, \eqref{eq:EDI_phase_field} and \eqref{eq:ass_bound_energies}, for all $n\in \N$ and a.e. $t \in (0,T)$ we have
\[
|S_n(t)| \leq C \|\nabla\psi\|_\infty \,\mathcal{E}_{\e_n,\delta_n}(u_n(\cdot,t)) \leq C\|\nabla\psi\|_\infty\sup_{m\in\N}\mathcal{E}_{\e_m,\delta_m}(u_m^0) < \infty.
\]
Hence, by \eqref{eq:step3_pointwise} and the Dominated Convergence Theorem, we get
\[
\lim_{n \to \infty} I_n^\mathrm{h} (u_n) = \int_0^T S(t)\,\dd t
= - \int_0^T \int_\Om \sigma^\mathrm{h} [(\mathrm{Id} - \nu_{B} \otimes \nu_{B}) : \nabla \psi ] \, \dd | D \ca_{B} | \, \dd t.
\]
Since the right-hand side does not depend on the subsequence extracted above, the convergence holds along the whole sequence.
Together with \eqref{eq:dissipation_oscillations}, this gives
\[
\lim_{n \to \infty} I_n(u_n) = \lim_{n \to \infty} I_n^\mathrm{h} (u_n) = - \int_0^T \int_\Om \sigma^\mathrm{h} [(\mathrm{Id} - \nu_{B(t)} \otimes \nu_{B(t)}) : \nabla \psi ] \, \dd | D \ca_{B(t)} | \, \dd t,
\]
and we conclude.\\

Summing up, we proved that in the regime $\delta \ll \varepsilon^{3/2}$ it holds
\begin{align*}
    \lim_{n \to \infty} \int_0^T \int_\Omega \nabla \mathcal{E}_{\varepsilon_n,\delta_n} (u_n) \cdot ( \nabla u_n \cdot \psi) \, \dd x \, \dd t &= - \int_0^T \int_\Om \sigma^\mathrm{h} [(\mathrm{Id} - \nu_{B(t)} \otimes \nu_{B(t)}) : \nabla \psi ] \, \dd | D \ca_{B(t)} | \, \dd t.
\end{align*}
This concludes the proof.
\end{proof}


\section{Identification of the limiting equation}\label{sec:proof_main_BV}

We now proceed with proving the second main result of the manuscript, namely the fact that any limit of a sequence of solutions is a BV-solution of the mean curvature flow for the homogenized energy.

\begin{proof}[Proof of Theorem \ref{thm:main_BV}]
Note that we are under the assumptions of Theorem \ref{thm:main_cmpt}.
Therefore, up to a subsequence (not relabeled), there exists $u\in BV(\Omega\times[0,T];\{a,b\})$ such that $u_n\to u$ strongly in $L^1(\Omega\times[0,T])$.
We split the rest of the proof in several steps.\\

\textbf{Step 1: Regularity in time.} We now prove that, under assumption \eqref{eq:assumption_conv_average_energy} and {\textup{\ref{H2}}}, it holds that $u\in C^{\frac{1}{2}}([0,T]; L^1(\Omega;\{a,b\}))$.\\

\textbf{Step 1.1:} First, we prove that
\[
\lim_{n\to\infty} \mathcal{E}_{\e_n, \delta_n}(u_n(\cdot, t))
    = \mathcal{E}^\mathrm{h}_0(u(\cdot,t)),
\]
for a.e. $t\in (0,T)$ along a subsequence.
We follow the argument used in \cite[Lemma 2.11]{LauxSimon2018}.
We write
\begin{align}
\int_0^T |\mathcal{E}_{\e_n, \delta_n}(u_n(\cdot, t)) - \mathcal{E}^\mathrm{h}_0(u(\cdot,t)) | \dd t &= 
\int_0^T (\mathcal{E}_{\e_n, \delta_n}(u_n(\cdot, t)) - \mathcal{E}^\mathrm{h}_0(u(\cdot,t)) ) \dd t \nonumber \\
&\hspace{2cm}+ 2 \int_0^T [\mathcal{E}_{\e_n, \delta_n}(u_n(\cdot, t)) - \mathcal{E}^\mathrm{h}_0(u(\cdot,t)) ]_- \dd t, \label{eq:bv_solution_negativepart}
\end{align}
where $[z]_-\coloneqq \max\{0,-z\}$. Now, the first term on the right-hand side vanishes thanks to \eqref{eq:assumption_conv_average_energy}.
For the second term on the right-hand side, we note that the liminf inequality of Theorem \ref{thm:Gamma_convergence} yields that
\[
\lim_{n\to\infty}[\mathcal{E}_{\e_n, \delta_n}(u_n(\cdot, t)) - \mathcal{E}^\mathrm{h}_0(u(\cdot,t)) ]_- = 0.
\]
Therefore, since it holds
\[
0 \leq [\mathcal{E}_{\e_n, \delta_n}(u_n(\cdot, t)) - \mathcal{E}^\mathrm{h}_0(u(\cdot,t)) ]_ \leq \mathcal{E}^\mathrm{h}_0(u(\cdot,t)) \in L^1 (0,T),
\]
we can apply the Lebesgue Dominated Convergence Theorem to ensure that \eqref{eq:bv_solution_negativepart} vanishes in the limit.
This proves the claim.
In particular, note that the validity of this claim, together with assumption {\textup{\ref{H2}}} allows us to use the asymptotic equipartition principle provided by Proposition \ref{prop:equipartition}.\\

\textbf{Step 1.2:} 
Consider for each $n\in\N$ the function
\begin{equation}\label{eq:dh}
g_n(x,t)\coloneqq \dd^{\mathrm{h}}\circ u_n(x,t),
\end{equation}
where $\dd^\mathrm{h}$ is given in \eqref{eq:homogenized_geodesic_distance}.

We claim that the sequence $\{g_n\}_n$ is bounded in $C^{\frac{1}{2}}([0,T]; L^1(\Omega))$, that $u_n\to u$ in $C([0,T]; L^1 (\Omega))$ up to a subsequence, and that $u\in C^{\frac{1}{2}}([0,T]; L^1(\Omega; \{a,b\}))$.

First of all, assumption \eqref{eq:ass_bound_data} ensures that
\[
\sup_{n\in\N} \| g_n \|_{L^\infty([0,T]; L^1(\Omega))} < \infty.
\]
Now, applying H\"{o}lder's inequality in time and Cauchy--Schwarz in space, we estimate for any $s,t\in[0,T]$:
\begin{align}\label{eq:est_C12}
\int_\Omega &|g_n(x,t) - g_n(x,s)|\,\dd x
    \\
    &= \int_\Omega \left| \int_s^t \sqrt{2\Theta^\mathrm{h}W(u_n(x,\tau))}\,\partial_t u_n(x,\tau)\,\dd\tau \right| \dd x \nonumber \\
&\leq |s-t|^{\frac{1}{2}}\left[ \int_0^T \left( \int_\Omega \sqrt{2\Theta^\mathrm{h}W(u_n(x,\tau))}\,|\partial_t u_n(x,\tau)|\,\dd x \right)^2 \dd\tau \right]^{\frac{1}{2}} \nonumber \\
&\leq \sqrt{2}\,|s-t|^{\frac{1}{2}}\left[ \int_0^T \left( \int_\Omega \frac{1}{\e_n}\Theta^\mathrm{h}W(u_n(x,\tau))\,\dd x \right)
    \left(\int_\Omega \e_n |\partial_t u_n(x,\tau)|^2\,\dd x \right) \dd\tau \right]^{\frac{1}{2}} \nonumber \\
&\leq \sqrt{2}\,|s-t|^{\frac{1}{2}}\left[ \int_0^T \mathcal{E}^\mathrm{h}_n(u_n(\cdot,\tau))
    \left(\int_\Omega \e_n |\partial_t u_n(x,\tau)|^2\,\dd x \right) \dd\tau \right]^{\frac{1}{2}} \nonumber \\
&\leq \sqrt{2C}\,|s-t|^{\frac{1}{2}}\left( \mathcal{E}_n(u_n^0) \right)^{\frac{1}{2}}
    \left[ \int_0^T \int_\Omega \e_n |\partial_t u_n(x,\tau)|^2\,\dd x\,\dd\tau \right]^{\frac{1}{2}} \nonumber \\
&\leq \sqrt{2C}\,|s-t|^{\frac{1}{2}}\,\mathcal{E}_n(u_n^0) \nonumber \\
&\leq \widetilde{C}\,|s-t|^{\frac{1}{2}},
\end{align}
where we used \ref{H3} together with \eqref{eq:EDI_phase_field} in the fourth inequality to bound
\[
\mathcal{E}^\mathrm{h}_n (u_n (\cdot, \tau)) \leq C \mathcal{E}_n (u_n (\cdot, \tau)) \leq C \mathcal{E}_n (u_n^0),
\]
used \eqref{eq:EDI_phase_field} again in the fifth inequality to bound the dissipation integral, and applied \eqref{eq:ass_bound_energies} in the final step. Combining \eqref{eq:est_C12} with the uniform $L^\infty([0,T]; L^1(\Omega))$ bound, we obtain
\[
\sup_{n\in\N} \| g_n \|_{C^{\frac{1}{2}}([0,T]; L^1(\Omega))} \leq C < \infty.
\]
Moreover, $\{ g_n (\cdot,t) \}_n$ is bounded in $W^{1,1}(\Omega)$, and hence pre-compact in $L^1(\Omega)$, for each $t\in[0,T]$, since by Young's inequality
\[
\| \nabla g_n (\cdot,t) \|_{L^1(\Omega)}
    = \int_\Omega \sqrt{2\Theta^\mathrm{h} W(u_n(x,t))}\,|\nabla u_n(x,t)|\,\dd x
    \leq \mathcal{E}^\mathrm{h}_n (u_n (\cdot,t)) \leq C.
\]
Thus, up to a subsequence (not relabeled), the Ascoli--Arzel\`{a} Theorem ensures that $g_n\to g$ in $C([0,T];L^1(\Omega))$.

We now transfer this convergence to $u_n$. Set $R\coloneqq \sup_n\sup_{t\in[0,T]} \|u_n(\cdot,t)\|_{L^\infty(\Omega)}$, which is finite by \eqref{eq:bound_Linfty_solutions}. The function $\dd^\mathrm{h}$ is continuous and strictly increasing on $[-R,R]$, hence it is a homeomorphism onto $\dd^\mathrm{h}([-R,R])$ with uniformly continuous inverse. Let $\omega$ be a non-decreasing concave modulus of continuity for $(\dd^\mathrm{h})^{-1}$ on $\dd^\mathrm{h}([-R,R])$. By Jensen's inequality, for every $t\in[0,T]$,
\[
\int_\Omega |u_n(x,t)-u_m(x,t)|\,\dd x
    \leq |\Omega|\, \omega\!\left( \frac{1}{|\Omega|}\int_\Omega |g_n(x,t) - g_m(x,t)|\,\dd x \right),
\]
so $\{u_n\}_n$ is a Cauchy sequence in $C([0,T];L^1(\Omega))$, and therefore converges in $C([0,T];L^1(\Omega))$ to a limit function. By uniqueness of the limit, this coincides with the function $u$ provided by the compactness result. Since $u(\cdot,t)\in L^1(\Omega;\{a,b\})$ for a.e.\ $t\in[0,T]$ and $L^1(\Omega;\{a,b\})$ is closed in $L^1(\Omega)$, it follows that $u\in C([0,T];L^1(\Omega;\{a,b\}))$.\\

\textbf{Step 1.3.} 
We now claim that
\begin{equation}\label{eq:limit_sigma}
\lim_{n\to\infty} \int_\Omega \left|g_n- \sigma^\mathrm{h}\ca_{\{u(x, t)=b\}} \right| \dd x =0,
\end{equation}
for all $t\in[0,T]$.
Indeed, let
\[
M\coloneqq \sup_{|s| \leq R} W(s),
\]
where
\[
R\coloneqq \sup_{n\in\N}\sup_{t\in[0,T]} \| u_n(\cdot,t) \|_{L^\infty(\Omega)}.
\]
Thanks to \eqref{eq:bound_Linfty_solutions}, we have that $R<\infty$ and that $g_n$ is uniformly bounded in $L^\infty$.
Now, we write
\begin{align*}
&\int_\Omega |g_n(x,t) - \sigma^\mathrm{h}\ca_{\{u(\cdot, t)=b\}}(x)| \dd x 
\leq \sqrt{2 \Theta^{\mathrm{h}}M}
    \int_\Omega |u_n(x,t) - u(x,t)| \dd x,
\end{align*}
which vanishes as $n\to\infty$ for all $t\in[0,T]$, thanks to Step 1.2.\\

\textbf{Step 1.4.} We are now in position to prove the regularity in time.
By sending $n\to\infty$ in \eqref{eq:est_C12}, and using Step 1.3, we get that
\[
\int_\Omega \left|\sigma^\mathrm{h}\ca_{\{u(x, s)=b\}}- \sigma^\mathrm{h}\ca_{\{u(x, t)=b\}} \right| \dd x
    \leq C|s-t|^{\frac{1}{2}}.
\]
This provides the required regularity in time, as
\begin{equation*}
    \int_\Omega | u(x,s) - u(x,t)| \dd x = \frac{|b-a|}{\sigma^\mathrm{h}} \int_\Omega \left|\sigma^\mathrm{h}\ca_{\{u(x, s)=b\}}- \sigma^\mathrm{h}\ca_{\{u(x, t)=b\}} \right| \dd x \leq C\frac{|b-a|}{\sigma^\mathrm{h}} |s-t|^{\frac{1}{2}},
\end{equation*}
which implies $u \in C^{1/2} ([0,T]; L^1 (\Omega; \{a,b\}))$.\\

\textbf{Step 2: Existence of the normal velocity.}
We now show that the time derivative of the limiting function $u$ satisfies the requirements of being a normal velocity, namely (3) of Definition \ref{def:BV_solution}.
Recall that, by compactness (Theorem \ref{thm:main_cmpt}), $u\in\{a,b\}$ a.e., so that
$\dd^{\mathrm h}(u)=\sigma^{\mathrm h}\ca_B$ a.e., and
$\dd^{\mathrm h}(u_n)\to\dd^{\mathrm h}(u)$ in $L^1_{\mathrm{loc}}(\Omega\times(0,T))$.
Set $\nu \coloneqq |D\ca_{B(t)}|\otimes\mathcal L^1\restr(0,T)$, a Radon measure on
$\Omega\times(0,T)$. Note that the map $t\mapsto\int_\Omega\psi\,\dd|D\ca_{B(t)}|$ is
measurable for every $\psi\in C_c(\Omega)$, $\psi\ge0$, being the supremum of
$\int_\Omega\ca_{B(t)}\operatorname{div}g\,\dd x$ over a countable dense family of
$g\in C^1_c(\Omega;\R^d)$ with $|g|\le\psi$.

We claim that
\begin{equation}\label{eq:normal_velocity}
  \partial_t\ca_{B}=-V\,\nu \quad\text{in }\Omega\times(0,T),
  \qquad V\in L^2(\nu).
\end{equation}
Let $\varphi\in C_c^1(\Omega\times(0,T))$.
Since $u_n$ is scalar and $W$ is continuous, $\dd^{\mathrm h}\in C^1(\R)$ with
$|(\dd^{\mathrm h})'(s)|=\sqrt{\Theta^{\mathrm h}}\sqrt{2W(s)}$.
Moreover, for a.e. $x\in\Omega$, the map $t\mapsto u_n(x,t)$ is absolutely continuous,
hence bounded on the compact set $\pi_t(\operatorname{supp}\varphi)\subset(0,T)$, where
$\pi_t$ denotes the projection on the time variable. Since $\dd^{\mathrm h}$ is
Lipschitz on bounded sets, $t\mapsto\dd^{\mathrm h}(u_n(x,t))$ is absolutely continuous
there, with $\partial_t\dd^{\mathrm h}(u_n)=(\dd^{\mathrm h})'(u_n)\,\partial_tu_n$ a.e.
Integrating by parts in time for a.e. $x$ (no boundary terms appear since
$\varphi(x,\cdot)$ has compact support in $(0,T)$), and using Fubini's theorem,
which is justified by \eqref{eq:velocity-estimate} below, we get
\begin{align}
    \big|\sigma^\mathrm{h} \langle\partial_t\ca_{B},\varphi\rangle\big|
    &= \left| \int_0^T\!\!\int_\Omega \sigma^\mathrm{h}\ca_B\, \partial_t \varphi \,\dd x \, \dd t \right| \nonumber\\
     &= \left| \int_0^T\!\!\int_\Omega \dd^\mathrm{h}(u)\, \partial_t \varphi \,\dd x \, \dd t \right| \nonumber\\
    &= \lim_{n\to\infty} \left| \int_0^T\!\!\int_\Omega \dd^\mathrm{h}(u_n)\, \partial_t \varphi \, \dd x \, \dd t \right| \nonumber\\
     &= \lim_{n\to\infty} \left| \int_0^T\!\!\int_\Omega (\dd^\mathrm{h})'(u_n)\,\partial_t u_n\, \varphi \, \dd x \, \dd t \right| \nonumber \\
    &\leq \sqrt{\Theta^\mathrm{h}}\, \limsup_{n\to\infty} \int_0^T\!\!\int_\Omega \sqrt{2W(u_n)}\, | \partial_t u_n | \, |\varphi | \, \dd x \, \dd t\nonumber \\
    &\leq \limsup_{n\to\infty} \left(\int_0^T\!\!\int_\Omega \e_n\,|\partial_t u_n|^2\,\dd x\,\dd t\right)^{1/2}
          \left(\int_0^T\!\!\int_\Omega \frac{2\Theta^\mathrm{h}}{\e_n}\, W(u_n)\,|\varphi|^2\,\dd x \, \dd t \right)^{1/2}\nonumber \\
    &\leq \left(\sup_{n\in\N}\mathcal{E}_{\e_n,\delta_n}(u^0_n)\right)^{1/2}
          \left( \int_0^T \! \! \int_{\Omega} \sigma^\mathrm{h} \, |\varphi|^2 \, \dd |D \ca_{B(t)}| \, \dd t \right)^{1/2},\label{eq:velocity-estimate}
\end{align}
where in the last inequality we used \eqref{eq:EDI_phase_field} for the first factor and
Proposition \ref{prop:equipartition} for the second one, tested against
$|\varphi|^2\in C_c(\Omega\times(0,T))$.

Setting
$C_0\coloneqq\big(\sup_{n\in\N}\mathcal E_{\e_n,\delta_n}(u^0_n)/\sigma^{\mathrm h}\big)^{1/2}$,
\eqref{eq:velocity-estimate} reads
\[
|\langle\partial_t\ca_B,\varphi\rangle|\le C_0\,\|\varphi\|_{L^2(\nu)}
\qquad\text{for all }\varphi\in C^1_c(\Omega\times(0,T)).
\]
Since $C^1_c(\Omega\times(0,T))$ is dense in $L^2(\nu)$, the linear functional
$\varphi\mapsto\langle\partial_t\ca_B,\varphi\rangle$ extends uniquely to a bounded linear
functional on $L^2(\nu)$. By the Riesz representation theorem, there exists
$V\in L^2(\nu)$ such that
\begin{equation}\label{eq:normal_velocity_weak}
\int_0^T\!\!\int_\Omega\ca_B\,\partial_t\zeta\,\dd x\,\dd t
=\int_0^T\!\!\int_\Omega\zeta\,V\,\dd|D\ca_{B(t)}|\,\dd t
\qquad\text{for all }\zeta\in C^1_c(\Omega\times(0,T)),
\end{equation}
which is \eqref{eq:normal_velocity}. In particular, $\partial_t\ca_B\ll\nu$ and
\[
\int_0^T\!\!\int_\Omega V^2\,\dd|D\ca_{B(t)}|\,\dd t
\le\frac{1}{\sigma^{\mathrm h}}\,\sup_{n\in\N}\mathcal E_{\e_n,\delta_n}(u^0_n).
\]
Since $\nu$ is finite, we also have $V\in L^1(\nu)$.
This proves the claim.\\

We now show that $V$ is the normal velocity of $B$, namely (ii) of Definition \ref{def:BV_solution}.
Let $S\in(0,T)$ and $\varphi\in C^1(\overline\Omega\times[0,S])$. We claim that
\begin{align}\label{eq:normal_velocity_integrated}
\int_{B(S)}\varphi(x,S)\,\dd x-\int_{B(0)}\varphi(x,0)\,\dd x
&=\int_0^S\!\!\int_{B(t)}\partial_t\varphi(x,t)\,\dd x\,\dd t \nonumber \\
&\hspace{2cm}-\int_0^S\!\!\int_\Omega V(x,t)\,\varphi(x,t)\,\dd|D\ca_{B(t)}|(x)\,\dd t ,
\end{align}
where $B(0)=B_0$.

First, we claim that \eqref{eq:normal_velocity_weak} holds for every Lipschitz function $\zeta$ with
compact support in $\Omega\times(0,T)$. Indeed, let $\zeta_\kappa \coloneqq \zeta*\rho_\kappa$ be a
space--time mollification. For $\kappa$ small, $\zeta_\kappa\in C^\infty_c(\Omega\times(0,T))$,
$\zeta_\kappa\to\zeta$ uniformly, and $\partial_t\zeta_\kappa\to\partial_t\zeta$ a.e. with
$|\partial_t\zeta_\kappa|\leq\mathrm{Lip}(\zeta)$. Since $V\in L^1(\nu)$ and $\ca_B$
is bounded, we can pass to the limit on both sides of \eqref{eq:normal_velocity_weak}
by dominated convergence.

Now, in order to prove \eqref{eq:normal_velocity_integrated}, we argue as follows. Let $\psi_j\in C^1_c(\Omega)$ with $0\leq\psi_j\leq1$ and $\psi_j\to1$ pointwise in $\Omega$.
For $k>4/S$, set
\[
\eta_k(t) \coloneqq \min\big\{1,\ (kt-1)^+,\ (k(S-t)-1)^+\big\},
\]
so that $\mathrm{supp} \eta_k \subset[1/k,S-1/k]$, $\eta_k\to\ca_{(0,S)}$ pointwise,
and $\eta_k'=k\,\ca_{(1/k,2/k)}-k\,\ca_{(S-2/k,S-1/k)}$ a.e.
Testing \eqref{eq:normal_velocity_weak} with the Lipschitz function
$\zeta=\varphi\psi_j\eta_k$ (extended by zero outside $\Omega\times[0,S]$), and using that
$\psi_j$ does not depend on $t$, we get
\[
\int_0^T\!\!\int_\Omega\ca_B\,\psi_j\,\eta_k\,\partial_t\varphi\,\dd x\,\dd t
+\int_0^T\eta_k'(t)\int_\Omega\ca_{B(t)}\,\varphi(x,t)\,\psi_j(x)\,\dd x\,\dd t
=\int_0^T\!\!\int_\Omega V\,\varphi\,\psi_j\,\eta_k\,\dd|D\ca_{B(t)}|\,\dd t .
\]
Letting $j\to\infty$, by dominated convergence we can drop $\psi_j$.
Set $g(t) \coloneqq \int_\Omega\ca_{B(t)}\varphi(x,t)\,\dd x$, which is continuous on $[0,S]$,
since $\ca_B\in C([0,T];L^1(\Omega))$ and $\varphi$ is bounded and uniformly continuous.
Then
\[
\int_0^T\eta_k'\,g\,\dd t
=k\int_{1/k}^{2/k}g\,\dd t-k\int_{S-2/k}^{S-1/k}g\,\dd t
\ \longrightarrow\ g(0)-g(S)\qquad\text{as }k\to\infty,
\]
while the remaining terms converge by dominated convergence, using
$\nu(\Omega\times\{S\})=0$. We obtain
\[
\int_0^S\!\!\int_{B(t)}\partial_t\varphi\,\dd x\,\dd t
+\int_{B(0)}\varphi(x,0)\,\dd x-\int_{B(S)}\varphi(x,S)\,\dd x
=\int_0^S\!\!\int_\Omega V\,\varphi\,\dd|D\ca_{B(t)}|\,\dd t,
\]
which is \eqref{eq:normal_velocity_integrated}.\\


\textbf{Step 3: Motion law.}
Let $\psi\in C_c^1(\overline\Omega\times(0,T);\R^d)$ be such that $\psi\cdot \nu_{\partial\Omega}=0$
on $\partial\Omega\times(0,T)$.
We claim that
\begin{equation}\label{eq:claim-left}
  \lim_{n\to\infty} \int_0^T \int_\Om ( \varepsilon_n\nabla u_n\cdot \psi) \partial_t u_n \, \dd x \, \dd t
  = - \int_0^T \int_\Omega ( \psi \cdot \nu_{B(t)} )\sigma^\mathrm{h} V  \,\dd | D \ca_{B(t)}(x)|\,\dd t, 
\end{equation}
where $V\in L^2\big(|D\ca_{B(t)}|\otimes\mathcal L^1_{(0,T)}\big)$ is the velocity given by \eqref{eq:normal_velocity} in Step 2.
This, together with Proposition \ref{prop:dissipation}, will allow to conclude the proof.\\

In order to prove the claim, we use what is nowadays a standard strategy of \emph{freezing} the normal, introduced by Laux and Simon in \cite{LauxSimon2018}.
Let $\eta\in C_c^1(\Omega\times(0,T);\R^d)$ with $|\eta|\leq 1$, which will be chosen later.
Recall the definition of $(x,t)\mapsto \nu_n(x,t)$ in \eqref{eq:nu_n} and of $g_n$ in \eqref{eq:dh}.
We can write
\begin{align*}
  \int_0^T \int_\Omega ( \e_n\nabla u_n \cdot \psi) \partial_t u_n \,\dd x\,\dd t
  &= \int_0^T \int_\Omega \left( \sqrt{\e_n}\frac{\nabla u_n}{|\nabla u_n|} |\nabla u_n | \cdot \psi \right) \sqrt{\e_n}\partial_t u_n \,\dd x\,\dd t \\
  &= \int_0^T \int_\Omega \sqrt{\e_n} |\nabla u_n| \nu_n  \cdot \psi \sqrt{\e_n}\partial_t u_n \,\dd x\,\dd t \\
  &= \int_0^T \int_\Omega \sqrt{\e_n} |\nabla u_n| (\nu_n -\eta)\cdot \psi \sqrt{\e_n}\partial_t u_n \,\dd x\,\dd t \\
  &\quad +\int_0^T \int_\Omega \sqrt{\e_n} |\nabla u_n| \eta\cdot \psi \sqrt{\e_n}\partial_t u_n \,\dd x\,\dd t \\
  &= \int_0^T \int_\Omega \sqrt{\e_n} |\nabla u_n| (\nu_n - \eta) \cdot \psi \sqrt{\e_n}\partial_t u_n \,\dd x\,\dd t \\
  &\quad + \int_0^T \int_\Omega (\psi\cdot\eta) \left( \sqrt{\e_n}|\nabla u_n| - \frac{1}{\sqrt{\e_n}}\sqrt{2\Theta^\mathrm{h}W(u_n)} \right) \sqrt{\e_n} \partial_t u_n \,\dd x\,\dd t \\
  &\quad + \int_0^T \int_\Om (\psi\cdot\eta) \partial_t g_n \,\dd x\,\dd t
  \\[-0.5em]
  &\eqqcolon \vphantom{\bigg(}I^1_n + I_n^2 + I_n^3.
\end{align*}
We now estimate the three terms for a fixed $\eta\in C_c^1(\Omega\times(0,T);\R^d)$ with $|\eta|\leq 1$.\\

\textbf{Step 3.1.} We claim that
\[
\limsup_{n\to\infty} |I_n^1|
\leq C \left( \int_0^T\!\!\int_\Omega \big(1-\nu_{B(t)}\cdot\eta\big)\,\dd|D\ca_{B(t)}|\,\dd t \right)^{\frac{1}{2}}.
\]
This can be obtained by following the argument in \cite{FischerLauxSimon2020}.
Using H{\"o}lder's inequality, we have
\[
|I_n^1| \leq \|\psi\|_{L^\infty}\left(\int_0^T \int_\Omega
    \e_n |\nabla u_n|^2 |\nu_n - \eta|^2  \,\dd x\,\dd t \right)^{\frac{1}{2}}
    \left(\int_0^T \int_\Omega \e_n|\partial_t u_n|^2 \,\dd x\,\dd t \right)^{\frac{1}{2}}.
\]
The second factor on the right-hand side is uniformly bounded in $n\in\N$, thanks to \eqref{eq:EDI_phase_field} and \eqref{eq:ass_bound_energies}.
To bound the first factor, using the inequality
\[
\e_n |\nabla u_n|^2 \leq 2|\nabla g_n|
    + \left[
    \sqrt{\e_n}|\nabla u_n| -
    \frac{1}{\sqrt{\e_n}} \sqrt{2\Theta^\mathrm{h}W(u_n)} \right]^2,
\]
we get
\begin{align*}
\int_0^T \int_\Omega
    \e_n |\nabla u_n|^2 |\nu_n - \eta|^2  \,\dd x\,\dd t
    &\leq 2\int_0^T \int_\Omega |\nabla g_n|\,|\nu_n - \eta|^2\,\dd x\,\dd t \\
    &\quad + \int_0^T \int_\Omega \left[
    \sqrt{\e_n}|\nabla u_n| -
    \frac{1}{\sqrt{\e_n}} \sqrt{2\Theta^\mathrm{h}W(u_n)} \right]^2
    \,|\nu_n - \eta|^2 \,\dd x\,\dd t \\
    &\leq 4\int_0^T \int_\Omega |\nabla g_n|\,(1-\nu_n \cdot \eta)\,\dd x\,\dd t \\
    &\quad + 4\int_0^T \int_\Omega \left[
    \sqrt{\e_n}|\nabla u_n| -
    \frac{1}{\sqrt{\e_n}} \sqrt{2\Theta^\mathrm{h}W(u_n)} \right]^2
     \,\dd x\,\dd t,
\end{align*}
where in the last step we used $|\eta|\leq 1$ for the first integral and $|\nu_n - \eta|\leq 2$ for the second.
Now, using \eqref{eq:equipartition_L^2} and Step 1.1, we get
\[
\lim_{n\to\infty} \int_0^T \int_\Omega \left[
    \sqrt{\e_n}|\nabla u_n| -
    \frac{1}{\sqrt{\e_n}} \sqrt{2\Theta^\mathrm{h}W(u_n)} \right]^2
     \,\dd x\,\dd t = 0.
\]
For the remaining term, Young's inequality and Step 1.1 (together with Proposition \ref{prop:equipartition}) yield
\[
\limsup_{n\to\infty}\int_0^T\!\!\int_\Omega |\nabla g_n|\,\dd x\,\dd t
\leq \lim_{n\to\infty}\int_0^T \mathcal{E}^\mathrm{h}_n(u_n(\cdot,t))\,\dd t
= \sigma^\mathrm{h}\int_0^T |D\ca_{B(t)}|(\Omega)\,\dd t,
\]
while integrating by parts in space and using Step 1.3 (since $\eta\in C_c^1(\Omega\times(0,T);\R^d)$) gives
\[
\lim_{n\to\infty}\int_0^T\!\!\int_\Omega |\nabla g_n|\,(\nu_n\cdot\eta)\,\dd x\,\dd t
= -\lim_{n\to\infty}\int_0^T\!\!\int_\Omega g_n\,\mathrm{div}\,\eta\,\dd x\,\dd t
= \sigma^\mathrm{h}\int_0^T\!\!\int_\Omega (\nu_{B(t)}\cdot\eta)\,\dd|D\ca_{B(t)}|\,\dd t.
\]
Combining the two limits yields
\[
\limsup_{n\to\infty}\int_0^T \int_\Omega |\nabla g_n|\,(1-\nu_n \cdot \eta)\,\dd x\,\dd t
    \leq \sigma^{\mathrm{h}} \int_0^T \int_\Omega (1-\nu_{B(t)}\cdot \eta)\,\dd |D\ca_{B(t)}|\,\dd t,
\]
which proves the claim of Step 3.1.\\

\textbf{Step 3.2.}  We claim that
\[
\lim_{n\to\infty} I_n^2 = 0.
\]
This follows directly from H{\"o}lder's inequality together with \eqref{eq:equipartition_L^2}, \eqref{eq:EDI_phase_field}, and Step 1.1.\\

\textbf{Step 3.3.} We claim that
\[
\lim_{n\to\infty} I_n^3 = - \int_0^T \int_\Omega ( \psi \cdot \eta )\sigma^\mathrm{h} V \,\dd | \nabla \ca_{B(t)}(x)|\,\dd t.
\]
Indeed, since $\psi\cdot\eta \in C_c^1(\Omega\times(0,T))$, integrating by parts in time and applying Step 1.3 together with \eqref{eq:normal_velocity} from Step 2 gives
\begin{align*}
    \lim_{n\to\infty} I_n^3 &= -\lim_{n\to\infty}\int_0^T\!\!\int_\Omega \partial_t(\psi\cdot\eta)\,g_n\,\dd x\,\dd t \\
    &= -\sigma^\mathrm{h}\int_0^T\!\!\int_\Omega \partial_t(\psi\cdot\eta)\,\ca_{B(t)}\,\dd x\,\dd t \\
    &= -\int_0^T\!\!\int_\Omega (\psi\cdot\eta)\,\sigma^\mathrm{h} V\,\dd|D\ca_{B(t)}(x)|\,\dd t.
\end{align*}

Combining now Steps 3.1--3.3, for every $\eta\in C_c^1(\Omega\times(0,T);\R^d)$ with $|\eta|\leq 1$ we obtain
\begin{align*}
    &\limsup_{n\to\infty}\left| \int_0^T\!\!\int_\Omega (\e_n\nabla u_n\cdot\psi)\partial_t u_n\,\dd x\,\dd t
    + \int_0^T\!\!\int_\Omega (\psi\cdot\eta)\,\sigma^\mathrm{h} V\,\dd|D\ca_{B(t)}(x)|\,\dd t \right| \\
    &\qquad\qquad\qquad\qquad\leq C \left( \int_0^T\!\!\int_\Omega \big(1-\nu_{B(t)}\cdot\eta\big)\,\dd|D\ca_{B(t)}|\,\dd t \right)^{\frac{1}{2}}.
\end{align*}

Since $|D\ca_{B(\cdot)}|\otimes\mathcal{L}^1_{(0,T)}$ is a finite Radon measure on $\Omega\times(0,T)$ and $|\nu_{B(\cdot)}|=1$, by Lusin's theorem and standard mollification there exists a sequence $\{\eta_k\}_k\subset C_c^1(\Omega\times(0,T);\R^d)$ with $|\eta_k|\leq 1$ such that $\eta_k\to\nu_{B(\cdot)}$ in $L^2(|D\ca_{B(t)}|\otimes\mathcal{L}^1_{(0,T)})$; see \cite[Section 3]{LauxSimon2018}. Since
\[
1-\nu_{B(t)}\cdot\eta_k = \frac{1}{2}|\nu_{B(t)}-\eta_k|^2 + \frac{1}{2}(1-|\eta_k|^2) \to 0 \qquad\text{in } L^1(|D\ca_{B(t)}|\otimes\mathcal{L}^1_{(0,T)}),
\]
and since $\psi\in L^\infty$ and $V\in L^2(|D\ca_{B(t)}|\otimes\mathcal{L}^1_{(0,T)})$, passing to the limit as $k\to\infty$ yields \eqref{eq:claim-left}.\\

\textbf{Step 4: Conclusion.}
Let $\psi\in C^1_c(\overline\Omega\times(0,T);\R^d)$ with $\psi\cdot\nu_{\partial\Omega}=0$ on $\partial\Omega\times(0,T)$.
Since $\e_n\partial_tu_n=-\nabla\mathcal E_{\e_n,\delta_n}(u_n)$, Proposition~\ref{prop:dissipation} and \eqref{eq:claim-left} give
\[
\sigma^{\mathrm h}\int_0^T\!\!\int_\Omega(\psi\cdot\nu_{B(t)})\,V\,\dd|D\ca_{B(t)}|\,\dd t
=-\sigma^{\mathrm h}\int_0^T\!\!\int_\Omega\big[(\mathrm{Id}-\nu_{B(t)}\otimes\nu_{B(t)}):\nabla\psi\big]\dd|D\ca_{B(t)}|\,\dd t .
\]
We divide by $\sigma^{\mathrm h}>0$ and take $\psi(x,t)=\eta(t)\varphi(x)$, with $\eta\in C^1_c((0,T))$ and
$\varphi\in C^1(\overline\Omega;\R^d)$ such that $\varphi\cdot\nu_{\partial\Omega}=0$. By the arbitrariness of $\eta$, \eqref{eq:weak_MCF}
holds for a.e.\ $t\in(0,T)$. By Fubini's theorem, $V(\cdot,t)\in L^2(|D\ca_{B(t)}|)$ for a.e.\ $t$, so both sides of
\eqref{eq:weak_MCF} are continuous with respect to $\varphi$ in the $C^1$ norm. Taking a countable family of such $\varphi$
that is dense in $C^1$, we can choose the null set of times independent of $\varphi$. Together with Steps 1 and 2, this shows
that $\{B(t)\}_{t\in[0,T]}$ is a BV solution in the sense of Definition~\ref{def:BV_solution}. In particular, for a.e.\ $t$,
$\partial^*B(t)$ has the weak mean curvature $H_{\partial B(t)}=-V(\cdot,t)\,\nu_{B(t)}\in L^2(\mathcal H^{d-1}\llcorner\partial^*B(t))$,
which proves Remark~\ref{rem:curvature}.

This concludes the proof.
\end{proof}

\begin{remark}
In Step 1, we needed to use the homogenized potential, and therefore rely on the asymptotic equipartition of the energy (Proposition \ref{prop:equipartition}), because otherwise we would have to estimate $|\Theta(x/\delta_n) - \Theta^\mathrm{h}|$, which does not vanish, in general, due to the presence of the absolute value.
\end{remark}


\section{Proofs of the other results}\label{sec:other}

\subsection{Gibbs-Thomson relation}\label{sec:GT}

In this section we want to prove the Gibbs-Thomson relation.

\begin{proof}[Proof of Proposition \ref{prop:GT}]
    We divide the proof in three steps. Throughout, $C>0$ denotes a constant independent of $n$.\\

    \textbf{Step 1: A priori bounds.}
    By \eqref{eq:energy_conv_GT}, we have $\sup_n \mathcal{E}_{\e_n,\delta_n}(u_n)<\infty$, and therefore, by \ref{H3}, we have
    \begin{equation}\label{eq:GT_energy_bounds}
        \int_\Omega W(u_n)\dd x\leq C\e_n, \qquad \int_\Omega |\nabla u_n|^2\dd x\leq \frac{C}{\e_n}.
    \end{equation}
    To prove that $\{u_n\}_n$ is uniformly bounded in $L^\infty$, we compare with a modified problem. Let $R>0$ be the constant in \ref{H1}, and consider the functions
    \[
        g_+(z) \coloneqq W(z) - \frac{z}{2R} \quad \text{for } z\geq b, \qquad g_-(z) \coloneqq W(z) + \frac{z}{2R} \quad \text{for } z\leq a.
    \]
    By \ref{H1}, we have 
    $$g_\pm(z) \geq \frac{|z|}{2R} \quad \text{for } |z| \geq R, $$
    so that $g_+$ and $g_-$ are coercive, and they admit minimizers $m_+ \in [b,\infty)$ and $m_-\in(-\infty,a]$, respectively. Since 
    $$ g_+'(b) = - \frac{1}{2R} < 0, \qquad g_-'(a) = \frac{1}{2R} > 0, $$
    we have $m_+>b$ and $m_-<a$. Thus $m_\pm$ are interior minimizers, and
    \begin{equation}\label{eq:GT_slopes}
        W'(m_+) = \frac{1}{2R}, \qquad W'(m_-) = -\frac{1}{2R}.
    \end{equation}
    We define the modified potential
    \[
        \widetilde{W}(z) \coloneqq
        \begin{cases}
            \displaystyle W(m_-) - \frac{1}{2R}(z-m_-) &\quad z < m_-, \\
            \displaystyle W(z) &\quad m_- \leq z \leq m_+, \\
            \displaystyle W(m_+) + \frac{1}{2R}(z-m_+) &\quad z > m_+ .
        \end{cases}
    \]
    By \eqref{eq:GT_slopes}, $\widetilde{W}\in C^1(\R)$ and $\widetilde{W}'$ is bounded on $\R$. By the minimality of $m_\pm$, we have
    $\widetilde{W}\leq W$ on $\R$, with equality on $[m_-,m_+]$. Moreover, since $m_\pm\notin\{a,b\}$, $\widetilde{W}\geq\min\{W(m_-),W(m_+)\}>0$
    outside $[m_-,m_+]$, where $|\widetilde{W}'|=\frac{1}{2R}$. Together with \eqref{eq:sqrt} on $[m_-,m_+]$, this gives
    \begin{equation}\label{eq:GT_sqrt_tilde}
        |\widetilde{W}'(z)| \leq C \sqrt{\widetilde{W}(z)} \qquad \text{for all } z\in\R.
    \end{equation}
    Let $\widetilde{\mathcal{E}}_n$ denote the energy $\mathcal{E}_{\e_n,\delta_n}$ with $W$ replaced by $\widetilde{W}$, and denote by
    $\min\mathcal{E}_n$ and $\min\widetilde{\mathcal{E}}_n$ the minimum values of $\mathcal{E}_{\e_n,\delta_n}$ and $\widetilde{\mathcal{E}}_n$ on
    $\{v\in H^1(\Omega) : \dashint_\Omega v\dd x = m\}$. Since $\widetilde{W}$ is of class $C^1$ with bounded derivative,
    $\widetilde{\mathcal{E}}_n$ is finite and G\^{a}teaux differentiable on the whole of $H^1(\Omega)$, and, by the direct method, it admits a constrained minimizer.

    We now claim that there exists $n_0\in\N$ such that, for all $n\geq n_0$, every constrained minimizer $w$ of $\widetilde{\mathcal{E}}_n$ satisfies $m_-\leq w\leq m_+$ a.e. in $\Omega$.
    
    Let $w$ be such a minimizer. Differentiating $t\mapsto\widetilde{\mathcal{E}}_n\big(w+t(\varphi-\dashint_\Omega\varphi\dd x)\big)$ at $t=0$, we get
    \begin{equation}\label{eq:EL_tilde}
    \e_n\int_\Omega \nabla w\cdot\nabla\varphi\dd x + \int_\Omega \left[\frac{1}{\e_n} \Theta\left(\frac{x}{\delta_n} \right) \widetilde{W}' (w) + \widetilde{\lambda} \right] \varphi \dd x = 0
    \end{equation}
    for all $\varphi\in H^1(\Omega)$, where, testing with $\varphi \equiv 1$ we get 
    $$ \widetilde{\lambda} \coloneqq - \frac{1}{\e_n|\Omega|} \int_\Omega \Theta(\frac{x}{\delta_n}) \widetilde{W}'(w) \dd x. $$
    Since $\widetilde{W}\leq W$, we have
    $$ \widetilde{\mathcal{E}}_n(w) = \min\widetilde{\mathcal{E}}_n\leq \min\mathcal{E}_n = \mathcal{E}_{\e_n,\delta_n}(u_n)\leq C, $$
    and thus
    $$ \int_\Omega\widetilde{W}(w)\dd x\leq C\e_n. $$
    By \ref{H3} and \eqref{eq:GT_sqrt_tilde}, we get
    \begin{align}
        |\widetilde{\lambda}| &\leq \frac{C}{\e_n}\int_\Omega |\widetilde{W}'(w)| \dd x \nonumber \\
        &\leq \frac{C}{\e_n}\int_\Omega \sqrt{\widetilde{W}(w)} \dd x \nonumber \\
        &\leq \frac{C}{\e_n}|\Omega|^{\frac12}\left(\int_\Omega \widetilde{W}(w)\dd x\right)^{\frac12} \leq \frac{C}{\e_n^{1/2}}. \label{eq:GT_lambda_tilde}
    \end{align}
    Let now 
    $$ v \coloneqq (w-m_+)_+\in H^1(\Omega),$$
    which is admissible in \eqref{eq:EL_tilde} since the latter holds for all $\varphi\in H^1(\Omega)$. Since 
    $$ \nabla v = \nabla w\,\ca_{\{w>m_+\}}, \qquad  \widetilde{W}'(w) = \frac{1}{2R} \quad \text{on } \{v>0\},$$
    testing \eqref{eq:EL_tilde} with $v$ and multiplying by $\e_n$ we obtain
    \[
        \e_n^2\int_\Omega |\nabla v|^2\dd x + \int_\Omega \left[\frac{1}{2R}\Theta\left(\frac{x}{\delta_n}\right) + \e_n\widetilde{\lambda}\right] v\dd x = 0 .
    \]
    By \ref{H3} and \eqref{eq:GT_lambda_tilde}, we get
    $$ \frac{1}{2R}\Theta\left(\frac{x}{\delta_n}\right) + \e_n\widetilde{\lambda} \geq \frac{1}{2RC}-C\e_n^{1/2}, $$
    which is positive for $n\geq n_0$, with $n_0$ independent of $w$. Since $v\geq0$, we get $v=0$, which implies 
    $$ w \leq m_+ \quad \text{a.e. in } \Omega. $$
    Testing with $-(m_- - w)_+$ we get in the same way $w\geq m_-$, which proves the claim.

    Let $n\geq n_0$, and let $w_n$ be a constrained minimizer of $\widetilde{\mathcal{E}}_n$. By the claim, we get
    $$ m_-\leq w_n\leq m_+, $$
    which, by the definition of $\widetilde{W}$, implies
    $$ \mathcal{E}_{\e_n,\delta_n}(w_n) = \widetilde{\mathcal{E}}_n(w_n) $$
    and thus
    $$ \min\mathcal{E}_n\leq\min\widetilde{\mathcal{E}}_n.$$
    On the other hand, $\widetilde{W}\leq W$ gives
    $$ \min\widetilde{\mathcal{E}}_n\leq\min\mathcal{E}_n.$$
    Therefore
    \[
        \widetilde{\mathcal{E}}_n(u_n)\leq\mathcal{E}_{\e_n,\delta_n}(u_n) = \min\mathcal{E}_n = \min\widetilde{\mathcal{E}}_n ,
    \]
    that is, $u_n$ is also a constrained minimizer of $\widetilde{\mathcal{E}}_n$. By the claim,
    \begin{equation}\label{eq:GT_Linfty}
    \|u_n\|_{L^\infty(\Omega)} \leq R_0\coloneqq\max\{|m_-|,|m_+|\} \qquad \forall n\geq n_0 .
    \end{equation}
    Since $\widetilde{W} = W$ and $\widetilde{W}' = W'$ on $[m_-,m_+]$, \eqref{eq:EL_tilde} with $w=u_n$ is the weak form of \eqref{eq:EL_GT}, namely
    \begin{equation}\label{eq:EL_GT_weak}
    \e_n\int_\Omega \nabla u_n\cdot\nabla\varphi\dd x + \int_\Omega \left[\frac{1}{\e_n}\Theta\left(\frac{x}{\delta_n}\right)W'(u_n)+\lambda_n\right]\varphi\dd x = 0
    \end{equation}
    for all $\varphi\in H^1(\Omega)$, where 
    $$ \lambda_n = - \frac{1}{\e_n|\Omega|} \int_\Omega \Theta \left( \frac{x}{\delta_n} \right) W'(u_n) \dd x, $$
    is obtained testing with $\varphi\equiv1$. In particular, \eqref{eq:GT_lambda_tilde} gives
    \begin{equation}\label{eq:GT_lambda_bound}
        |\lambda_n| \leq \frac{C}{\e_n^{1/2}}.
    \end{equation}

    By \eqref{eq:EL_GT}, $u_n$ is a weak solution of the Neumann problem
    $$ -\Delta u_n = - \frac{1}{\e_n^2}\Theta \left( \frac{x}{\delta_n} \right) W'(u_n) - \frac{\lambda_n}{\e_n}. $$
    Using Lemma \ref{lem:neumann_regularity}, together with \eqref{eq:GT_sqrt_tilde}, \eqref{eq:GT_energy_bounds} and \eqref{eq:GT_lambda_bound} we also get
    \begin{equation}\label{eq:GT_H2}
    \|u_n\|_{H^2(\Omega)} \leq C \left( \frac{1}{\e_n^2} \Big( \int_\Omega W(u_n) \dd x \Big)^{\frac12} + \frac{|\lambda_n|}{\e_n} + 1\right) \leq \frac{C}{\e_n^{3/2}},
    \end{equation}
    which is the static counterpart of \eqref{eq:quant_H^2_evol}.\\

    \textbf{Step 2: The limit of the inner variation.}
    Let $\psi\in C^\infty_c(\Omega;\R^d)$. Testing \eqref{eq:EL_GT} with $\nabla u_n\cdot\psi$, which is admissible since $u_n\in H^2(\Omega)$, we find
    \begin{equation}\label{eq:GT_inner}
    \lambda_n \int_\Om \nabla u_n \cdot \psi \, \dd x = - \int_\Om \left[ \frac{1}{\e_n} \Theta \left( \frac{x}{\delta_n} \right) W'(u_n) ( \nabla u_n \cdot \psi) + \e_n \nabla u_n \cdot \nabla ( \nabla u_n \cdot \psi) \right] \, \dd x.
    \end{equation}
    For the left-hand side we integrate by parts, and using the convergence of $u_n$ to $u^0$ we get
    \[
    \lim_{n \to \infty} \int_\Om \nabla u_n \cdot \psi \, \dd x = - \int_\Om u^0 \mathrm{div} \psi \, \dd x
    = (b-a)\int_\Om \nu_B \cdot \psi \, \dd | D \ca_B |.
    \]
    For the right-hand side, we follow the proof of Proposition \ref{prop:dissipation}, without the time integral and with $u_n$ in place of $u_n(\cdot,t)$. The identities of Steps 1 and 2 there only use integrations by parts, and the estimates of $A_n$, $B_{n,1}$ and $B_{n,2}$ only use \eqref{eq:GT_energy_bounds}, \eqref{eq:GT_Linfty} and \eqref{eq:GT_H2}, so that
    $$ |A_n|\leq C\frac{\delta_n^2}{\e_n^2}, \qquad |B_{n,1}|+|B_{n,2}|\leq C\frac{\delta_n^2}{\e_n^3}, $$
    exactly as before. Note that since $\psi$ has compact support, no boundary terms appear. The only difference is that the Euler--Lagrange equation \eqref{eq:EL_GT} replaces the parabolic equation in the computation of $\Delta(W(u_n))$, namely
    \[
    \Delta (W(u_n)) = W''(u_n)|\nabla u_n|^2 + \frac{1}{\e_n^2}\Theta\left(\frac{x}{\delta_n}\right)|W'(u_n)|^2 + \frac{\lambda_n}{\e_n}W'(u_n),
    \]
    so that the term $B_{n,3}$ is replaced by
    \[
    B_{n,3}^\lambda \coloneqq -\frac{\delta_n^2}{\e_n}\frac{\lambda_n}{\e_n}\int_\Omega W'(u_n)\,(\nabla f_n\cdot\psi)\dd x
    = \frac{\delta_n^2\lambda_n}{\e_n^2}\int_\Omega f_n\,\mathrm{div}\big(W'(u_n)\psi\big)\dd x .
    \]
    Using \eqref{eq:estimates_f_delta}, \eqref{eq:GT_lambda_bound}, \eqref{eq:GT_energy_bounds}, we get
    \begin{align*}
        |B_{n,3}^\lambda| &\leq C \frac{\delta_n^2 |\lambda_n|}{\varepsilon_n^2} \int_\Omega \big( | W''(u_n)| \, | \nabla u_n| \, | \psi| + | W'(u_n) | \, |\nabla \psi| \big) \dd x \\
        &\leq C \frac{\delta_n^2|\lambda_n|}{\e_n^2} \int_\Omega \big( |\nabla u_n| + |W'(u_n)| \big) \dd x \\
        &\leq C\frac{\delta_n^2}{\e_n^{5/2}}\left(\frac{1}{\e_n^{1/2}}+\e_n^{1/2}\right)\leq C\frac{\delta_n^2}{\e_n^3},
    \end{align*}
    which vanishes in the limit since $\delta_n\ll\e_n^{3/2}$. Finally, by \eqref{eq:energy_conv_GT} and \eqref{eq:GT_Linfty}, Proposition \ref{prop:equipartition} applies to $\{u_n\}_n$, and Step 3 of the proof of Proposition \ref{prop:dissipation} (for a single time) gives
    \begin{align*}
        &- \lim_{n \to \infty} \int_\Om \left[ \frac{1}{\e_n} \Theta \left( \frac{x}{\delta_n} \right) W'(u_n) ( \nabla u_n \cdot \psi) + \e_n \nabla u_n \cdot \nabla ( \nabla u_n \cdot \psi) \right] \, \dd x \\
        &\qquad \qquad \qquad \qquad \qquad \qquad= \int_\Om \sigma^\mathrm{h} [(\mathrm{Id} - \nu_B \otimes \nu_B) : \nabla \psi ] \, \dd | D \ca_B |\\
        &\qquad \qquad \qquad \qquad \qquad \qquad= - \int_\Om \sigma^\mathrm{h} \mathrm{H}_B \nu_B \cdot \psi \, \dd | D \ca_B |.
    \end{align*}
    
    \textbf{Step 3: Conclusion.}
    Since $m \in (a,b)$, we have $0 < |B| < |\Omega|$, and, $\Omega$ being connected, $|D\ca_B|(\Omega)>0$. Hence there exists $\psi\in C^\infty_c(\Omega;\R^d)$ such that
    $$ \int_\Om \nu_B \cdot \psi \, \dd | D \ca_B | \neq 0. $$
    For such $\psi$, the denominator below is different from zero for $n$ large, and we can write
    $$ \lambda_n = - \frac{\displaystyle\int_\Om \left[ \frac{1}{\e_n} \Theta \left( \frac{x}{\delta_n} \right) W'(u_n) ( \nabla u_n \cdot \psi) + \e_n \nabla u_n \cdot \nabla ( \nabla u_n \cdot \psi) \right] \, \dd x}{\displaystyle\int_\Om \nabla u_n \cdot \psi \, \dd x}. $$
    Since both the numerator and the denominator have a finite limit, and the limit of the denominator is not $0$, we get that $\lambda_n$ converges to some $\lambda_0 \in \R$, which does not depend on $\psi$. Passing now to the limit in \eqref{eq:GT_inner} for an arbitrary $\psi\in C^\infty_c(\Omega;\R^d)$, we obtain
    $$ (b-a)\lambda_0\int_\Om \nu_B \cdot \psi \, \dd | D \ca_B | = - \int_\Om \sigma^\mathrm{h} \mathrm{H}_B \nu_B \cdot \psi \, \dd | D \ca_B |
    \qquad\text{for all } \psi\in C^\infty_c(\Omega;\R^d). $$
    Since $|\nu_B| = 1$ on $\partial^* B$, this implies $(b-a)\lambda_0 = -\sigma^\mathrm{h} \mathrm{H}_B$ on $\partial B\cap\Omega$, that is,
    $$ \lambda_0 = -\frac{\sigma^\mathrm{h}}{b-a} \mathrm{H}_B, $$
    and we conclude.
\end{proof}


\subsection{The limit as $\delta\to0$}\label{sec:proof_first_delta}

We now prove that the phase-field equation \eqref{eq:GF_phase_field_strong} converges in a suitable sense to \eqref{eq:GF_homog_strong}.

\begin{proof}[Proof of Proposition~\ref{prop:first_delta}]
We split the proof in several steps.\\

\textbf{Step 1: Uniform bounds.}
Since $\Theta\leq C_\Theta$ by \ref{H3}, we have
\[
\sup_{n\in\N}\mathcal E_{\e,\delta_n}(u^0)
\leq \int_\Omega\left[\frac{C_\Theta}{\e}W(u^0)+\frac{\e}{2}|\nabla u^0|^2\right]\dd x<\infty.
\]
Therefore, Theorem~\ref{thm:existence_phase_field} yields the existence of a constant $K>0$, independent of $n$, such that
\begin{equation}\label{eq:delta_bound_Linfty}
\sup_{n\in\N}\|u_n\|_{L^\infty(\Omega\times(0,T))}\leq K,
\end{equation}
and, by the energy dissipation balance \eqref{eq:EDI_phase_field} and the parabolic estimate \eqref{eq:quant_H^2_evol}, we have
\begin{equation}\label{eq:delta_bound_H2}
\sup_{n\in\N}\left(
\|u_n\|_{L^2(0,T;H^2(\Omega))}
+\|\partial_tu_n\|_{L^2(0,T;L^2(\Omega))}
+\|u_n\|_{L^\infty(0,T;H^1(\Omega))}
\right)<\infty .
\end{equation}
\smallskip

\textbf{Step 2: Compactness.}
By \eqref{eq:delta_bound_H2}, up to a subsequence (not relabeled), there exists
$u\in L^2(0,T;H^2(\Omega))\cap H^1(0,T;L^2(\Omega))$ such that
\[
u_n\wto u \quad\text{weakly in } L^2(0,T;H^2(\Omega)),
\qquad
\partial_tu_n\wto\partial_tu \quad\text{weakly in } L^2(0,T;L^2(\Omega)).
\]
Moreover, since $H^2(\Omega)$ is compactly embedded in $H^1(\Omega)$, and $H^1(\Omega)$ in $L^2(\Omega)$,
the Aubin--Lions--Simon lemma (see \cite{Simon1987}) gives
\[
u_n\to u \quad\text{strongly in } L^2(0,T;H^1(\Omega))\cap C([0,T];L^2(\Omega)),
\]
and, up to a further subsequence, $u_n\to u$ pointwise a.e.\ in $\Omega\times(0,T)$.
In particular, \eqref{eq:delta_bound_Linfty} gives $|u|\leq K$ a.e., and, since $u_n(\cdot,0)=u^0$ for all $n\in\N$,
the convergence in $C([0,T];L^2(\Omega))$ yields $u(\cdot,0)=u^0$.\\

\textbf{Step 3: The limiting equation.}
Fix $\varphi\in C^1_c(\overline\Omega\times[0,T))$. For each $n\in\N$, it holds that
\begin{equation}\label{eq:delta_weak_n}
\int_0^T\!\!\int_\Omega\left[\partial_tu_n\,\varphi+\nabla u_n\cdot\nabla\varphi
+\frac{1}{\e^2}\,\Theta\!\left(\frac{x}{\delta_n}\right)W'(u_n)\,\varphi\right]\dd x\,\dd t=0.
\end{equation}
By Step~2, we have that
\[
\lim_{n\to\infty}\int_\Omega\left[\partial_tu_n\,\varphi+\nabla u_n\cdot\nabla\varphi
\right]\dd x\,\dd t
=\int_0^T\!\int_\Omega\left[\partial_tu\,\varphi+\nabla u\cdot\nabla\varphi\right]\dd x\,\dd t.
\]
For the last term of \eqref{eq:delta_weak_n}, we write
\begin{align*}
&\int_0^T\!\!\int_\Omega\Theta\!\left(\frac{x}{\delta_n}\right)W'(u_n)\,\varphi\,\dd x\,\dd t
-\int_0^T\!\!\int_\Omega\Theta^{\mathrm h}\,W'(u)\,\varphi\,\dd x\,\dd t\\
&\hspace{1cm}=\int_0^T\!\!\int_\Omega\Theta\!\left(\frac{x}{\delta_n}\right)\big[W'(u_n)-W'(u)\big]\varphi\,\dd x\,\dd t
+\int_\Omega\left[\Theta\!\left(\frac{x}{\delta_n}\right)-\Theta^{\mathrm h}\right]g(x)\,\dd x
\eqqcolon I_n+II_n,
\end{align*}
where we set
\[
g(x)\coloneqq\int_0^TW'(u(x,t))\,\varphi(x,t)\,\dd t .
\]
Since $W'$ is continuous and $|u_n|,|u|\leq K$, we have
$|W'(u_n)-W'(u)|\leq2\max_{[-K,K]}|W'|$, and $W'(u_n)\to W'(u)$ a.e.\ in $\Omega\times(0,T)$.
Hence, by the dominated convergence theorem,
\[
|I_n|\leq C_\Theta\|\varphi\|_{L^\infty}\int_0^T\!\!\int_\Omega|W'(u_n)-W'(u)|\,\dd x\,\dd t\to0 .
\]
Moreover, $g\in L^\infty(\Omega)\subset L^1(\Omega)$, and, since $\Theta$ is $Y$-periodic,
$\Theta(\cdot/\delta_n)\overset{*}{\rightharpoonup}\Theta^{\mathrm h}$ weakly-$*$ in $L^\infty(\Omega)$
(see, e.g., \cite[Theorem 2.6]{CioranescuDonato}). Therefore, $II_n\to0$.
Passing to the limit in \eqref{eq:delta_weak_n}, we obtain
\[
\int_0^T\!\!\int_\Omega\left[\partial_tu\,\varphi+\nabla u\cdot\nabla\varphi
+\frac{1}{\e^2}\,\Theta^{\mathrm h}\,W'(u)\,\varphi\right]\dd x\,\dd t=0,
\]
for all $\varphi\in C^1_c(\overline\Omega\times[0,T))$.
Together with $u(\cdot,0)=u^0$ and the regularity of $u$ obtained in Step~2, this shows that $u$ is a weak solution
to \eqref{eq:GF_homog_strong}, in the sense of Definition~\ref{def:GF_homog}.\\

\textbf{Step 4: Convergence of the whole sequence.}
By the uniqueness part of Theorem~\ref{thm:existence_phase_field}, applied with the constant coefficient $\Theta^{\mathrm h}$,
\eqref{eq:GF_homog_strong} admits a unique weak solution with values in $[-K,K]$.
Hence the limit $u$ does not depend on the subsequence. Since every subsequence of $\{u_n\}_n$ admits a further subsequence
converging to $u$, the whole sequence converges to $u$, weakly in $L^2(0,T;H^2(\Omega))$ and strongly in
$L^2(0,T;H^1(\Omega))\cap C([0,T];L^2(\Omega))$.
This concludes the proof.
\end{proof}


\section{Numerics}\label{sec:numerics}

For the numerics we decided to go with 
$$ \Omega = [0,1]^2, \qquad W(u) = (1-u^2)^2 \qquad  \Theta(y_1,y_2) = \sin(2\pi y_1)\sin(2\pi y_2) + 2. $$
The oscillations satisfy $1 \le \Theta \le 3$ pointwise, and $\Theta^\mathrm{h} = 2$.

We want to explore the regimes at fixed $\varepsilon$, varying $\delta$. To this end, chose $\varepsilon = 0.2$ fixed, and we changed the value of $\delta$ to reflect the cases of $\delta = \varepsilon^2, \varepsilon^{1.5}, \varepsilon^1$.

For time discretization we used a Shen-Yang stabilised semi-implicit scheme \cite{Shen2010}, an unconditionally stable method which works by splitting the potential as follows:
$$ W(u) = \left[ (1-u^2)^2 + 2u^2 \right] + \left[ - 2u^2 \right]\!, $$
which is the sum of a convex and a concave function. The ingenuity of this method stands in treating the convex part implicitly and the concave part explicitly. By treating the time derivative with a forward-in-time approximation and the laplacian term also implicitly, we get unconditional energy stability. We chose $T = 0.1$ and $\Delta t = 5 \times 10^{-4}$, giving $n = 200$ time-steps, and snapshots of the evolution were taken at times $t = 0, T/4, T/2, 3T/4, T$, with on the left the heterogeneous evolution, in the center the homogeneous evolution, and on the right the pointwise difference between the two. Moreover, we also showed a finer plot of the $L^1$ difference between the two evolutions over time, logged every $5$ time-steps (hence $41$ data points).

For space discretization we used P1 (continuous piecewise linear) finite elements, with the domain partitioned into a uniform triangular mesh with $N \times N$ squares, each cut along the diagonal. We chose $N = 500$, giving a mesh size of $h = 1/N = 0.002$ and $(N+1)^2 = 251001$ degrees of freedom. This choice of $N$ is such that all three parameter cases are fully resolved.

While these simulations have the benefit of showing instances of interface pinning, a further analysis would need to account also for a changing $\varepsilon$ value, and consequently, an even smaller value of $\delta$. 

To be completely rigorous, one would also need to start from  a general initial condition, i.e. one that does not already have a diffuse interface. In the homogeneous case, the direct passage to diffuse interfaces is guaranteed by \cite{Chen1992}, where it is proved that for the rescaled gradient flow, diffuse interfaces are created in $O(\varepsilon^2 | \log \varepsilon |)$ time, and therefore negligible. To the best of our knowledge, such a result is not yet available for the heterogeneous case, and a rigorous study, as well as a numerical one, would be needed. 

\subsection{Different initial condition}

\begin{figure}[htbp]
    \centering
    \begin{subfigure}[b]{0.32\textwidth}
        \centering
        \includegraphics[trim={0.6cm 0.55cm 25.3cm 1.58cm},clip,width=\linewidth]{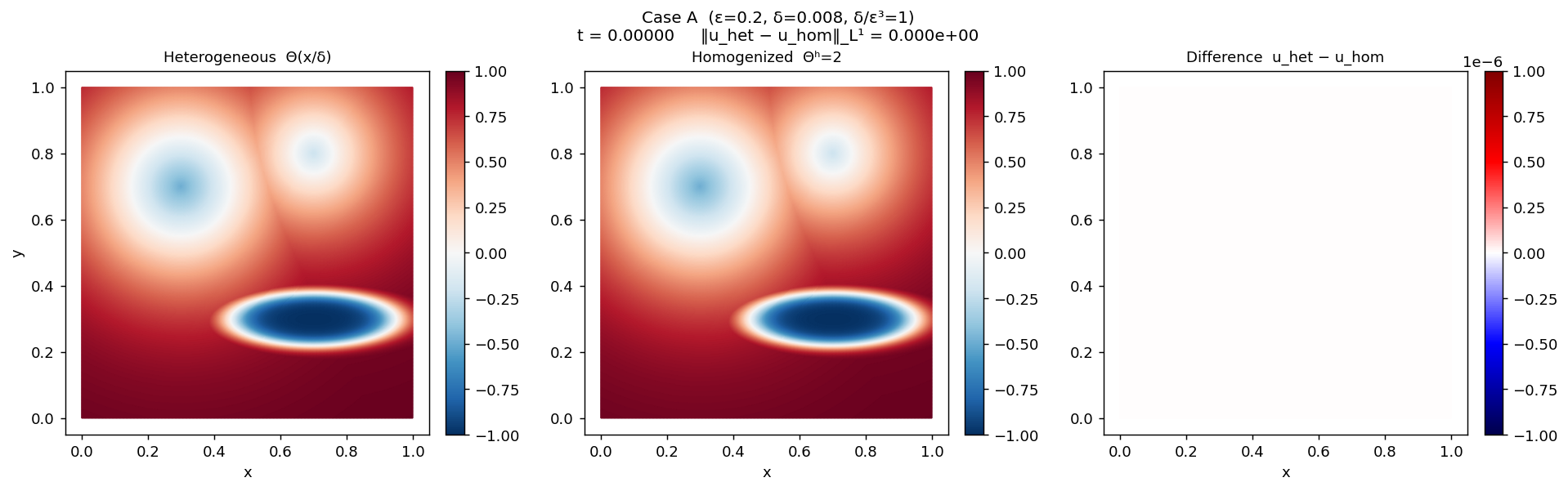}
        \caption{Shapes}
        \label{fig:shapes_IC}
    \end{subfigure}
    \hfill
    \begin{subfigure}[b]{0.32\textwidth}
        \centering
        \includegraphics[trim={0.6cm 0.55cm 25.3cm 1.58cm},clip,width=\linewidth]{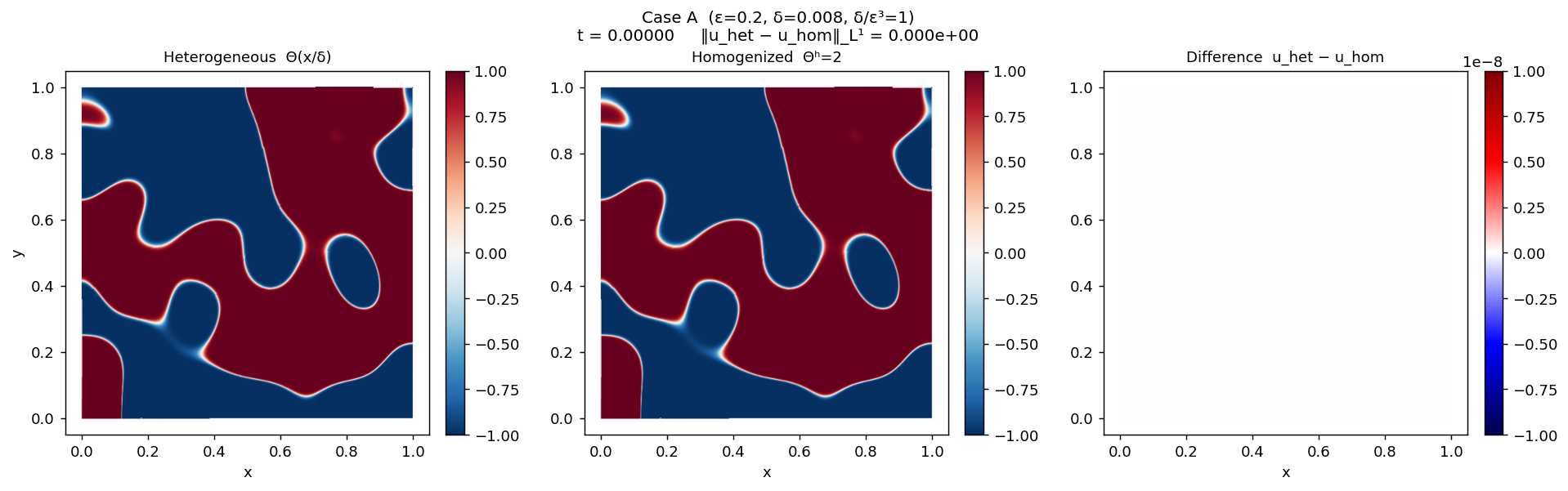}
        \caption{Random}
        \label{fig:random_IC}
    \end{subfigure}
    \hfill
    \begin{subfigure}[b]{0.32\textwidth}
        \centering
        \includegraphics[trim={0.6cm 0.55cm 25.3cm 1.58cm},clip,width=\linewidth]{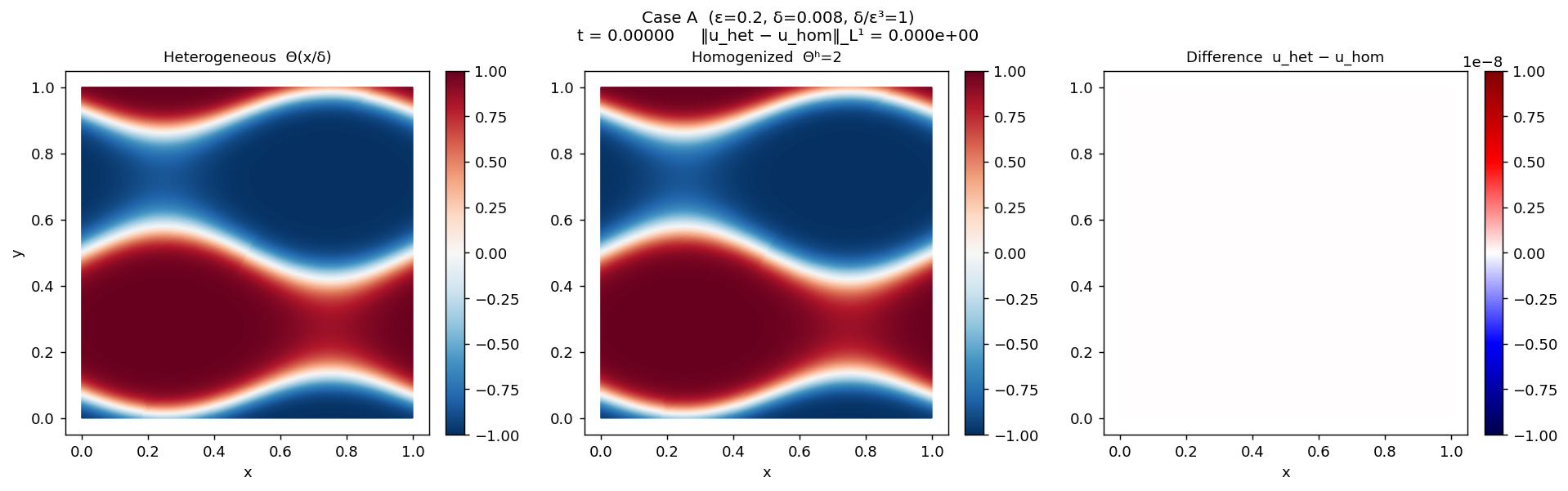}
        \caption{Sinusoidal}
        \label{fig:sinusoidal_IC}
    \end{subfigure}
    \caption{The three different initial conditions.}
    \label{fig:three_ICs}
\end{figure}

We used three different initial conditions (see Figure \ref{fig:three_ICs}), all starting with a diffuse interface of size $\approx \varepsilon$. The \textbf{Shapes} initial condition in Figure \ref{fig:shapes_IC} is composed of ellipses, shapes that we know have to vanish in finite time under a mean curvature flow, so we considered this a benchmark to check if the simulation made sense. The \textbf{Random} initial condition in Figure \ref{fig:random_IC} is a wilder, spinodal-like structure, where we hoped to see some more evident differences. The \textbf{Sinusoidal} initial condition in Figure \ref{fig:sinusoidal_IC} instead contains an interface pinned at opposite sides of the square domain, therefore it cannot vanish under mean curvature flow.

In order to avoid having to show too many plots, for each initial condition we show the most revealing snapshot of the pointwise difference, together with the plot of the $L^1$ difference.

\begin{figure}[htbp]
    \centering
    \begin{subfigure}[b]{0.331\textwidth}
        \centering
        \includegraphics[trim={0.7cm 0.6cm 0.1cm 0.7cm},clip,width=\linewidth]{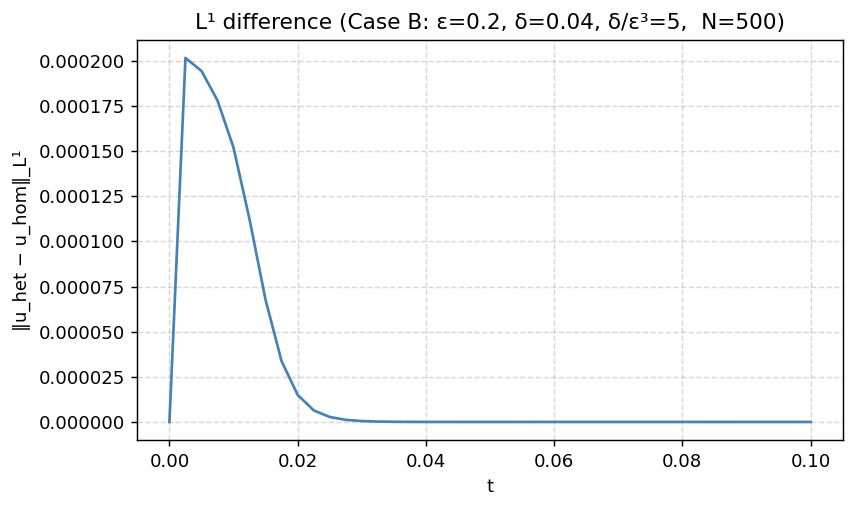}
        \caption{$\delta = \varepsilon^2$}
        \label{fig:L1_shapes_caseA}
    \end{subfigure}
    \hfill
    \begin{subfigure}[b]{0.324\textwidth}
        \centering
        \includegraphics[trim={0.7cm 0.6cm 0.1cm 0.7cm},clip,width=\linewidth]{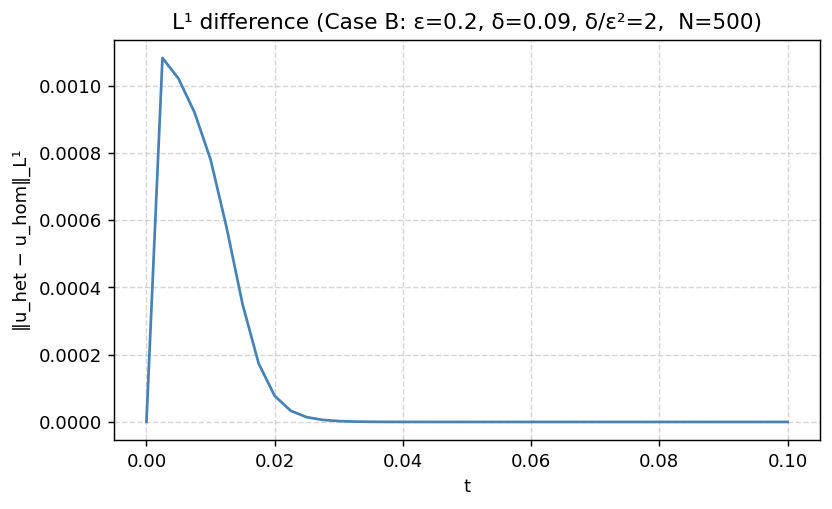}
        \caption{$\delta = \varepsilon^{1.5}$}
        \label{fig:L1_shapes_caseB}
    \end{subfigure}
    \hfill
    \begin{subfigure}[b]{0.321\textwidth}
        \centering
        \includegraphics[trim={0.7cm 0.6cm 0.1cm 0.7cm},clip,width=\linewidth]{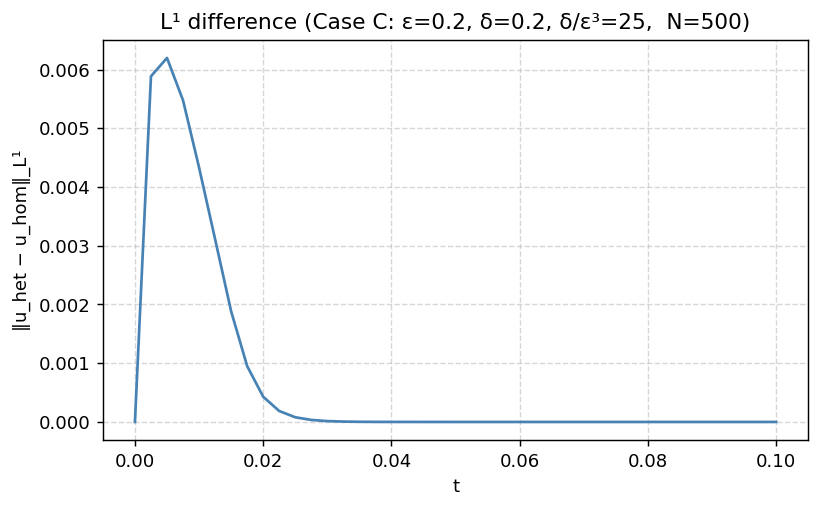}
        \caption{$\delta = \varepsilon^1$}
        \label{fig:L1_shapes_caseC}
    \end{subfigure}
    \caption{$L^1$ difference over time between evolutions with \textbf{Shapes} IC.}
    \label{fig:shapes_L1_difference}
\end{figure}

The \textbf{Shapes} initial condition was chosen because, being composed of compact sets not intersecting the boundary, it has to vanish in finite time. From the simulations, this is exactly what happens, and in Figure \ref{fig:shapes_L1_difference} the peak of the $L^1$ difference happens at around $t = 0.0025$ for $\delta=\varepsilon^2, \varepsilon^{1.5}$ and around $t = 0.005$ for $\delta = \varepsilon^1$; in all case, it vanishes at around $t = 0.03$. 

These plots reveal an interesting fact: the difference plateaus at zero irrespective of the regime, but the smaller the exponent of $\varepsilon$, the bigger the difference at the peak.

Due to this, we decided to only show the pointwise difference snapshot at $t = T/4 = 0.025$, between the peak and the vanishing, where some behavior is still visible in the pointwise difference.

\begin{figure}[htbp]
    \centering
    \begin{subfigure}[b]{0.315\textwidth}
        \centering
        \includegraphics[trim={25.2cm 0.55cm 0.2cm 1.65cm},clip,width=\textwidth]{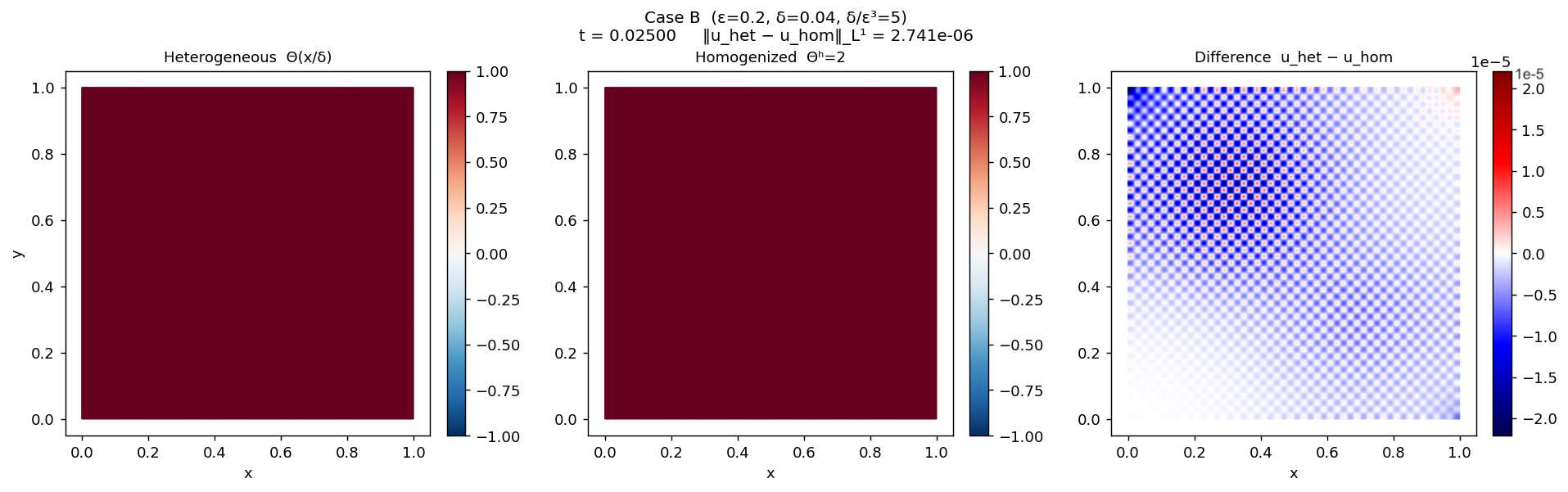}
        \caption{$\delta = \varepsilon^2$}
        \label{fig:shapes_caseA_t0.025}
    \end{subfigure}
    \hfill
    \begin{subfigure}[b]{0.33\textwidth}
        \centering
        \includegraphics[trim={25cm 0.55cm 0.2cm 1.6cm},clip,width=\textwidth]{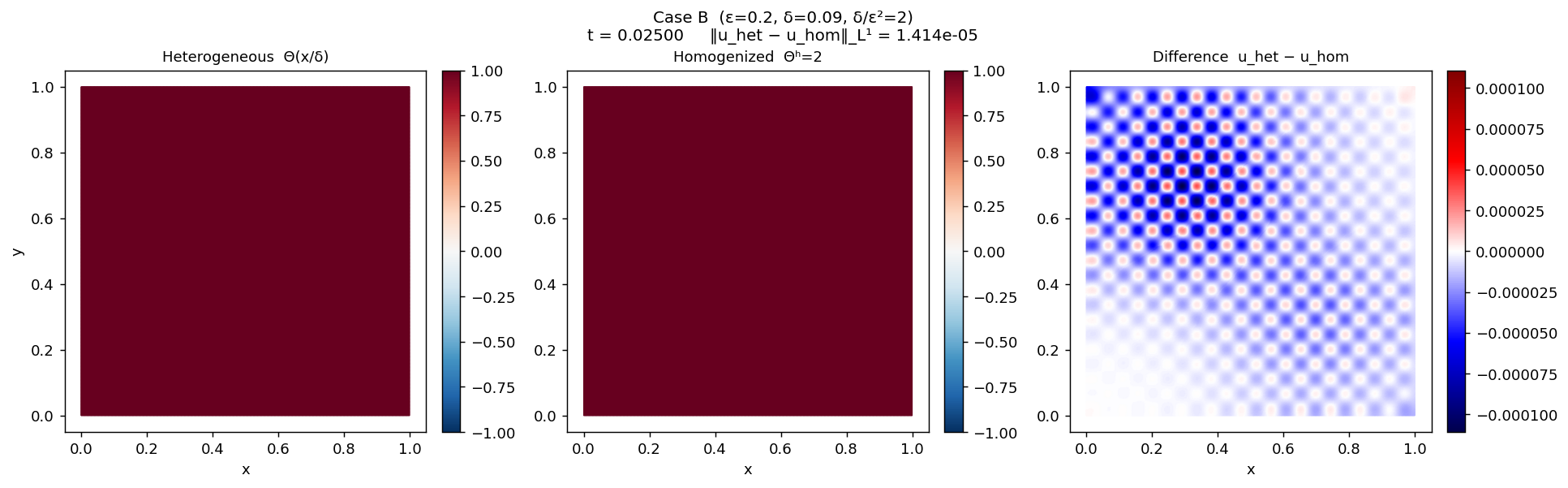}
        \caption{$\delta = \varepsilon^{1.5}$}
        \label{fig:shapes_caseB_t0.025}
    \end{subfigure}
    \hfill
    \begin{subfigure}[b]{0.32\textwidth}
        \centering
        \includegraphics[trim={25.2cm 0.55cm 0.2cm 1.6cm},clip,width=\textwidth]{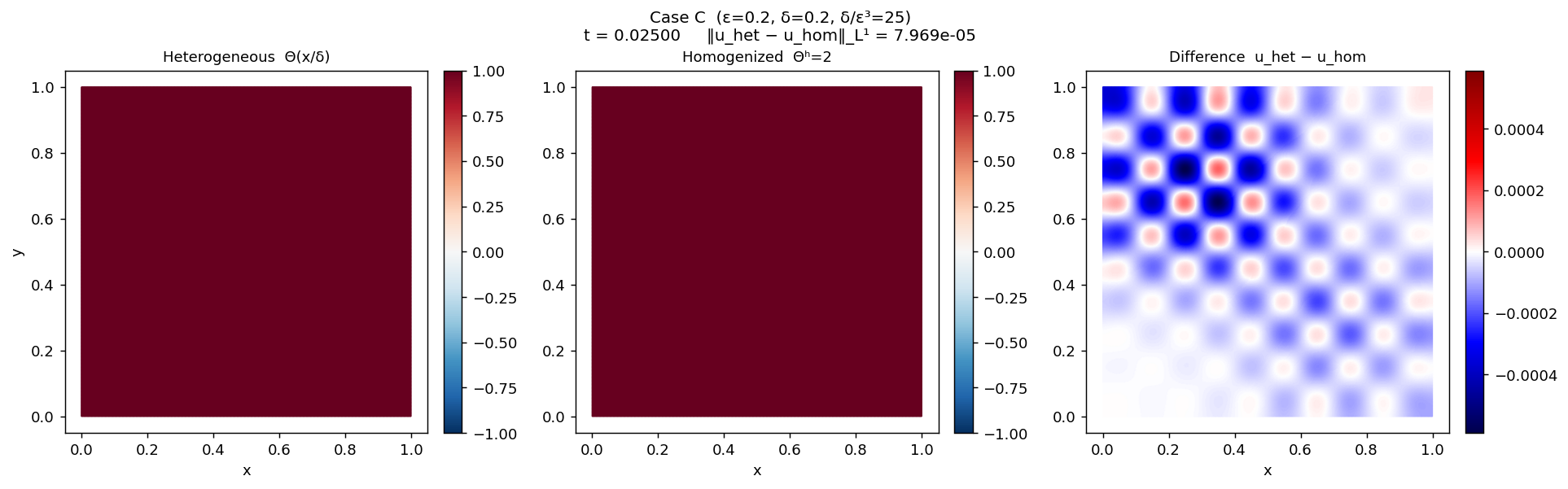}
        \caption{$\delta = \varepsilon^1$}
        \label{fig:shapes_caseC_t0.025}
    \end{subfigure}
    \caption{Difference between evolutions at $t = T/4$ with \textbf{Shapes} IC.}
    \label{fig:shapes_difference_t0.025}
\end{figure}

As we can see from Figure \ref{fig:shapes_difference_t0.025}, the difference is concentrated around the periodicities, as it should be.

We can also compute this table of $L^1$ difference values, to further emphasize the different behaviors.\\

\begin{center}
\renewcommand{\arraystretch}{1.3}
\begin{tabular}{c | c | c | c }
    Regime & Peak time & Peak error & $T/4$ error \\
    \hline
    $\delta = \varepsilon^2$ & $0.0025$ & $2.0 \times 10^{-4}$ & $3.3 \times 10^{-6}$ \\
    $\delta = \varepsilon^{1.5}$ & $0.0025$ & $1.1 \times 10^{-3}$ & $1.8 \times 10^{-5}$ \\
    $\delta = \varepsilon^1$ & $0.0050$ & $6.2 \times 10^{-3}$ & $1.0 \times 10^{-4}$
\end{tabular}
\end{center}

\vspace{0.5cm} From this, it is clear that the error grows as the exponent gets smaller. 

\begin{figure}[htbp]
    \centering
    \begin{subfigure}[b]{0.321\textwidth}
        \centering
        \includegraphics[trim={0.7cm 0.6cm 0.1cm 0.65cm},clip,width=\linewidth]{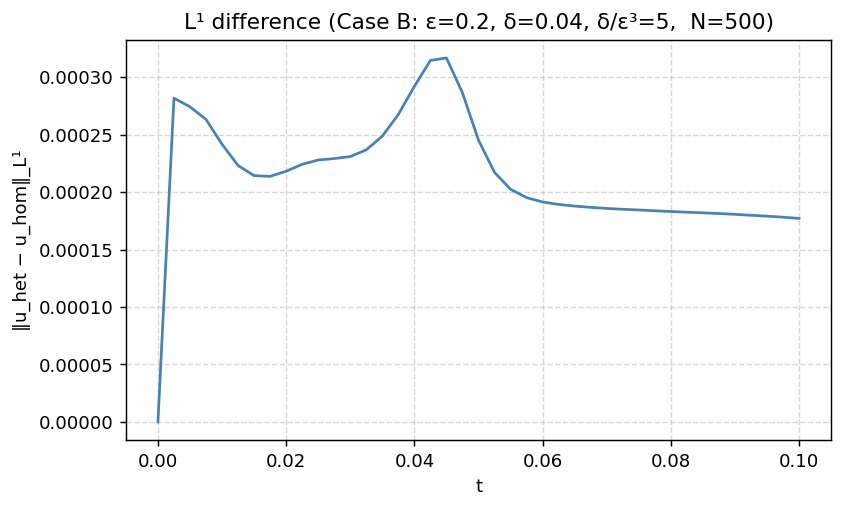}
        \caption{$\delta = \varepsilon^2$}
        \label{fig:L1_random_caseA}
    \end{subfigure}
    \hfill
    \begin{subfigure}[b]{0.322\textwidth}
        \centering
        \includegraphics[trim={0.7cm 0.6cm 0.1cm 0.65cm},clip,width=\linewidth]{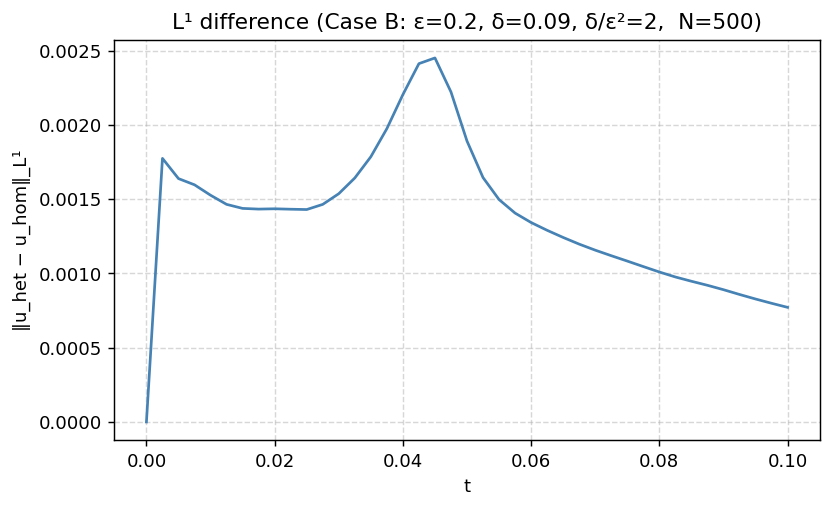}
        \caption{$\delta = \varepsilon^{1.5}$}
        \label{fig:L1_random_caseB}
    \end{subfigure}
    \hfill
    \begin{subfigure}[b]{0.32\textwidth}
        \centering
        \includegraphics[trim={0.7cm 0.6cm 0.1cm 0.65cm},clip,width=\linewidth]{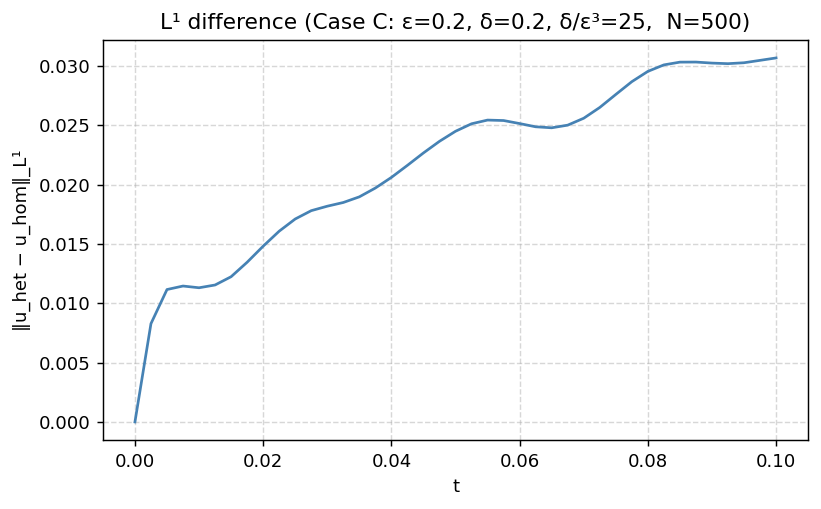}
        \caption{$\delta = \varepsilon^1$}
        \label{fig:L1_random_caseC}
    \end{subfigure}
    \caption{$L^1$ difference over time between evolutions with \textbf{Random} IC.}
    \label{fig:random_L1_difference}
\end{figure}

The \textbf{Random} initial condition was chosen because it represents an instance of coarsening, where fine details get smoothed out by the evolution. From Figure \ref{fig:random_L1_difference}, at least for the cases $\delta = \varepsilon^2$ and $\delta = \varepsilon^{1.5}$, we can see that there is a peak at $t = 0.0045$ and then a somewhat linear behavior at $t = T$, which could confirm the critical regime being $\varepsilon^{3/2}$. 

For this reason, we decided to show the pointwise difference snapshot at $t = 3T/4$, between peak and plateau.

\begin{figure}[htbp]
    \centering
    \begin{subfigure}[b]{0.32\textwidth}
        \centering
        \includegraphics[trim={25cm 0.55cm 0.2cm 1.6cm},clip,width=\textwidth]{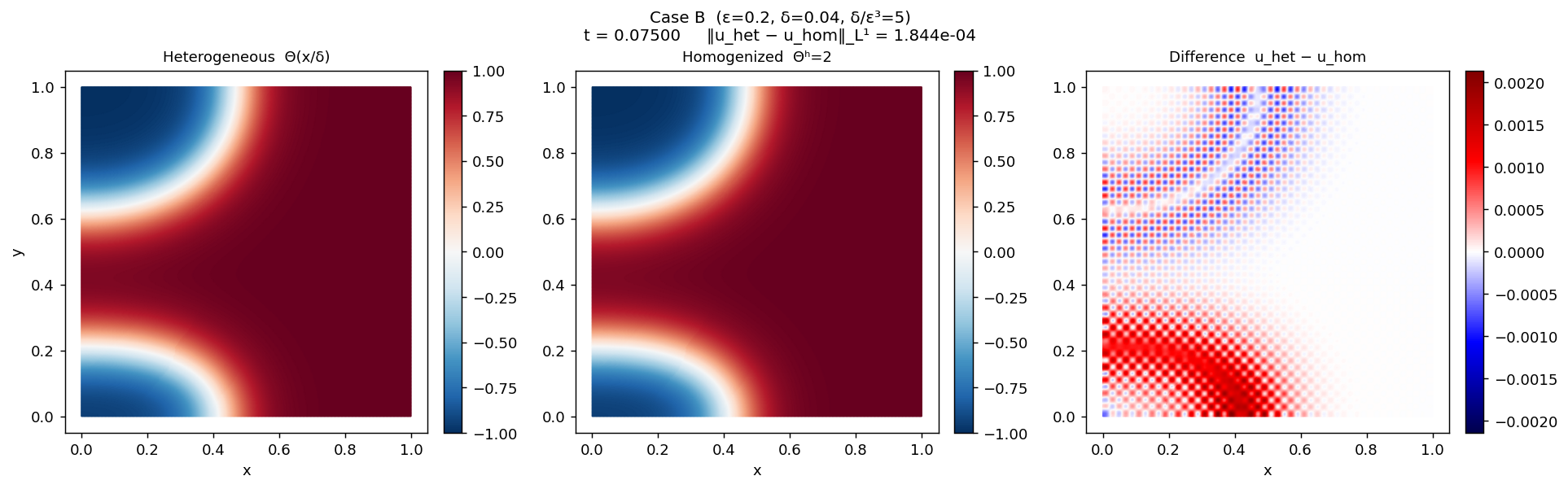}
        \caption{$\delta = \varepsilon^2$}
        \label{fig:random_caseA_t0.075}
    \end{subfigure}
    \hfill
    \begin{subfigure}[b]{0.32\textwidth}
        \centering
        \includegraphics[trim={25cm 0.55cm 0.2cm 1.6cm},clip,width=\textwidth]{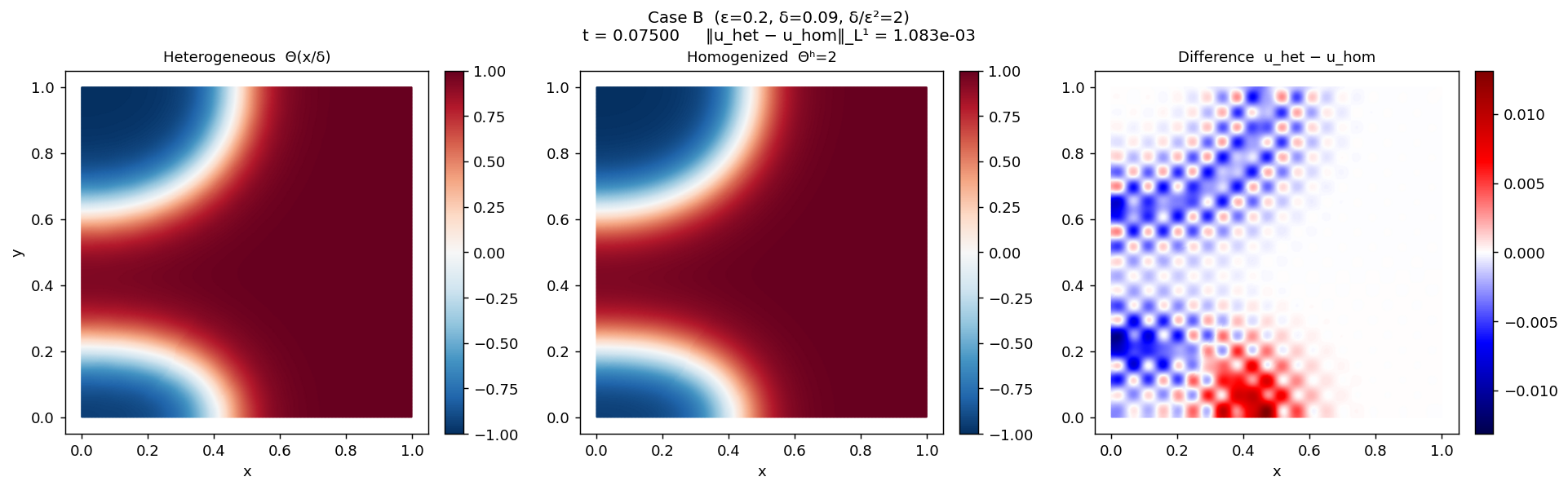}
        \caption{$\delta = \varepsilon^{1.5}$}
        \label{fig:random_caseB_t0.075}
    \end{subfigure}
    \hfill
    \begin{subfigure}[b]{0.32\textwidth}
        \centering
        \includegraphics[trim={25cm 0.55cm 0.2cm 1.6cm},clip,width=\textwidth]{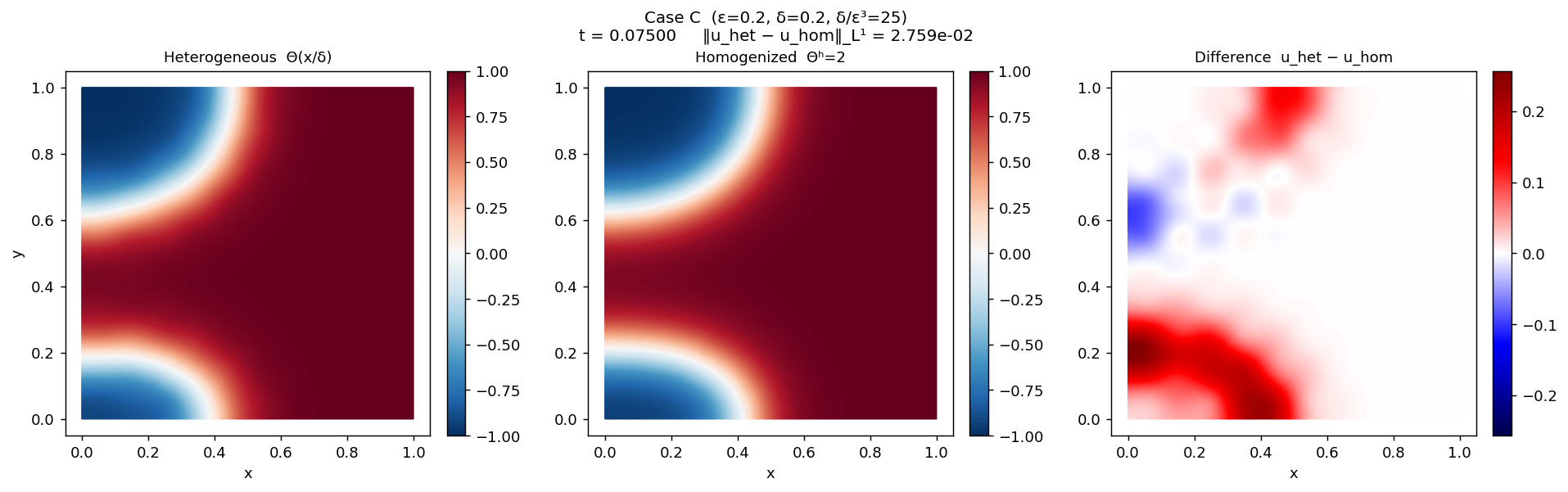}
        \caption{$\delta = \varepsilon^1$}
        \label{fig:random_caseC_t0.075}
    \end{subfigure}
    \caption{Difference between evolutions at $t = 3T/4$ with \textbf{Random} IC.}
    \label{fig:random_difference_t0.075}
\end{figure}

We can see from Figure \ref{fig:random_difference_t0.075} that there are some unexpected behaviors. First one is that the error tends to concentrate around the lower left corner, and crucially, even though that is supposed to be an interface, the error is heavily biased toward the red phase. Second one is that, around the upper left corner, as the exponent gets smaller, there seems to be the emergence of an unexpected interface in the heterogeneous case, and the difference there is arranged in two clear subsets of different phases. This could actually be an instance of interface pinning, albeit it will be clearer with the next initial condition. Interestingly, in the regime $\delta = \varepsilon^{1.5}$, the non-physical interface appears at the lower left corner instead, and the error seems to decrease much faster than in the $\delta = \varepsilon^2$ case. We think this might have something to do with the numerical value of $\delta$, as in this case the side length of the square domain is not an integer multiple of $\delta$.

As before, we can compute a table of $L^1$ difference values at different time-steps:\\

\begin{center}
\renewcommand{\arraystretch}{1.3}
\begin{tabular}{c | c | c | c | c}
    Regime & Peak time & Peak error & $3T/4$ error & $T$ error \\
    \hline
    $\delta = \varepsilon^2$ & $0.045$ & $3.2 \times 10^{-4}$ & $1.9 \times 10^{-4}$ & $1.8 \times 10^{-4}$ \\
    $\delta = \varepsilon^{1.5}$ & $0.045$ & $2.5 \times 10^{-3}$ & $1.1 \times 10^{-3}$ & $7.8 \times 10^{-4}$ \\
    $\delta = \varepsilon^1$ & $\mathrm{NA}$ & $\mathrm{NA}$ & $2.8 \times 10^{-2}$ & $3.1 \times 10^{-2}$
\end{tabular}
\end{center}

\vspace{0.5cm} From this we can see that in the regimes $\delta = \varepsilon^2$ and $\delta = \varepsilon^{1.5}$, the peak time is the same, even though the peak error tends to grow slightly. Instead, in the regime $\delta = \varepsilon$ the error does not present a peak, and it just keeps rising with time.

\begin{figure}[htbp]
    \centering
    \begin{subfigure}[b]{0.33\textwidth}
        \centering
        \includegraphics[trim={0.7cm 0.6cm 0.1cm 0.65cm},clip,width=\linewidth]{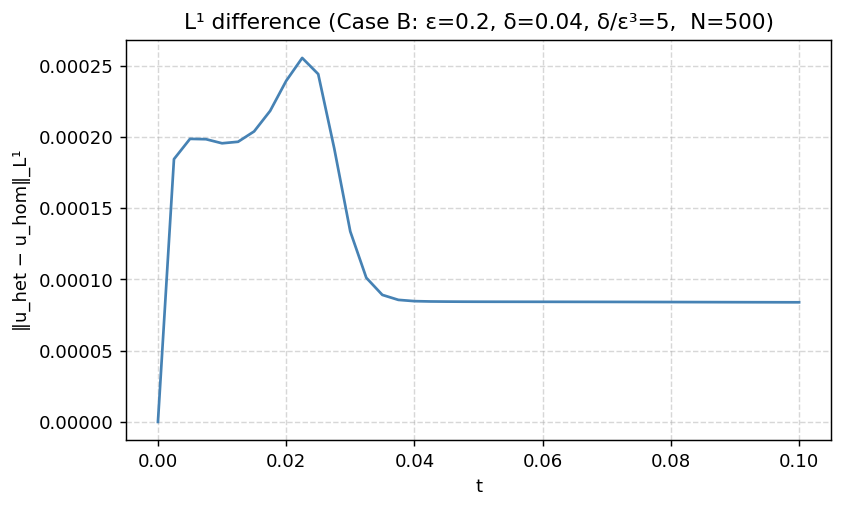}
        \caption{$\delta = \varepsilon^2$}
        \label{fig:L1_sinusoidal_caseA}
    \end{subfigure}
    \hfill
    \begin{subfigure}[b]{0.3255\textwidth}
        \centering
        \includegraphics[trim={0.7cm 0.6cm 0.1cm 0.65cm},clip,width=\linewidth]{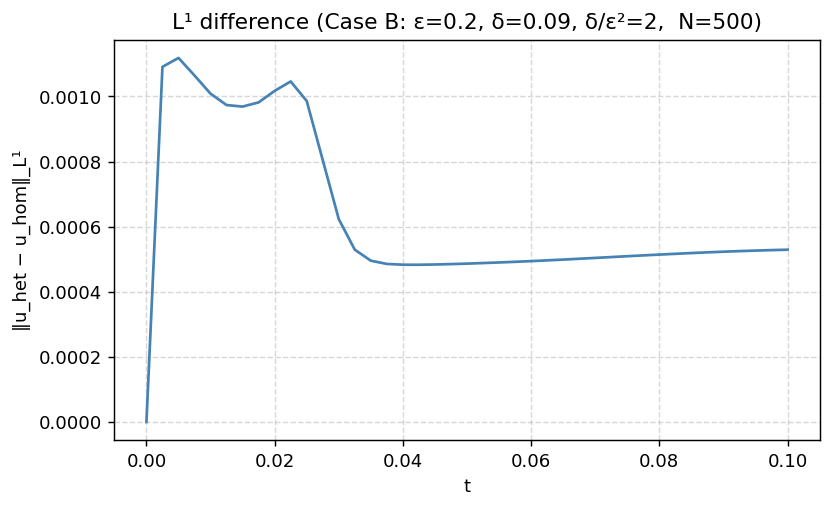}
        \caption{$\delta = \varepsilon^{1.5}$}
        \label{fig:L1_sinusoidal_caseB}
    \end{subfigure}
    \hfill
    \begin{subfigure}[b]{0.323\textwidth}
        \centering
        \includegraphics[trim={0.7cm 0.6cm 0.1cm 0.65cm},clip,width=\linewidth]{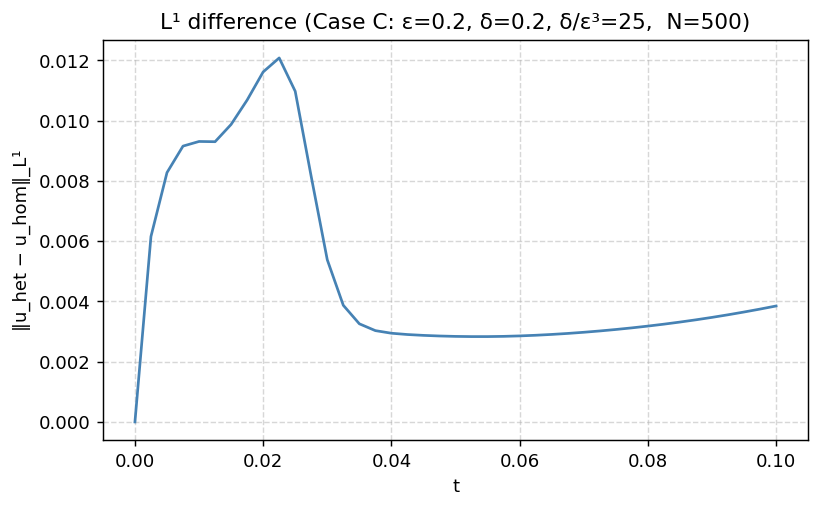}
        \caption{$\delta = \varepsilon^1$}
        \label{fig:L1_sinusoidal_caseC}
    \end{subfigure}
    \caption{$L^1$ difference over time between evolutions with \textbf{Sinusoidal} IC.}
    \label{fig:sinusoidal_L1_difference}
\end{figure}

The \textbf{Sinusoidal} initial condition was chosen because it has a diffuse interface which is anchored at opposite sides of our square domain, which therefore cannot vanish, and will get smoothed out under the mean curvature flow and the effect of homogeneous Neumann boundary conditions. From Figure \ref{fig:sinusoidal_L1_difference}, we can see that there is always a peak around $t = 0.02$. Moreover, for $\delta = \varepsilon^2$ the error seems to reach a plateau, for $\delta = \varepsilon^{1.5}$ it seems to grow linearly, while for $\delta = \varepsilon$ it seems to be growing super-linearly, again morally confirming our critical regime.

From the simulations there is not much visual difference between the evolutions at $t = T/4$ and $t = T/2$, and the few important differences are better highlighted by the $t = T$ snapshot, which is what we will show.

\begin{figure}[htbp]
    \centering
    \begin{subfigure}[b]{0.33\textwidth}
        \centering
        \includegraphics[trim={25cm 0.55cm 0.2cm 1.6cm},clip,width=\textwidth]{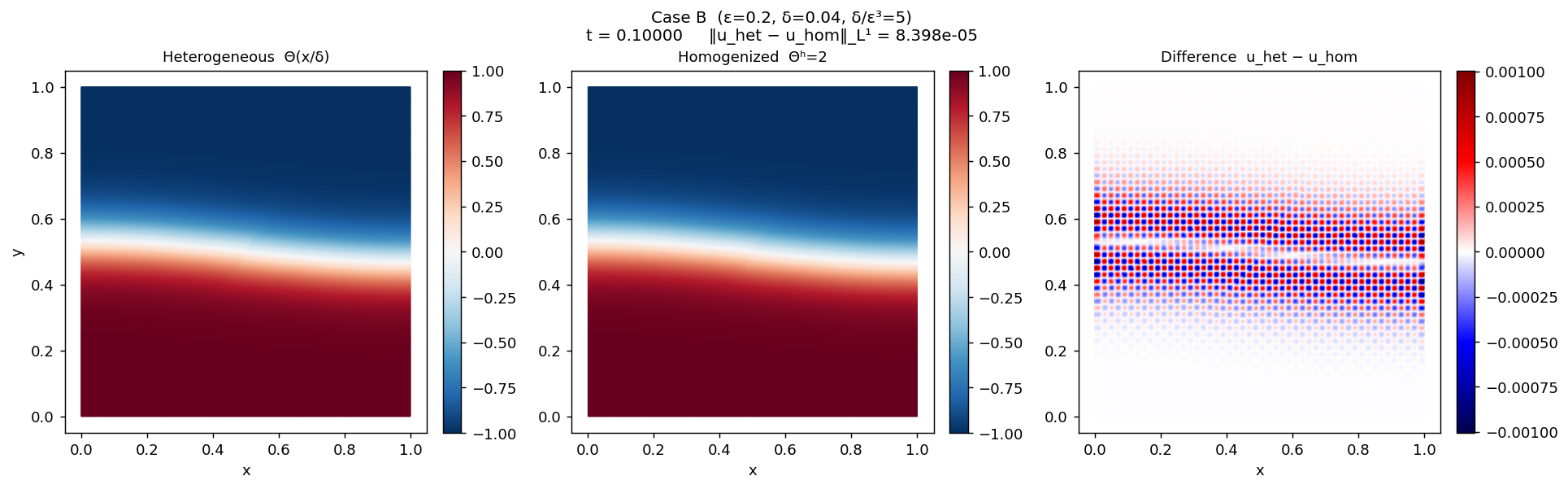}
        \caption{$\delta = \varepsilon^2$}
        \label{fig:sinusoidal_caseA_t0.100}
    \end{subfigure}
    \hfill
    \begin{subfigure}[b]{0.326\textwidth}
        \centering
        \includegraphics[trim={25cm 0.55cm 0.2cm 1.6cm},clip,width=\textwidth]{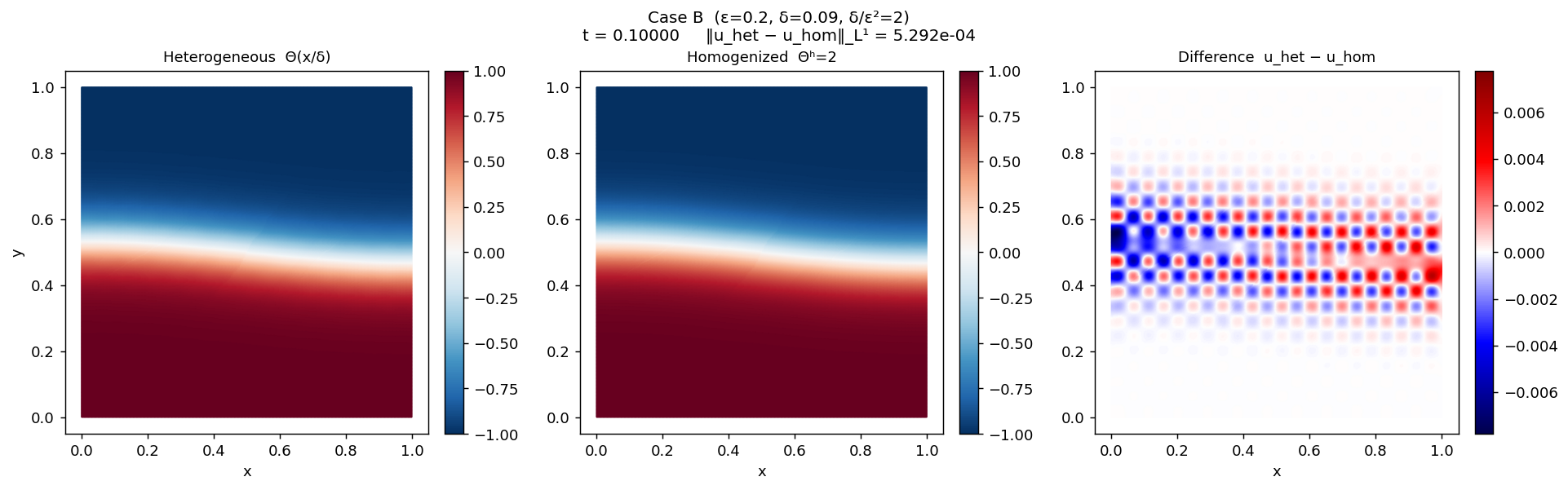}
        \caption{$\delta = \varepsilon^{1.5}$}
        \label{fig:sinusoidal_caseB_t0.100}
    \end{subfigure}
    \hfill
    \begin{subfigure}[b]{0.324\textwidth}
        \centering
        \includegraphics[trim={25cm 0.55cm 0.2cm 1.6cm},clip,width=\textwidth]{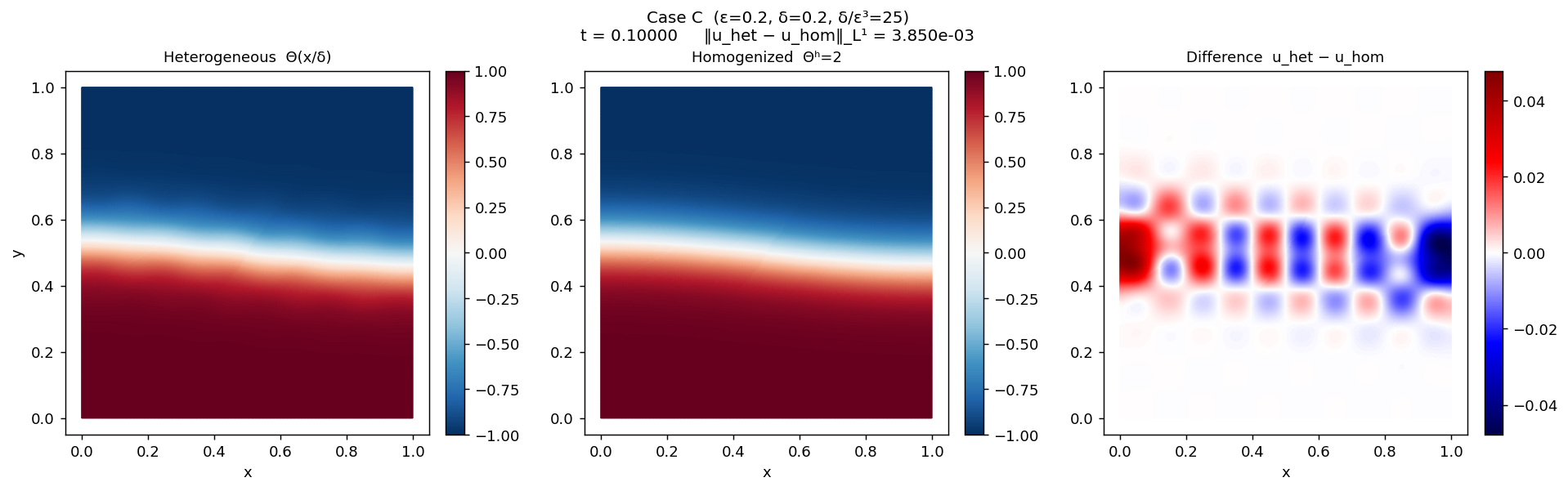}
        \caption{$\delta = \varepsilon^1$}
        \label{fig:sinusoidal_caseC_t0.100}
    \end{subfigure}
    \caption{Difference between evolutions at $t = T$ with \textbf{Sinusoidal} IC.}
    \label{fig:sinusoidal_difference_t0.100}
\end{figure}

In Figure \ref{fig:sinusoidal_difference_t0.100} the interface pinning is even clearer, as in the regime $\delta = \varepsilon$, there seems to be a periodically distributed array of unexpected interfaces in the difference plot, which translate to instances of the evolution of the interface getting trapped in the valley and ridges of the periodic landscape, as predicted by \cite{Morfe2022, FeldmanMorfe2023}. This phenomenon is also slightly visible in the $\delta = \varepsilon^{1.5}$ snapshot, although much reduced.

As before, to better visualize the behavior, we can compute a table of $L^1$ difference values at different time steps:\\

\begin{center}
\renewcommand{\arraystretch}{1.3}
\begin{tabular}{c | c | c | c }
    Regime & Peak time & Peak error & $T$ error \\
    \hline
    $\delta = \varepsilon^2$ & $0.022$ & $2.6 \times 10^{-4}$ & $8.4 \times 10^{-5}$ \\
    $\delta = \varepsilon^{1.5}$ & $0.0051$ & $1.1 \times 10^{-3}$ & $5.3 \times 10^{-4}$ \\
    $\delta = \varepsilon^1$ & $0.023$ & $1.2 \times 10^{-2}$ & $3.9 \times 10^{-3}$
\end{tabular}
\end{center}

\vspace{0.5cm} From this we can see that, the peak time is captured in the same way by $\delta = \varepsilon^2$ and $\delta = \varepsilon$, while for $\delta = \varepsilon^{1.5}$ the peak time changes drastically, and again we think this has to do with the particular value of $\delta$. As expected, the peak error rises steadily with decreasing exponent, as happens with the error at the time horizon. Moreover, the final error in both regimes $\delta = \varepsilon^{1.5}$ and $\delta = \varepsilon$ seems likely to keep rising even more, giving more weight to the hypothesis of interface pinning.

\subsection{Error studies and long time behaviour}

While investigating the behaviour of the $L^1$ difference over time, we were wondering if there was some relation between the exponent $p$ in $\delta = \varepsilon^p$ and the error at the final time $T$. We decided to plot exactly this, for an array of exponents from $p=1$ to $p=3$, with step $0.1$. For simplicity we went with the Sinusoidal IC, with $N=500$ in order to properly resolve even the smallest periodicity. Moreover, we were also interested in what could happen if we changed the final time from $T=0.1$ to $T=1.0$, to see if we could observe some long-time behaviour of the difference.

\begin{figure}[htbp]
    \centering
    \includegraphics[trim={1cm 1cm 0cm 1cm},clip,width=0.8\linewidth]{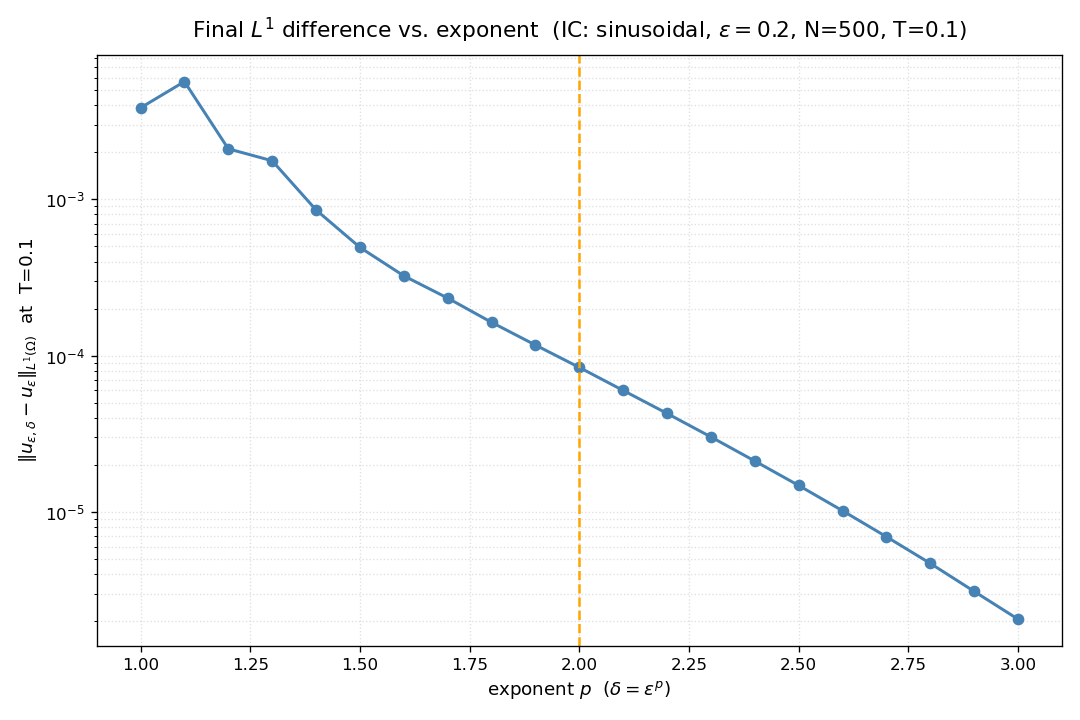}
    \caption{Final $L^1$ error for different exponents, $T = 0.1$, slope $\approx -1.56$}
    \label{fig:l1_diff_short}
\end{figure}

\begin{figure}[htbp]
    \centering
    \includegraphics[trim={1cm 1cm 0cm 1cm},clip,width=0.8\linewidth]{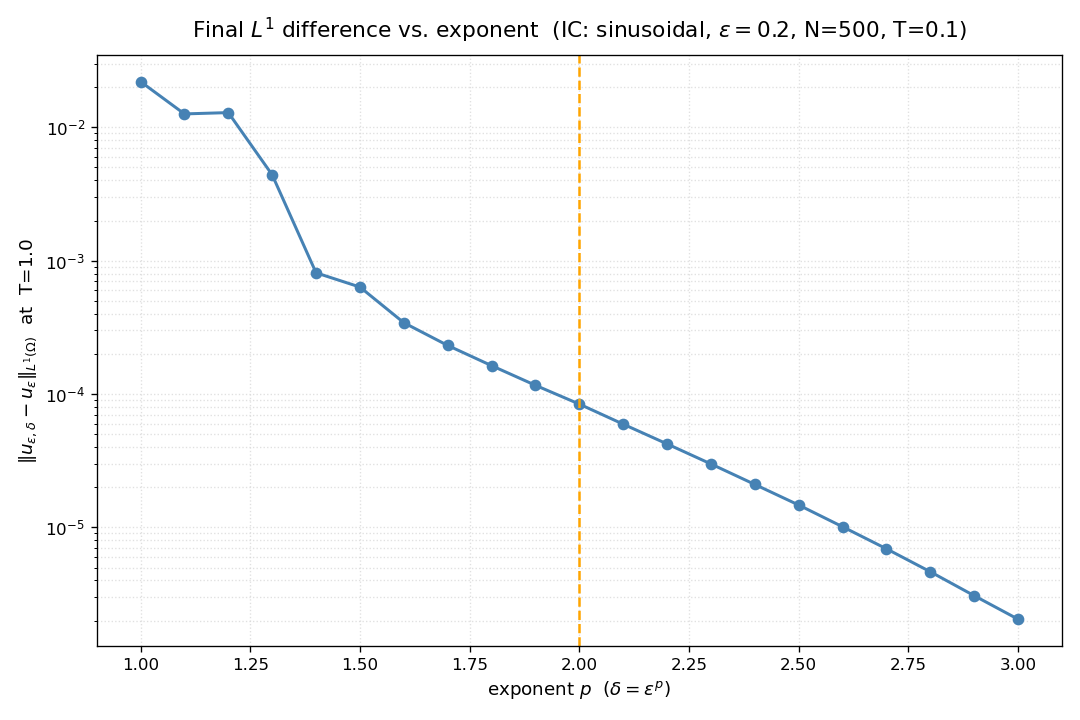}
    \caption{Final $L^1$ error for different exponents, $T = 1.0$, slope $\approx -1.56$}
    \label{fig:l1_diff_long}
\end{figure}

From Figure \ref{fig:l1_diff_short} and Figure \ref{fig:l1_diff_long}, we can see that for $p \leq 1.5$ it seems that some other phenomenon drastically changes the final error. We think this is due to the insurgence of interface pinning. For $p > 1.5$ it seems like the logarithm of the difference scales linearly with the exponent, and interestingly, the slope does not change when changing the time horizon.

As for the slope, it could be related to the some estimate of the $L^1$ difference between evolutions or due to some boundary effect, in the case these effects scale like $\delta/\varepsilon$: indeed, for $\delta = \varepsilon^p$, the difference scales like $\varepsilon^{p-1}$, meaning that the slope of the log plot should be $\log \varepsilon$, which for our value of $\varepsilon = 0.2$ should be $\approx -1.61$. Our value, in both short and long time, is $\approx -1.56$, which seems close enough. In any case, this requires further investigation.

To conclude, we also wanted to plot the complete $L^1$ difference over time for the same range of exponents.

\begin{figure}[htbp]
    \centering
        \includegraphics[trim={1cm 1cm 0.3cm 1cm},clip,width=0.9\linewidth]{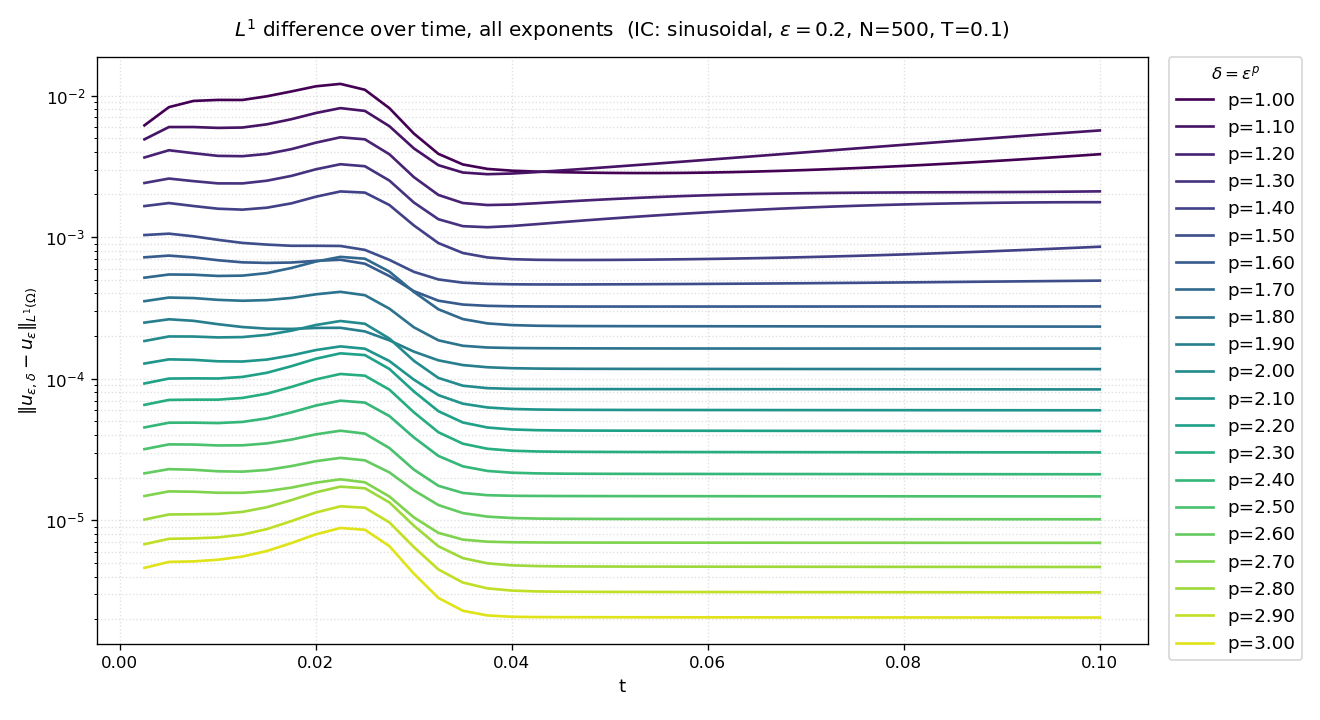}
        \caption{$L^1$ difference over time for different exponents, $T = 0.1$}
        \label{fig:l1_diff_time_short}
\end{figure}

\begin{figure}[htbp]
    \centering
        \includegraphics[trim={1cm 1cm 0.3cm 1cm},clip,width=0.9\linewidth]{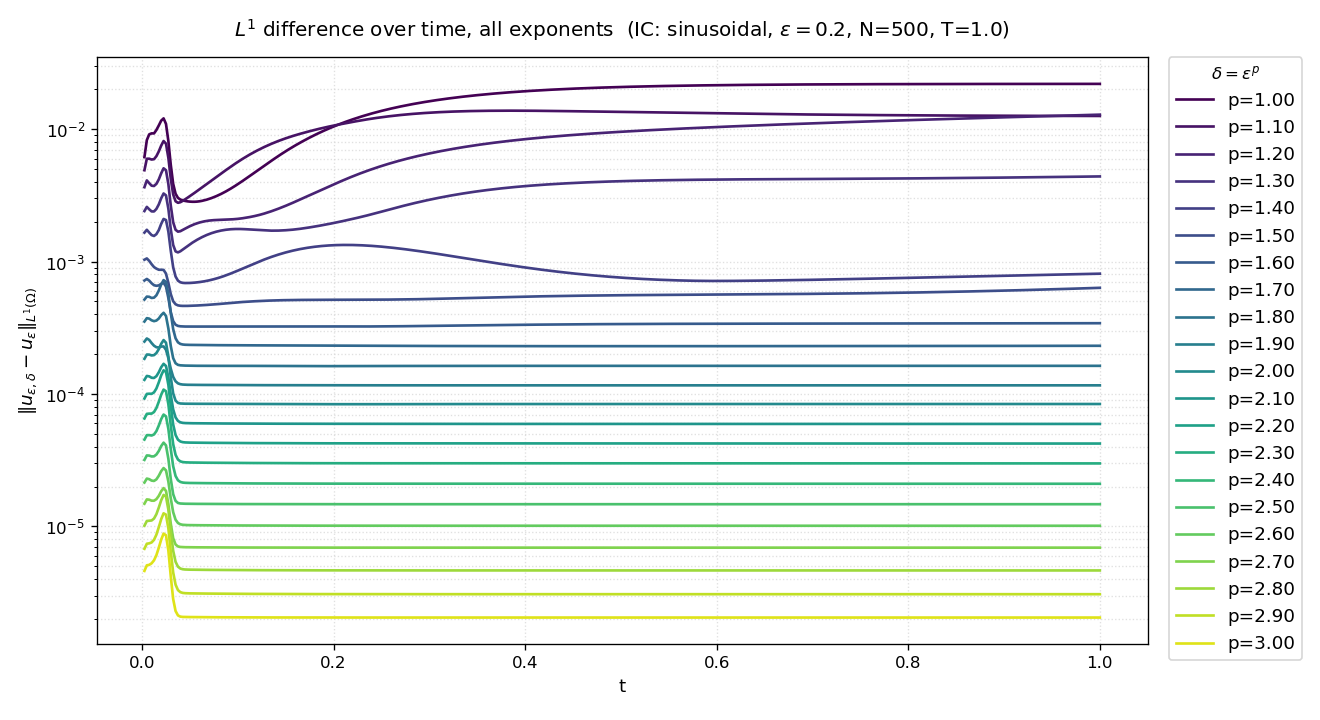}
        \caption{$L^1$ difference over time for different exponents, $T = 1.0$}
        \label{fig:l1_diff_time_long}
\end{figure}

While in Figure \ref{fig:l1_diff_time_short} it seems that for $p \leq 1.5$ the errors do not plateau, in Figure \ref{fig:l1_diff_time_long} it is clear that the errors do actually plateau, but for $p \leq 1.5$ the plateau is unexpectedly higher than the initial peak. To rule out any interesting behavior happening for $T \gg 1$, a further numerical study with longer time horizon is needed. 

A small note on the differences: close to the time horizon, all differences seem to be increasing with respect to the exponent. This behavior is inverted in both studies with the exponents $p=1.00$ and $p=1.10$, and we are not sure why this is the case.


\subsection*{Acknowledgment}
The authors were partially supported under NWO-OCENW.M.21.336, MATHEMAMI - Mathematical Analysis of phase Transitions in HEterogeneous MAterials with Materials Inclusions (https://doi.org/10.61686/EYVFT65519).

\subsection*{AI statement}
Claude Sonnet 5 was used to debug the code for the plots in Section \ref{sec:numerics}. \\

No generative AI tools were used in the development of the mathematical ideas, the
derivation of the theoretical results, or the proofs. The authors are fully responsible for the
content of the manuscript and for the accuracy, validity, and integrity of all results presented.

\section*{Conflict of interest statement}
The authors declare that they have no conflict of interest.
\section*{Data availability statement}
Numerical data generated in this research are available upon request and in the manuscript. 


\bibliographystyle{siam}
\bibliography{Bibliography}

\end{document}